\documentclass[11pt]{article}
\usepackage[T1]{fontenc}
\usepackage{lmodern}

\usepackage{amsmath,amsthm,amssymb}
\usepackage[dvipsnames]{xcolor}
\usepackage{enumerate}
\usepackage{graphicx}
\usepackage{cite}
\usepackage{comment}
\usepackage{oands}
\usepackage{tikz}
\usepackage{changepage}
\usepackage{bbm}
\usepackage{mathtools}
\usepackage[margin=1in]{geometry}
\usepackage{enumitem}
\usepackage{dsfont}
\usepackage{todonotes}
\usepackage{accents}

\usepackage[colorlinks=true,linkcolor=NavyBlue,urlcolor=RoyalBlue,citecolor=PineGreen,bookmarks=true,bookmarksopen=true,bookmarksopenlevel=2,unicode=true,linktocpage]{hyperref}
\usepackage[capitalise,noabbrev]{cleveref}

\def\@rst #1 #2other{#1}
\newcommand\MR[1]{\relax\ifhmode\unskip\spacefactor3000 \space\fi
  \MRhref{\expandafter\@rst #1 other}{#1}}
\newcommand{\MRhref}[2]{\href{http://www.ams.org/mathscinet-getitem?mr=#1}{MR#2}}

\numberwithin{equation}{section}
\newtheorem{theorem}{Theorem}[section]
\newtheorem{lemma}[theorem]{Lemma}
\newtheorem{proposition}[theorem]{Proposition}
\newtheorem{corollary}[theorem]{Corollary}
\theoremstyle{definition}
\newtheorem{remark}[theorem]{Remark}
\newtheorem{definition}[theorem]{Definition}

\newtheorem{argument}[theorem]{Argument}

\allowdisplaybreaks
\usepackage{etoolbox}

\numberwithin{equation}{section}

\def\alb#1\ale{\begin{align*}#1\end{align*}}
\def\allb#1\alle{\begin{align}#1\end{align}}

\newcommand{\BB}{\mathbbm}

\newcommand{\op}{\operatorname}

\newcommand{\frk}{\mathfrak}

\newcommand{\wh}{\widehat}
\newcommand{\mcl}{\mathcal}

\newcommand{\el}{\ell}

\newcommand{\XDP}{{\operatorname{XDP}}}

\let\originalleft\left
\let\originalright\right
\renewcommand{\left}{\mathopen{}\mathclose\bgroup\originalleft}
\renewcommand{\right}{\aftergroup\egroup\originalright}

\let\originalsim\sim
\renewcommand{\sim}{{\originalsim}}

\newcommand{\Z}{\mathbb{Z}}

\newcommand{\C}{\mathbb{C}}

\newcommand{\pll}{\underline{\partial}_{L}}
\newcommand{\plr}{\underline{\partial}_{R}}
\newcommand{\pul}{\overline{\partial}_{L}}
\newcommand{\pur}{\overline{\partial}_{R}}

\title{Busemann functions for directed distances in bipolar-oriented planar maps} 
\date{ }
\author{
\begin{tabular}{c} Jacopo Borga\footnote{jborga@mit.edu} \\[-3pt]\small MIT \end{tabular} 
\begin{tabular}{c} Ewain Gwynne\footnote{ewain@uchicago.edu} \\[-3pt]\small University of Chicago \end{tabular}
\begin{tabular}{c}
Yuanzheng Wang\footnote{yuanz210@mit.edu}\\[-3pt]\small MIT \end{tabular} 
}
 
\begin{document}

\maketitle

\begin{abstract}
We study random infinite bipolar-oriented planar maps with Boltzmann weights depending on the left and right boundary lengths of their faces. Every such map $M_{-\infty,\infty}$ is encoded via the KMSW bijection by a two-dimensional bi-infinite random walk $\mcl{Z}=(\mcl{L},\mcl{R})$ with i.i.d.~increments. This encoding suggests that $M_{-\infty,\infty}$ belongs to the $\gamma$-Liouville quantum gravity (LQG) universality class for some $\gamma\in(0,\sqrt{2})$ that depends on the correlation of $\mcl{L}$ and $\mcl{R}$. We allow for completely general weights, provided that $\mcl{L}$ and $\mcl{R}$ both have zero mean and $(2+\eta)$-th moments for some $\eta>0$.

We consider both longest and shortest directed paths on $M_{-\infty,\infty}$. In each case, we construct the Busemann functions along natural interfaces in $M_{-\infty,\infty}$, which measure ``directed distances to infinity'' for vertices on the interfaces. We also prove qualitative properties, e.g.~independence and stationarity, for the increments of the Busemann functions. These results will be used in a companion paper by the authors to deduce the scaling limits of the Busemann functions and up-to-distance bounds for directed distances in certain finite random bipolar-oriented planar maps belonging to the $\gamma$-LQG universality class for $\gamma\in(0,\sqrt{2})$.

Our proof strategy is inspired by work of Borga and Gwynne (2025) on the special case of uniform bipolar-oriented triangulations whose corresponding $\gamma$ equals $\sqrt{4/3}$.
\end{abstract}

\tableofcontents

\bigskip
\noindent\textbf{Acknowledgments.}
Part of this project was discussed during the workshops \emph{New Interactions between Probability and Geometry} at IPAM in January 2026 and \emph{Random Geometry in Math and Physics} at the Simons institute in April 2026. We thank the organizers of both workshops, IPAM and the Simons Institute, for their hospitality.
E.G.~was partially supported by NSF grants DMS-2245832 and DMS-2550535. J.B.~was partially supported by NSF grant DMS-2441646 and an Alfred P.~Sloan Research Fellowship.\\

\noindent\textbf{AI usage statement.} AI tools were used for literature search and during the revision of this manuscript to check for possible errors, typographical mistakes, and language issues. They were not used to develop the mathematical ideas, results, and proofs, or to write this manuscript.  All suggested changes were reviewed by the authors, who take full responsibility for the final content of the paper.

\medskip

\noindent\textbf{Lean formalization.} A Lean formalization of this paper is available at~\url{https://github.com/ewaingwynne/bipolar-busemann}. The repository includes the supporting results needed for the proofs in the paper and a detailed correspondence between the paper and the formal statements, documenting any differences in formulation. The Lean formalization has also been published on Palomar at~\url{https://palomar-registry.org/entry?id=PALOMAR-2026-12-19-000201&version=1}.

\section{Introduction}\label{sect:intro}

\subsection{Overview}\label{subsec:overview}

\textbf{Planar maps} are graphs embedded in the complex plane $\C$, viewed modulo orientation-preserving homeomorphisms from $\C$ to itself. \textbf{Liouville quantum gravity (LQG)} is a one-parameter family of conformally covariant random fractal surfaces indexed by $\gamma\in(0,2]$. Random planar maps are expected to converge to LQG in the scaling limit under various topologies. LQG surfaces with parameter $\gamma$ are called $\gamma$-LQG, and random planar maps that converge to $\gamma$-LQG in the scaling limit under certain topologies are said to belong to the $\gamma$-LQG universality class. In particular, various models of uniform planar maps belong to the $\sqrt{8/3}$-LQG universality class.

\emph{Undirected (graph) distances} on many models of uniform planar maps are known to be exactly solvable, and their scaling limits all describe the Brownian geometry; see e.g.~\cite{LG13,Mie13}. However, undirected distances are much harder to analyze for planar maps in the $\gamma$-LQG universality class when $\gamma\neq\sqrt{8/3}$, in which cases no integrable results are known in the literature. It is thus quite surprising that for some random planar maps belonging to the $\gamma$-LQG universality class where $\gamma\neq\sqrt{8/3}$, exact solvability emerges when one studies the \emph{directed distances} on these maps, defined as in Definition~\ref{def-bipolar} and~\ref{def-ldp}. The research along this direction is initiated in \cite{bg-bipolar-directed}, and we refer the readers to the introduction of the companion paper \cite{BGW26b} for more discussions.

\begin{definition} \label{def-bipolar}
A \textbf{directed planar map} is a planar map together with an orientation on its edges. The orientation is \textbf{acyclic} if there are no directed cycles. The orientation is \textbf{bipolar} if it is acyclic and has at most one \textbf{source} (vertex with only outgoing edges) and  at most one \textbf{sink} (vertex with only incoming edges).\footnote{For a finite planar map, an acyclic orientation always has at least one source and at least one sink, but for an infinite planar map, the source, the sink, or both can be ``at $\infty$''.}
\end{definition}

See Figure~\ref{fig-bipolar} for an illustration. For a planar map $\frk m$, the \textbf{external face} of $\frk m$ is the unbounded complementary connected component of the union of the edges of $\frk m$.
For a finite bipolar-oriented planar map with exactly one source and one sink, we always assume that both the sink and the source are on the boundary of the external face.

\begin{definition} \label{def-ldp} 
For a directed planar map $\frk m$ and vertices $x,y\in \frk m$, we write $\op{LDP}_{\frk m}(x,y)$ 
(resp.\ $\op{SDP}_{\frk m}(x,y)$) for the \textbf{length of the longest} (resp.\ \textbf{shortest}) \textbf{directed path} in $\frk m$ from $x$ to $y$, if at least one such path exists. 
If there is no directed path from $x$ to $y$, we instead write $\op{LDP}_{\frk m}(x,y) = -\infty$ and $\op{SDP}_{\frk m}(x,y) = \infty$. 
Many of our theorem statements and proofs are the same for both longest and shortest directed paths. To express this concisely, we write $\XDP \in \{\op{LDP} , \op{SDP}\}$ to refer to either longest or shortest directed paths.  
\end{definition}

\cite{bg-bipolar-directed} studies the uniform bipolar-oriented triangulation, which lies in the $\sqrt{4/3}$-LQG universality class. The main results of \cite{bg-bipolar-directed} are the following.
\begin{enumerate}[leftmargin=*,label=(\arabic*)]
\item\label{BG25:Busemann} It proves the existence and uniqueness of the Busemann function on the local limit of uniform bipolar-oriented triangulations, the uniform infinite bipolar-oriented triangulation (UIBOT). Roughly speaking, this Busemann function measures ``directed XDP distances to $\infty$'' along a natural interface in the UIBOT; see Theorem~\ref{thm-busemann} for precise statements.
\item\label{BG25:scaling limit} It proves that in the case of LDP (resp.\ SDP), the re-scaled Busemann function converges in the scaling limit to a $2/3$-stable (resp.\ $4/3$-stable) L\'{e}vy process.
\item\label{BG25:finite} Finally, it proves that for certain random bipolar-oriented triangulations with $n$ edges that belong to the $\sqrt{4/3}$-LQG universality class, some natural observables of the longest (resp.\ shortest) directed distances are of order $n^{3/4}$ (resp.\ $n^{3/8}$) up to multiplicative constants.
\end{enumerate}
The idea and proof strategy in \cite{bg-bipolar-directed} are fairly general. Recently, inspired by \cite{bg-bipolar-directed}, \cite{BGW26a} proves the counterparts of the above results (among others) for the SDP distances on the uniform spanning-tree-decorated planar map, which belongs to the $\sqrt{2}$-LQG universality class.\footnote{The definition of the directed planar map is slightly different in \cite{BGW26a}, where an edge is allowed to be doubly oriented; see \cite[Definitions 1.2 and 2.9]{BGW26a}.} 

In this and the companion paper \cite{BGW26b}, we extend the above results \ref{BG25:Busemann}-\ref{BG25:finite} to general bipolar-oriented planar maps with Boltzmann weights depending on the left and right boundary lengths of the faces (see Definition~\ref{defn:doub-or-map-1}), where the Boltzmann weights are only required to satisfy some mild assumptions (see \eqref{eq:ass-weights-1}-\eqref{eq:ass-weights-3}). We remark that any such Boltzmann-weighted bipolar-oriented planar map belongs to the $\gamma$-LQG universality class for some $\gamma\in(0,\sqrt{2})$, and for any $\gamma\in(0,\sqrt{2})$, one can find an infinite family of such Boltzmann-weighted bipolar-oriented planar maps which all belong to the $\gamma$-LQG universality class; see below \eqref{eq:rho-corr} for precise statements. 

This paper proves the counterpart result of \ref{BG25:Busemann}; see Theorem~\ref{thm-busemann}. We also prove several qualitative properties, e.g.~independence and stationarity, of the increments of the Busemann function; see Theorem~\ref{thm-busemann-property}. These results, together with other propositions and lemmas (e.g.~Proposition~\ref{prop-busem-vert}) that are proved later in this paper, will be used in several future works including \cite{BGW26b}. The basic proof idea of this paper is similar to that of \cite{bg-bipolar-directed}, but non-trivial generalizations are needed to handle the much more general setting. Compared with \cite{bg-bipolar-directed}, one of the main new ingredients is a simple but quite useful reflection symmetry (Lemma~\ref{lem:symmetry of infinite map}) of the bipolar-oriented planar maps with Boltzmann distribution, which saves a lot of technical work. 

Based on this work, the companion paper \cite{BGW26b} will then prove the counterpart results of \ref{BG25:scaling limit} and \ref{BG25:finite}. Substantial new ideas will be needed there, especially to deduce the counterpart result of \ref{BG25:scaling limit}, because we lose a certain symmetry that is special to the uniform bipolar-oriented triangulation in \cite{bg-bipolar-directed}; see \cite[Section 2] {BGW26b} for more detailed explanations.

In Section~\ref{sect:orient}, we give the definitions of our planar map models and our main observables, the Busemann functions. Then, in Section~\ref{subsec:main result}, we state our main results for the Busemann functions. 

\subsection{Weighted bipolar-oriented planar maps and Busemann functions}\label{sect:orient}

Whenever we speak about \emph{left} and \emph{right}, we always refer to left and right with respect to the orientation of the map (and not with respect to how we draw the map on the plane).
For each face $f$ of a planar map with a bipolar orientation, 
the boundary of $f$ contains a unique source $s_f$ and a unique sink $t_f$. 
The boundary of $f$ can then be decomposed into two directed paths from $s_f$ to $t_f$: 
a left boundary path and a right boundary path; i.e.\ the left (resp.\ right) boundary path is the one which lies to the left (resp.\ right) if we stand at the source $s_f$ and look toward the sink $t_f$. For $a,b\in\BB{Z}_{\geq 1}$, we say that the face $f$ is of \textbf{type} $(a,b)$ if its left boundary path has $a$ edges and its right boundary path has $b$ edges.

\begin{definition}\label{defn:doub-or-map-1}
Fix any $n,\ell,r\in \BB Z_{\geq 1}$.
Let $\mcl M_{n,\ell,r}$ denote the set of bipolar-oriented planar maps having $n$ total edges, $\ell $ left boundary edges, and $r $ right boundary edges. Assume that $\mcl{M}_{n,\ell,r}$ is not empty\footnote{See \cite[Theorem 6]{kmsw-bipolar} and Lemma~\ref{lem:condition on n and ell and r} for some conditions.}.

Consider a set of weights
\begin{equation}\label{eq:defn-weights}
\Omega=(\omega_{a,b})_{a,b\geq 1}\quad\text{where }\omega_{a,b}\ge 0 \text{ for all } (a,b)\in\BB Z^2_{\geq 1}.
\end{equation}
In addition, for every $a,b\geq 1$ and every bipolar-oriented planar map $\frk m$, denote by $f_{a,b}(\frk m)$ the number of non-external faces of type $(a,b)$ in the map $\frk m$. The \textbf{random $\Omega$-weighted bipolar-oriented planar map} $M_n$ of size $n$ (with left boundary length $\ell$ and right boundary length $r$) is the random bipolar-oriented planar map with distribution (here we set $0^{0}=1$)
\begin{equation}\label{eq:distr-stbilized}
\BB P[M_n = \frk m] = 
\begin{cases}
\dfrac{1}{C_{n,\ell,r}}\displaystyle\prod_{a,b\geq 1}(\omega_{a,b})^{f_{a,b}(\frk m)},\quad &\text{if $\frk m\in\mcl{M}_{n,\ell,r}$,}\\
0,&\text{otherwise},
\end{cases}
\end{equation}
where $C_{n,\ell,r}>0$ is the normalizing constant.\footnote{We are implicitly assuming that the weights are such that $\prod_{a,b\geq 1} (\omega_{a,b})^{f_{a,b}(\frk m)}>0$ for at least one $\frk m\in\mcl{M}_{n,\ell,r}$.}
\end{definition}
From now on, we fix a choice of weights $\Omega=(\omega_{a,b})_{a,b\geq 1}$ that satisfies the following conditions.
\begin{equation}\label{eq:ass-weights-1}
\omega_{a,b}\neq 0\quad\text{for some }a\neq b.
\end{equation}
\begin{equation}\label{eq:ass-weights-2}
\sum_{a,b\geq 1}(a-1)\omega_{a,b}=\sum_{a,b\geq 1}(b-1)\omega_{a,b}=1.
\end{equation}
\begin{equation}\label{eq:ass-weights-3}
\sum_{a,b\geq 1}(a^{2+\eta}+b^{2+\eta})\omega_{a,b}<\infty\quad\text{for some }\eta>0.
\end{equation}
The constant $\eta>0$ in \eqref{eq:ass-weights-3} is also fixed in the remainder of this paper. Various concrete examples covered by our framework are given in \cite[Section 1.4]{BGW26b}. See also \cite[Section 1.5]{BGW26b} for a discussion of the case when \eqref{eq:ass-weights-1} does not hold, i.e.~$\omega_{a,b}\neq 0$ only if $a=b$.

Write 
\begin{equation}\label{eq:def of I}
\mathcal I=\big\{(1,-1)\}\cup \{(-x,y):x,y\in \mathbb Z_{\ge 0}\big\}.
\end{equation}
Then the assumption \eqref{eq:ass-weights-3} implies that
\begin{equation}\label{eq:def of c}
0<c=
\Big(1+\sum_{a,b\geq 1}
\omega_{a,b}
\Big)^{-1}<\infty,
\end{equation}
so that we can define the probability distribution $\nu=\big(\nu(-x,y)\big)_{x,y\geq 0\text{ or }x=y=-1}$ on $\mathcal{I}$ by
\begin{equation}\label{eq:nu-distrib}
\nu(-x,y)=
\begin{cases}
c\cdot\omega_{y+1,x+1}, &\text{if } x,y\geq 0, \\
c, &\text{if } x=y=-1.
\end{cases}
\end{equation}
In addition, the two assumptions \eqref{eq:ass-weights-2} and \eqref{eq:ass-weights-3} further imply that $\nu$ has marginals with zero mean and finite $(2+\eta)$-th moment. That is, if we set $(L,R)\sim\nu$, then
\begin{equation}\label{eq:moment assumption}
\BB{E}[L]=\BB{E}[R]=0,
\quad \text{and}\quad \BB{E}[|L|^{2+\eta}]<\infty,\quad\BB{E}[|R|^{2+\eta}]<\infty.
\end{equation}
Moreover, thanks to the assumption~\eqref{eq:ass-weights-1}, the correlation $\rho=\rho(\Omega)$ of $L$ and $R$ lies in $(-1,0)$. For the rest of the paper, we further fix a unique $\gamma=\gamma(\Omega)\in(0,\sqrt{2})$ such that
\begin{equation}\label{eq:rho-corr}
\rho=-\cos(\gamma^2\pi/4).
\end{equation}

The random map $M_n$ of size $n$ in Definition~\ref{defn:doub-or-map-1} can be encoded via the KMSW bijection in \cite{kmsw-bipolar} by a random walk on $\Z^{2}$ with $n-1$ i.i.d.~steps in $\mcl I$
with distribution $\nu$, up to a certain conditioning; see Definition~\ref{def-kmsw} and Corollary~\ref{cor:walk-encoding} for precise statements. This encoding will be a fundamental tool for our results. In particular, it gives a way to construct $M_{n}$ via an inductive procedure with $n-1$ steps called the KMSW procedure; see Definition~\ref{def-kmsw} for precise statements. In addition, based on this KMSW encoding and the mating-of-trees theory established in \cite{wedges}, it is expected that the random $\Omega$-weighted bipolar-oriented planar map of a fixed size should belong to the $\gamma$-LQG universality class for the $\gamma$ satisfying \eqref{eq:rho-corr}. This conjecture is partially justified by \cite[Theorem 1.6]{dg-lqg-dim}, which shows that as $r\to\infty$, the volume (number of vertices) of the (undirected) graph distance ball with radius $r$ in the local limit of the random $\Omega$-weighted bipolar-oriented planar map of a fixed size grows like $r^{d_\gamma + o(1)}$, where $d_\gamma$ is the a.s.~constant Hausdorff dimension of a $\gamma$-LQG surface established in \cite{dg-lqg-dim,gp-kpz}.\footnote{The results in~\cite{ghs-map-dist, dg-lqg-dim} hold only under the assumption that the encoding KMSW walk has coordinates with  finite exponential moments.}\\

We now introduce some definitions that are exactly parallel to those in \cite[Section 1.2]{bg-bipolar-directed}. The \textbf{infinite $\Omega$-weighted bipolar-oriented planar map} is an infinite bipolar-oriented planar map $(M_{-\infty,\infty},\lambda_0)$, equipped with a directed root edge $\lambda_0$, with no source or sink (the source is at $-\infty$ and the sink is at $\infty$). It is the (directed) Benjamini--Schramm local limit in the sense of \cite{benjamini-schramm-topology}, as $n\to\infty$, of the random $\Omega$-weighted bipolar-oriented planar map of size $n$, along with fixed left and right boundary lengths and rooted at a uniformly chosen edge; see \cite[Proposition 3.16]{ghs-map-dist} and Proposition~\ref{prop:local-limit-res}.

\begin{figure}
\begin{center}
\includegraphics[width=0.52\textwidth]{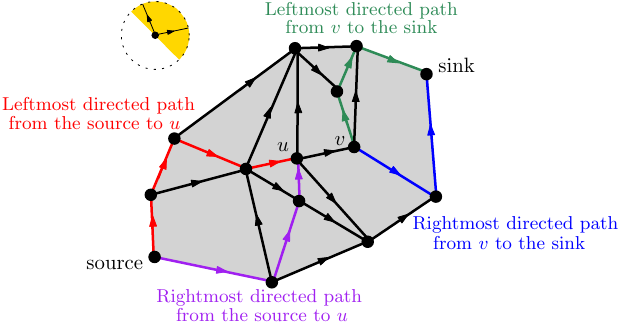}  
\includegraphics[width=0.47\textwidth]{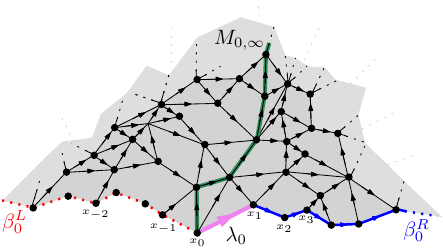}  
\caption{\label{fig-bipolar} 
\textbf{Left:}  A bipolar-oriented planar map, drawn so that edges are directed from south-west to north-east (i.e., edges can point in the direction highlighted in yellow in the top-left circle).
The four colored directed paths denote the leftmost/rightmost paths introduced just before Definition~\ref{defn-future-map}.
\textbf{Right:} A portion of the infinite rooted submap $(M_{0,\infty},\lambda_0)$ of the infinite weighted bipolar-oriented planar map $(M_{-\infty,\infty},\lambda_0 )$ introduced in Definition~\ref{defn-future-map}. Edges on the boundary of $M_{0,\infty}$ lying to the west of 
the root edge $\lambda_0$ are not considered to be part of $M_{0,\infty}$ (in the sense that they are missing edges). The green path is the leftmost directed path from $x_0$ to $\infty$.}
\end{center}
\vspace{-0.5cm}
\end{figure}

As explained in~\cite[Section 1.2]{kmsw-bipolar}, for each vertex $v$ of $M_{-\infty,\infty}$, the edges of $M_{-\infty,\infty}$ incident to $v$ in cyclic order consist of a single group of incoming edges followed by a single group of outgoing edges; see Figure~\ref{fig-bipolar} for an illustration. Hence, for every vertex $v$ in $M_{-\infty,\infty}$, there is a unique outgoing edge from $v$ that is leftmost in the sense that the edge immediately to its left is directed toward $v$. 
By traversing the leftmost outgoing edge from $v$, then the leftmost outgoing edge from the terminal vertex of this edge, and so forth, we obtain the \textbf{leftmost directed path} $\beta$ in $M_{-\infty,\infty}$ from $v$ to $\infty$. This path $\beta$ has the property that each edge traversed by $\beta$ is the leftmost outgoing edge from its initial vertex. See the green path on Figure~\ref{fig-bipolar} left for an illustration (in the finite setting). Note that the leftmost directed path is called the ``northwest path'' in~\cite{kmsw-bipolar}. However, since our convention is that directed edges point from south-west to north-east, instead of from south to north as in~\cite{kmsw-bipolar}, the leftmost directed path travels in the north direction in our setting. 

Similarly, we can define the \textbf{rightmost directed path} in $M_{-\infty,\infty}$ from $v$ to $\infty$, which travels in the east direction; see the blue path on Figure~\ref{fig-bipolar} left for an illustration. By performing the above procedure with the orientations of the edges reversed, then reversing the resulting path, we can also define the \textbf{leftmost} and \textbf{rightmost directed paths} in $M_{-\infty,\infty}$ from $-\infty$ to $v$. The time reversals of these paths travel in the west and south directions, respectively. See the red and purple paths on Figure~\ref{fig-bipolar} left for an illustration.

Let $\beta_0^L$ be the leftmost directed path in $M_{-\infty,\infty}$ from $-\infty$ to the initial vertex $\lambda_{0}^{-}$ of $\lambda_0$. Let $\beta_0^R$ be the rightmost directed path in $M_{-\infty,\infty}$ from the terminal vertex $\lambda_{0}^{+}$ of the root edge $\lambda_0$ to $\infty$. Because $M_{-\infty,\infty}$ is equipped with an acyclic orientation, the directed edges in $\beta_{0}^{L}\cup\{\lambda_{0}\}\cup\beta_{0}^{R}$ form an infinite directed simple path on $\BB{C}$, and it makes sense to talk about the left and right sides of this simple path on $\BB{C}$.

\begin{definition}\label{defn-future-map}
Let $(M_{0,\infty},\lambda_0)$ be the rooted (directed) submap of $(M_{-\infty,\infty},\lambda_0)$ consisting of the vertices, (directed) edges, and faces of $M_{-\infty,\infty}$ that lie to the left of $\beta_0^R \cup \{\lambda_0\} \cup \beta_0^L$, equipped with the root edge $\lambda_{0}$. We consider all of the vertices lying on $\beta_0^R \cup \{\lambda_0\} \cup \beta_0^L$, the edge $\lambda_0$, and the edges on $\beta_0^R$ to be part of $M_{0,\infty}$, but not the edges on $\beta_0^L$. 
This means that $M_{0,\infty}$ is an infinite acyclically oriented planar map with some missing\footnote{See Definition~\ref{defn:planar-map-with-missing-edges} for a precise definition of a planar map with missing edges.} boundary edges. 
\end{definition}

See Figure~\ref{fig-bipolar} right for an illustration of $M_{0,\infty}$. The reason why $M_{0,\infty}$ is natural is that $M_{0,\infty}$ is exactly the submap of $M_{-\infty,\infty}$ explored by the bi-infinite KMSW procedure after time 0; see Lemma~\ref{lemma:local-limit-res-2}.\\

Finally, we give the definition of the Busemann function.

\begin{definition}\label{defn-busemann-geo} 
Fix any $\XDP\in\{\op{LDP},\op{SDP}\}$. Let $M$ be an infinite random planar map equipped with an acyclic orientation. Let $\{u_k\}_{k\in\mcl{K}}$ be a collection of vertices in $M$ where $\mcl{K}$ is a sub-interval of $\BB Z$ containing $0$. We say that the \textbf{Busemann function of $M$ along $\{u_k\}_{k\in\mcl{K}}$} exists if the following is true almost surely. 
\begin{enumerate}[leftmargin=*,label=(\arabic*)]
\item\label{condition:existence of w} First, there exists a sequence of distinct vertices $\{w_{j}\}_{j\in\BB{Z}_{\geq 1}}$ in $M$ such that for each $k\in\mcl{K}$, $0<\op{XDP}_{M}(u_{k},w_{j})<\infty$ for all sufficiently large $j\in\BB{Z}_{\geq 1}$.
\item\label{condition:Busemann function} Second, there exists a unique function 
\begin{equation}\label{eq:Busemann Y}
\mcl U :  \mcl{K} \to \BB Z,    
\end{equation}
called the Busemann function of $M$ along $\{u_{k}\}_{k\in\mcl{K}}$, such that $\mcl U(0) = 0$, and for any $k,k' \in \mcl{K}$ and any sequence $\{w_j\}_{j\in\BB Z_{\geq 1}}$ satisfying the condition in \ref{condition:existence of w}, we have 
\begin{equation}\label{eqn-busemann-lim-2}
\mcl U(k') -\mcl U(k) = \XDP_{M}(u_{k'} , w_j) - \XDP_{M}(u_{k } , w_j) ,\quad \text{for all sufficiently large }j\geq 1.
\end{equation}   
\end{enumerate}
\end{definition}

\vspace{-0.5cm}
\subsection{Main results}\label{subsec:main result}
Let $\{x_k\}_{k\in\BB Z}$ be the vertices on the boundary $\beta_{0}^{R}\cup\{\lambda_{0}\}\cup\beta_{0}^{L}$ of $M_{0,\infty}$ that have an outgoing edge in $M_{0,\infty}$, enumerated in directed order (i.e., from west to east) so that $\lambda_0$ points from $x_{0}$ to $x_{1}$. See Figure~\ref{fig-bipolar} for an illustration. In particular, there is always a directed path starting from each boundary vertex $x_k$. We also remark that almost surely, all the vertices along the right boundary $\beta_{0}^{R}$ have an outgoing edge along $\beta_{0}^{R}$, while if the encoding KMSW walk of $M_{0,\infty}$ with step distribution $\nu$ is allowed to have steps of size $(-x, y)$ with $x \geq  2$, then not all of the vertices along the left boundary $\beta_0^L$ have an outgoing edge; see Remark~\ref{rem:no out going edge} for more explanations.

\begin{theorem}\label{thm-busemann}
Let $\XDP \in \{\op{LDP}, \op{SDP}\}$, and let $\{x_k\}_{k\in\BB Z}$ be the boundary vertices of $M_{0,\infty}$ as above. Then the Busemann function $\mcl{X}:\BB{Z}\to\BB{Z}$ of $M_{0,\infty}$ along $\{x_{k}\}_{k\in\BB{Z}}$ almost surely exists in the sense of Definition~\ref{defn-busemann-geo}.
\end{theorem}

Theorem~\ref{thm-busemann} is the generalization of \cite[Theorem 1.4]{bg-bipolar-directed}. We prove Theorem~\ref{thm-busemann} by showing (Proposition~\ref{prop-cut-vertex-gen}) that there exists an infinite subsequence of cut vertices $\{x_{j_{m}}\}_{m\in\BB Z_{\geq 1}}$ (Definition~\ref{def-cut-vertex-gen}) such that for any $k\in\Z$ and sufficiently large $m\geq M(k)$, any sufficiently long (depending on $k$ and $m$) directed path in $M_{0,\infty}$ starting from $x_{k}$ has to cross $x_{j_{m}}$. In particular, this implies (Lemma~\ref{lem:coalescence of geodesics}) that for any $k,k'\in\Z$, the unique leftmost (resp.\ rightmost) XDP geodesics in $M_{0,\infty}$ from $x_{k}$ to $\infty$ and from $x_{k'}$ to $\infty$ (Definition~\ref{def-infinite-geo}) eventually coalesce, i.e.~we have coalescence of leftmost (resp.\ rightmost) XDP geodesics. That said, we remark that we do not get good bounds on how long it takes geodesics to merge, so our results do not imply confluence for a subsequential limiting object.\\

Our next main result gives several qualitative properties of the increments of the Busemann function $\mcl X$ in Theorem~\ref{thm-busemann}.
\begin{theorem} \label{thm-busemann-property}
Let $\XDP \in \{\op{LDP} , \op{SDP}\}$, and let $\mcl X$ be the Busemann function as in Theorem~\ref{thm-busemann}. Then the following properties hold.
\begin{enumerate}[label=(\roman*),ref=(\roman*),leftmargin=*]
\item \label{item-busemann-ind} \textbf{Independent increments.} The increments $\big\{\mcl X(k) - \mcl X(k-1)\big\}_{k\in\BB Z}$ are independent.
\item \label{item-busemann-stationary} \textbf{Stationary increments.} The increments $\big\{\mcl X(k) - \mcl X(k-1)\big\}_{k \geq 1}$ all have the same distribution, and the increments $\big\{\mcl X(k) - \mcl X(k-1)\big\}_{k \leq 0}$ all have the same distribution.
\item \label{item-busemann-pos} \textbf{Bounds on the increments for $k\geq 1$.} In the $\rm{LDP}$ case, $\mcl X(k) - \mcl X(k-1)  \leq -1$ for all $k\geq 1$. In the $\rm{SDP}$ case, $\mcl X(k) - \mcl X(k-1) \geq -1$ for all $k\geq 1$. 
\item \label{item-busemann-sup} \textbf{Non-trivial support.} The support of $\mcl X(1)$ is not a singleton.
\end{enumerate} 
\end{theorem}

Theorem~\ref{thm-busemann-property}\ref{item-busemann-ind}-\ref{item-busemann-pos} are the generalizations of \cite[Theorem 1.7(i)-(iii)]{bg-bipolar-directed}. We remark that Theorem~\ref{thm-busemann-property}\ref{item-busemann-sup} is just a technical fact\footnote{The same technical fact also holds for $\mcl{X}(-1)$ but it is not necessary for our proofs.} that will be useful in \cite{BGW26b}. In addition, the symmetry \cite[Theorem 1.7(iv)]{bg-bipolar-directed} cannot be generalized to our much more general setting. The proof ideas for Theorem~\ref{thm-busemann-property} are the following.
\begin{enumerate}[leftmargin=*,label=(\arabic*)]
\item\label{idea:independent} The independent increments property in Theorem~\ref{thm-busemann-property}\ref{item-busemann-ind} follows from a combination of the strong Markov property of the encoding KMSW walk of $M_{0,\infty}$ and the conditional independence property in Lemma~\ref{lem-lr-ind} which says the following: Consider the leftmost (resp.\ rightmost) XDP geodesic in a random $\Omega$-weighted bipolar-oriented planar map with given boundary lengths and of Boltzmann-distributed size from its source to its sink. Then this XDP geodesic cuts the map into two pieces that are conditionally independent given the length of the XDP geodesic.
\item\label{idea:stationary} The stationary increments property in Theorem~\ref{thm-busemann-property}\ref{item-busemann-stationary} follows from the strong Markov property of the encoding KMSW walk of $M_{0,\infty}$.
\item\label{idea:bound} The deterministic bounds in Theorem~\ref{thm-busemann-property}\ref{item-busemann-pos} are immediate since $\{\lambda_{0}\}\cup\beta_0^R$, the right boundary of $M_{0,\infty}$, is an infinite directed path in $M_{0,\infty}$.
\item\label{idea:support} The non-trivial support in Theorem~\ref{thm-busemann-property}\ref{item-busemann-sup} follows from the assumption \eqref{eq:ass-weights-1}.
\end{enumerate}
\smallskip

\begin{figure}
\begin{center}
\includegraphics[width=0.7\textwidth]{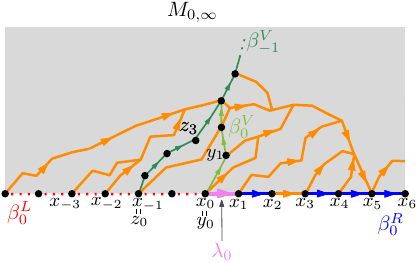}  
\caption{\label{fig-geo-slice}   The light green (resp.\ dark green) path is the leftmost directed path $\beta_{0}^{V}$ (resp.\ $\beta_{-1}^{V}$) from the \emph{starting} vertex of the root edge $\lambda_0$ (resp.\  from the vertex $x_{-1}$)  to $\infty$. Some directed $\XDP$ geodesics are plotted in orange. }
\end{center}
\vspace{-0.5cm}
\end{figure}

The next proposition will be useful in \cite{BGW26b}. Roughly speaking, we deduce the counterparts of Theorems~\ref{thm-busemann} and \ref{thm-busemann-property} for vertices along another natural interface in $M_{0,\infty}$. 

Let $\beta_{0}^{V}$ be the leftmost directed path in $M_{0,\infty}$ from the \emph{starting} vertex $x_{0}$ of the root edge $\lambda_0$ to $\infty$; see the light green path in Figure~\ref{fig-geo-slice}. We label the vertices along $\beta_{0}^{V}$ in directed order (i.e.~from south to north) by $\{y_k\}_{k\in\BB Z_{\geq 0}}$ so that $y_0=x_0$.  Similarly, let $\beta_{-1}^{V}$ be the leftmost directed path from $x_{-1}$ to $\infty$; see the dark green path in Figure~\ref{fig-geo-slice}. We label the vertices along $\beta_{-1}^{V}$ in directed order (i.e.~from south to north) by $\{z_k\}_{k\in\BB Z_{\geq 0}}$ so that $z_0=x_{-1}$.

\begin{proposition}\label{prop-busem-vert}
Let $\XDP \in \{\op{LDP},\op{SDP}\}$, and let $\{y_{k}\}_{k\in\BB{Z}_{\geq 0}}$ be as above. Then the Busemann function $\mcl Y : \BB Z_{\geq 0} \to \BB Z$ of ${M}_{0,\infty}$ along $\{y_{k}\}_{k\in\BB{Z}_{\geq 0}}$ almost surely exists in the sense of Definition~\ref{defn-busemann-geo}, and the following properties hold. 
\begin{enumerate}[leftmargin=*,label=(\roman*)]
\item\label{Y:independent} The increments $\big\{\mcl{Y}(k)-\mcl{Y}(k-1)\big\}_{k\geq 1}$ are independent.
\item\label{Y:stationary} The increments $\big\{\mcl{Y}(k)-\mcl{Y}(k-1)\big\}_{k\geq 1}$ all have the same distribution.
\item\label{Y:bound} In the $\rm{LDP}$ case, $\mcl{Y}(k) - \mcl{Y}(k-1)  \leq -1$ for all $k\geq 1$. In the $\rm{SDP}$ case, $\mcl{Y}(k) - \mcl{Y}(k-1) \geq -1$ for all $k\geq 1$. 
\item\label{Y:support} The support of $\mcl Y(1)$ is not a singleton.
\item\label{Y:independent of X} The Busemann function $\mcl Y$ is independent of the Busemann function $\mcl X|_{[0,\infty)}$ in Theorem~\ref{thm-busemann}. 
\end{enumerate}

\noindent Similarly, let $\{z_{k}\}_{k\in\BB{Z}_{\geq 0}}$ be as above. Then the Busemann function $\mcl Y_{-1} : \BB Z_{\geq 0} \to \BB Z$ of ${M}_{0,\infty}$ along $\{z_{k}\}_{k\in\BB{Z}_{\geq 0}}$ almost surely exists in the sense of Definition~\ref{defn-busemann-geo}. Furthermore, $\mcl Y_{-1}\stackrel{d}{=}\mcl Y$.
\end{proposition}

The ideas behind all the results in Proposition~\ref{prop-busem-vert}, except for the independence property in Item~\ref{Y:independent of X} and the last claim that $\mcl Y_{-1}\stackrel{d}{=}\mcl Y$, are the same as their counterpart results in Theorems~\ref{thm-busemann} and \ref{thm-busemann-property}. That said, instead of repeating the same arguments, we deduce these results as corollaries of  Theorems~\ref{thm-busemann} and \ref{thm-busemann-property} by using a reflection symmetry of $(M_{-\infty,\infty},\lambda_{0})$. After a reflection on $\BB{C}$, the map $(M_{-\infty,\infty},\lambda_{0})$ becomes an infinite $\Omega^{*}$-weighted bipolar-oriented planar map $(\overline{M}_{-\infty,\infty},\overline{\lambda}_{0})$ with weights $\Omega^{*}=(\omega^{*}_{a,b})_{a,b\geq 1}$ where $\omega^{*}_{a,b}=\omega_{b,a}$ for all $a,b\geq 1$; see Lemma~\ref{lem:symmetry of infinite map}. In addition, the roles of leftmost directed paths and rightmost directed paths are exchanged after the reflection. Note that the assumptions~\eqref{eq:ass-weights-1}-\eqref{eq:ass-weights-3} are also satisfied for $\Omega^{*}$. As a result, we can apply Theorems~\ref{thm-busemann} and~\ref{thm-busemann-property} on $(\overline{M}_{-\infty,\infty},\overline{\lambda}_{0})$ to obtain results for $\mcl{Y}$ on  $(M_{-\infty,\infty},\lambda_{0})$.

Finally, the independence property in \ref{Y:independent of X} follows from the conditional independence property in Lemma~\ref{lem-lr-ind}, and the last claim $\mcl Y_{-1}\stackrel{d}{=}\mcl Y$ follows from the strong Markov property of the encoding KMSW walk of $M_{0,\infty}$. (We recall that Lemma~\ref{lem-lr-ind} and the strong Markov property are already important ingredients in the proofs of the independent and stationary increments properties in Theorem~\ref{thm-busemann-property}\ref{item-busemann-ind} and \ref{item-busemann-stationary}; see the remarks in \ref{idea:independent} and \ref{idea:stationary}.)

\subsection{Notation}\label{subsec:notation}
For every planar map $\frk{m}$, we use $\mcl V(\frk m)$, $\mcl E(\frk m)$, and $\mcl F(\frk m)$ to denote the sets of vertices, edges, and non-external faces of $\frk m$, respectively. For every directed edge $e$, we use $e^{-}$ (resp.\ $e^{+}$) to denote the initial (resp.\ terminal) vertex of $e$. For every set $A$, we use $\#A$ to denote the cardinality of $A$.

\section{Combinatorial and probabilistic preliminaries}\label{sect:KMSW}
In this section, we discuss some combinatorial and probabilistic results for the bipolar-oriented planar maps. The central combinatorial result is the KMSW procedure, whose finite version is discussed in Section~\ref{subsec:kmsw} and whose infinite version is discussed in Section~\ref{subsec:inf-maps}. The central probabilistic result is the conditional independence property discussed in Section~\ref{subsec:conditional independence}.\\

The exposition in this section follows closely~\cite[Section 3]{bg-bipolar-directed}, except that we consider general bipolar-oriented planar maps rather than only triangulations. Recall that we assume all planar maps in this paper are equipped with an acyclic orientation of their edges and are drawn in the plane with the edges oriented from south-west to north-east. Recall also Section~\ref{subsec:notation} for notation.

\subsection{The KMSW procedure for finite bipolar-oriented planar maps}\label{subsec:kmsw}
A key tool in the study of bipolar-oriented planar maps is the \textbf{Kenyon-Miller-Sheffield-Wilson (KMSW)} bijection in~\cite{kmsw-bipolar}, which encodes a bipolar-oriented planar map by means of a walk on $\BB Z^2$. 
The encoding walk has increments in\footnote{The map obtained via the KMSW procedure in our setting is reflected so that the left and right boundaries are swapped as compared to the map in~\cite{kmsw-bipolar}. 
This is to make it so that the first (resp.\ second) coordinate of the encoding walk corresponds to the left (resp.\ right) boundary length, as in the continuum setting of~\cite{wedges}. Moreover, in this paper, we decided to draw all the maps with the orientation going from west to east (instead of from south to north as in~\cite{kmsw-bipolar}) in order to have horizontal (instead of vertical) boundaries in the figures.
} 
\begin{equation}\label{eq:set-steps}
\mcl I=\left\{(1,-1)\right\}\cup \left\{(-x,y) : x,y\in \BB Z_{\geq 0} \right\}.
\end{equation}
In this subsection, we explain how to construct a map from a walk in the KMSW bijection using an inductive procedure called the KMSW procedure; see Definition~\ref{def-kmsw}. We will actually consider a slightly more general setting that puts no constraint on the encoding walk. (In particular, the walk does not need to be restricted to a cone.) In line with this generalization, the encoded planar map is also allowed to have missing edges; see Definitions~\ref{defn:planar-map-with-missing-edges} and~\ref{defn:bound-edges}. As a special case of our KMSW procedure, the standard KMSW bijection in \cite{kmsw-bipolar} is reviewed in Theorem~\ref{thm:kmsw bijection}, which leads to the probabilistic intepretation in Corollary~\ref{cor:walk-encoding}. Finally, properties of the KMSW procedure are proved in Lemmas~\ref{lem:four boundary} and~\ref{lem:same endpoint characterization}. All the walks and their associated maps in this subsection are finite, and the infinite case will be discussed in the next subsection.\\
 
We first introduce the following definitions.
  
\begin{definition}\label{defn:planar-map-with-missing-edges}
A \textbf{planar map with missing edges} is a planar map $\frk m$ with two types of edges: \textbf{missing} and \textbf{non-missing} edges. (We often refer to non-missing edges simply as edges. We also allow the case when there are no edges or no missing edges.) The missing edges are always on the boundary of the external face of $\frk m$ and are \emph{not} considered to be part of $\mcl E(\frk m)$. The size $s(\frk{m})$ of a planar map $\frk{m}$ with missing edges is the number of non-missing edges in $\frk{m}$.
A \textbf{directed planar map with missing edges}  is a planar map $\frk m$ with missing edges equipped with an orientation of the edges in $\mcl E(\frk m)$ that is acyclic. (In particular, missing edges are \emph{not} oriented.) 
\end{definition}

\begin{figure}[t]
\begin{center}
\includegraphics[width=1\textwidth]{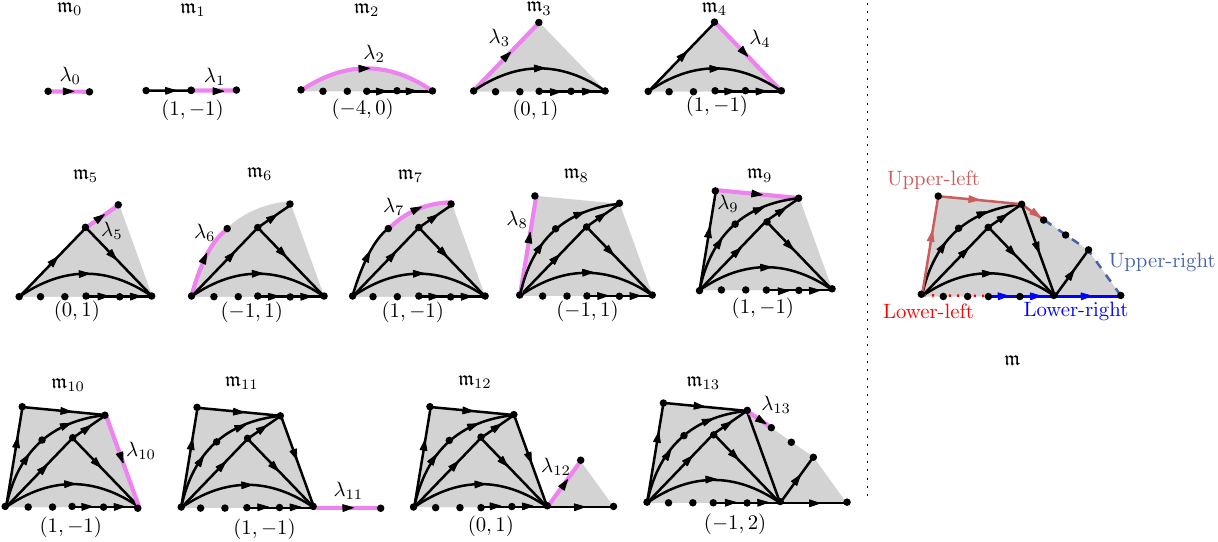}  
\caption{\label{fig-kmsw}  
\textbf{Left:} The directed maps with missing edges $\frk{m}_0,\dots, \frk{m}_{13}$ built from the KMSW procedure for a walk with 13 steps. For convenience, the lower boundary edges are drawn along a horizontal line. The steps of the walk are shown underneath the maps. The active edges $\lambda_{j}$ are shown in violet. All edges are oriented from west to east.
\textbf{Right:} The final map $\frk{m} = \frk{m}_{13}$ with its four special boundary segments shown in different colors. Note that edges along the upper-left and lower-right boundary belong to $\frk{m}$, but edges along the lower-left and upper-right boundary do not.} 
\end{center}
\vspace{-0.5cm}
\end{figure}

See the right-hand side of Figure~\ref{fig-kmsw} for an illustration. We stress that for any directed planar map $\frk{m}$ with missing edges, a vertex in $\frk{m}$ is called a \textbf{source} (resp.\ \textbf{sink}) in $\frk{m}$ means that it has no incoming (resp.\ outgoing) \emph{non-missing} edges in $\frk{m}$.

The \emph{finite} planar maps $\frk m$ with missing edges considered in this paper will always have the boundary of their external face consisting of four (possibly empty)  sets of consecutive all missing or all non-missing edges. When the four sets are all non-empty, they alternate between missing and non-missing types. See again the right-hand side of Figure~\ref{fig-kmsw} for an illustration.

\begin{definition}\label{defn:bound-edges}
Given an arbitrary \emph{finite} oriented planar map $\frk m$ with missing edges, make the following definitions. 
\begin{itemize}[leftmargin=*]
\item The \textbf{upper-left} (resp.\ \textbf{lower-right}) \textbf{boundary} of $\frk m$, denoted by $\pul\frk{m}$ (resp.\ $\plr\frk{m}$), is the set of edges $e\in\mcl E(\frk m)$ lying on the boundary of the external face of $\frk m$  which are oriented so that the external face of $\frk m$ is  immediately to the left (resp.\ right) of $e$. For all of the maps we consider, all the edges in $\pul\frk{m}$ (resp.\ $\plr\frk{m}$) will form a non-degenerate directed simple path. 
\item The \textbf{upper-right} (resp.\ \textbf{lower-left}) \textbf{boundary} of $\frk m$, denoted by $\pur\frk{m}$ (resp.\ $\pll\frk{m}$), is the set of consecutive \emph{missing} edges $e\notin\mcl E(\frk m)$ between the terminal (resp.\ initial) vertex of the upper-left boundary $\pul\frk{m}$ and the terminal (resp.\ initial) vertex of the lower-right boundary $\plr\frk{m}$. For all of the maps we consider, all the edges in $\pur\frk{m}$ (resp.\ $\pll\frk{m}$) will form a possibly degenerate simple path. In particular, when $\pur\frk{m}$ (resp.\ $\pll\frk{m}$) is empty, this path degenerates into the single terminal (resp.\ initial) vertex of $\plr\frk{m}$.  
\end{itemize}
When the orientation of  $\frk m$ is bipolar and there are no missing edges, we simply call the upper-left boundary \textbf{left boundary} and the lower-right boundary \textbf{right boundary}.
\end{definition}
See again the right-hand side of Figure~\ref{fig-kmsw} for an illustration. We stress that Definition~\ref{defn:planar-map-with-missing-edges} allows infinite (directed) planar maps with missing edges, while Definition~\ref{defn:bound-edges} only considers finite maps. Including infinite maps in Definition~\ref{defn:bound-edges} would add some unnecessary technicalities.\\

We then introduce the KMSW procedure. Below, our \emph{finite} oriented planar maps (with possibly missing edges) will often have a single distinguished edge on the upper-left boundary of the map, called the \textbf{active edge} of the map. Note that, in particular, the active edge is in $\mcl E(\frk m)$.

Recall that for $a,b\in\BB{Z}_{\geq 1}$, a face in a bipolar-oriented planar map is of type $(a,b)$ if its left boundary path has $a$ edges and its right boundary path has $b$ edges. Roughly speaking, under the KMSW procedure, each step in the encoding walk corresponds to an edge in the associated map, and for every $x,y\in\BB{Z}_{\geq 0}$, each step $(-x,y)$ in the encoding walk corresponds to a face of type $(y+1,x+1)$ in the associated map.

\begin{definition}[KMSW procedure] \label{def-kmsw}
Fix any $n\in\BB{Z}_{\geq 0}$. Let $\frk Z : \BB{Z}\cap[0,n] \to\BB Z^2$ be a two-dimensional walk with increments 
\begin{equation}\label{eq:increments in I}
\frk Z(j) -\frk Z(j-1) \in \mcl I,\quad\text{for all }1\leq j\leq n.
\end{equation}
The \textbf{KMSW procedure} builds a planar map $\frk{m}=\frk{m}_{n}$ of size $n+1$ with missing edges and an acyclic orientation from $\frk Z$ through the following inductive procedure. See Figure~\ref{fig-kmsw} for an illustration. 

Let $(\frk m_0,\lambda_0)$ be the map consisting of a single directed active edge $\lambda_0$. The only non-empty boundaries of $\frk{m}_{0}$ are the upper-left boundary $\pul\frk{m}_{0}$ and the lower-right boundary $\plr\frk{m}_{0}$, which are both equal to $\{\lambda_{0}\}$. Assume that $\lambda_
{0}$ is drawn in the plane so that it is oriented from west to east. 

Inductively, suppose $j\in [1,n]\cap\BB Z$ and a planar map $(\frk m_{j-1},\lambda_{j-1})$ with missing edges, an acyclic orientation and an active edge $\lambda_{j-1} \in \mcl E(\frk m_{j-1})$ has been defined and drawn in the plane so that all its edges are oriented from south-west to north-east. 
We let $(\frk m_j,\lambda_{j})$ be the planar map with missing edges, an acyclic orientation and an active edge obtained from $(\frk m_{j-1},\lambda_{j-1})$ as follows.
\begin{enumerate}[leftmargin=*,label=(\arabic*)]
\item\label{step:(1,-1)} If $\frk Z(j) - \frk Z(j-1) = (1,-1)$, we construct $(\frk m_j,\lambda_{j})$ in the following way.
\begin{enumerate}[leftmargin=*,label=(\alph*)]
\item\label{step (1,-1):not empty} If the upper-right boundary $\pur\frk m_{j-1}$ is not empty, we consider the missing edge of $\pur\frk m_{j-1}$ immediately to the east of $\lambda_{j-1}$ and construct $(\frk m_j,\lambda_{j})$ by adding this edge  to the set of edges of $\frk m_{j-1}$, orienting this edge from west to east, and setting $\lambda_{j}$ equal to this new edge. See, for instance, how the map $\frk m_4$ is obtained from the map $\frk m_3$ in \cref{fig-kmsw}.
    
\item\label{step (1,-1):empty} Otherwise, we construct $(\frk m_j,\lambda_{j})$ by adding to the set of edges of $\frk m_{j-1}$ a new active edge $\lambda_{j}$ oriented from west to east, whose initial vertex coincides with the terminal vertex of $\lambda_{j-1}$. Note that $\lambda_{j}$ does not lie on the boundary of any non-external face of $\frk m_{j}$. See, for instance, how the map $\frk m_{11}$ is obtained from the map $\frk m_{10}$ in \cref{fig-kmsw}.
\end{enumerate}

\item\label{step:(-x,y)} If $\frk Z(j) - \frk Z(j-1)= (-x,y)$ for some $x,y\in\BB Z_{\geq 0}$, we construct $(\frk m_j,\lambda_j)$ by adding to $\frk m_{j-1}$ a new face $f_j$ of type $(y+1,x+1)$ as follows.
\begin{enumerate}[leftmargin=*,label=(\alph*)]
\item\label{step (-x,y):enough} If the upper-left boundary $\pul\frk{m}_{j-1}$, excluding $\lambda_{j-1}$, contains at least $x$ edges, the path formed by $\lambda_{j-1}$ together with the $x$ edges immediately to the west of $\lambda_{j-1}$ forms the right boundary of $f_j$; while the left boundary of $f_j$ is formed by a new path of $y+1$ edges, with the first edge being $\lambda_{j}$ and the remaining $y$ edges being all new missing edges. See, for instance, how the map $\frk m_6$ is obtained from the map $\frk m_5$ or how the map $\frk m_{13}$ is obtained from the map $\frk m_{12}$  in \cref{fig-kmsw}.
\item\label{step (-x,y):not enough} Otherwise, if the upper-left boundary $\pul\frk{m}_{j-1}$, excluding $\lambda_{j-1}$, contains $s<x$ edges, the path formed by $\lambda_{j-1}$ together with the $s$ edges immediately to the west of $\lambda_{j-1}$ and $x-s$ new missing edges forms the right boundary of $f_j$; while the left boundary of $f_j$ is formed by a new path of $y+1$ edges, with the first edge being $\lambda_{j}$ and the remaining $y$ edges being all new missing edges. See, for instance, how the map $\frk m_2$ is obtained from the map $\frk m_1$ in \cref{fig-kmsw}. 
\end{enumerate}
\end{enumerate}
We finally set $\frk m = \frk m_n$. 
\end{definition}

\begin{remark}\label{rem:no out going edge}
Suppose that in Case~\ref{step:(-x,y)}\ref{step (-x,y):not enough} of Definition~\ref{def-kmsw}, we have $s\leq x-2$. See, for instance, how the map $\frk{m}_{2}$ is constructed from the map $\frk{m}_{1}$ in Figure~\ref{fig-kmsw}. In this case, the right boundary of $f_{j}$ contains $x-s\geq 2$ missing edges, which all lie on the lower-left boundary $\pll\frk{m}_{j}$. In addition, every internal vertex of the newly added chain of $x-s$ missing edges has no outgoing edge in $\mathfrak m_j$. Furthermore, for each such vertex, it will never have any outgoing edge no matter how the KMSW procedure proceeds after obtaining $\frk{m}_{j}$. 

This is the main reason behind the remark above Theorem~\ref{thm-busemann} regarding vertices along the left boundary $\beta_{0}^{L}$ of $M_{0,\infty}$ without an outgoing edge. Recall the distribution $\nu$ and the map $(M_{0,\infty},\lambda_{0})$ from Section~\ref{sect:orient}. Later on, we will generalize Definition~\ref{def-kmsw} into the infinite KMSW procedure in Definition~\ref{def:infinite KMSW} by taking a limit. We will then prove in Lemma~\ref{lemma:local-limit-res-2}  that $(M_{0,\infty},\lambda_{0})$ can be obtained by applying this infinite KMSW procedure to the random walk $\mcl{Z}|_{[0,\infty)}:\BB{Z}_{\geq 0}\to\BB{Z}^{2}$ starting at $(0,0)$ and with i.i.d.~steps of distribution $\nu$. Now, if $\nu$ has positive weights on the set of steps of size $(-x,y)$ with $x\geq 2$, then almost surely, the situation described in the previous paragraph will happen infinitely many times in this infinite KMSW procedure, creating vertices on $\beta_{0}^{L}$ that do not have an outgoing edge in $M_{0,\infty}$. (The proof is omitted for the sake of brevity.) On the other hand, clearly the situation described in the previous paragraph will not happen in this infinite KMSW procedure if $\mcl{Z}$ only has steps $(-x,y)$ with $x\leq 1$. 
\end{remark}

In Definition~\ref{def-kmsw}, the map $\frk m$ produced by the KMSW procedure depends only on the increments of $\frk Z$, so it is unchanged if we replace $\frk Z$ by $\frk Z  + z$ for any $z\in\BB Z^2$. We remark that the KMSW procedure is indeed a bijection. The inverse bijection is a generalization of \cite[Section 2.1]{kmsw-bipolar}; see also \cite[Definition 3.7]{bg-bipolar-directed}. We omit the details for the sake of brevity. For this work, we only need the following KMSW bijection introduced in \cite{kmsw-bipolar}.

\begin{theorem}[KMSW bijection, {\cite[Theorem 2]{kmsw-bipolar}}]\label{thm:kmsw bijection}
For every $n,\ell,r\in\Z_{\geq 1}$, the KMSW procedure in Definition~\ref{def-kmsw} that maps a walk $\frk Z : \BB{Z}\cap[0,n-1] \to\BB Z^2$ to a map $\mathfrak{m}=\mathfrak{m}_{n-1}$ restricts to a bijection between the following two sets.
\begin{itemize}[leftmargin=*,labelsep=0.3em]
\item Walks with increments in $\mcl I$ that start at $(0,0)$, end at $(\el-1,-r+1)$, have $n-1$ total steps, and always stay in $[0,\infty)\times[-r+1,\infty)$.
\item Bipolar-oriented planar maps\footnote{We stress that these maps have no missing edges.} of size $n$ with left boundary length $\ell$ and right boundary length $r$.
\end{itemize}
\end{theorem}

As a corollary of Theorem~\ref{thm:kmsw bijection}, we encode the random $\Omega$-weighted bipolar-oriented planar map of a fixed size in Definition~\ref{defn:doub-or-map-1} via the above KMSW bijection by a random walk on $\Z^{2}$ with i.i.d.~steps of distribution $\nu$ in \eqref{eq:nu-distrib}, up to a certain conditioning. Let $\mcl{Z}:\BB{Z}\to\BB{Z}^{2}$ be a random walk on $\BB{Z}^{2}$ with i.i.d.~increments in $\mcl{I}$ of distribution $\nu$ in \eqref{eq:nu-distrib}. We further assume $\mcl{Z}(0)=(0,0)$. In light of Theorem~\ref{thm:kmsw bijection}, for all $n,\ell,r\in\BB{Z}_{\geq 1}$, define the event
\begin{equation}\label{eq:def of E}
E(n,\ell,r):= \Big\{\mcl{Z}(n-1)=(\ell-1,-r+1), \big\{\mcl{Z}(j)\big\}_{0\leq j\leq n-1}\subseteq [0,\infty)\times [-r+1,\infty)\Big\}.   
\end{equation}

\begin{corollary}\label{cor:walk-encoding}
Fix any $n,\ell,r\in \BB Z_{\geq 1}$. Let $\Omega=(\omega_{a,b})_{a,b\geq 1}$ be the set of weights in Definition~\ref{defn:doub-or-map-1} satisfying \eqref{eq:ass-weights-1}-\eqref{eq:ass-weights-3}, and let $\nu$ be the step distribution in \eqref{eq:nu-distrib} (which, as a consequence, satisfies \eqref{eq:moment assumption}). Assume that $\BB{P}\big[E(n,\ell,r)\big]>0$ where $E(n,\ell,r)$ is defined as in \eqref{eq:def of E}. 

Then, conditioning on $E(n,\ell,r)$, the image $M_n$ of $\mcl Z|_{[0,n-1]}$ under the KMSW procedure in Definition~\ref{def-kmsw} has the distribution of a random $\Omega$-weighted bipolar-oriented planar map of size $n$ with $\el$ left boundary edges and $r$ right boundary edges in Definition~\ref{defn:doub-or-map-1}. 

In particular, the normalizing constant $C_{n,\ell,r}>0$ in \eqref{eq:distr-stbilized} is equal to $\BB{P}\big[E(n,\ell,r)\big]/c^{n-1}$ where $c=(1+\sum_{a,b\geq 1}\omega_{a,b})^{-1}<\infty$ as in \eqref{eq:def of c}.
\end{corollary}

\begin{proof}
Recall that $\mcl M_{n,\ell,r}$ denotes the set of bipolar-oriented planar maps having $n$ total edges, $\ell$ left boundary edges, and $r$ right boundary edges. Then by Theorem~\ref{thm:kmsw bijection}, under the event $E(n,\ell,r)$, the image $M_{n}$ of $\mcl Z|_{[0,n-1]}$ under the KMSW procedure almost surely belongs to $\mcl{M}_{n,\ell,r}$. This also implies that $\mcl{M}_{n,\ell,r}$ is non-empty.

Consider an arbitrary bipolar-oriented planar map $\frk m\in\mcl{M}_{n,\ell,r}$. By Theorem~\ref{thm:kmsw bijection}, this map is associated via the KMSW procedure with a unique walk $\frk Z : [0,n-1]\cap\BB{Z} \to \BB Z^2$ having increments in $\mcl I$ that starts from $(0,0)$, ends at $(\ell-1,-r+1)$, and always stays in $[0,\infty) \times [-r+1,\infty)$. In addition, we have
\begin{equation}\label{eq:probability of map from walk}
\begin{split}
\BB{P}[M_{n}&=\frk{m}\mid E(n,\ell,r)]=\BB P\big[\mcl Z|_{[0,n-1]}=\frk Z\mid E(n,\ell,r)\big]\\
&=\frac{1}{\BB{P}\big[E(n,\ell,r)\big]}\prod_{j\in \BB{Z}\cap[1,n-1]} \nu\big(\frk Z(j)-\frk Z(j-1)\big).
\end{split}
\end{equation}
For all $x,y\in\Z_{\geq 0}$ or $x=y=-1$, write $\#(-x,y)$ as the number of steps $(-x,y)$ in the walk $\frk{Z}$. Then clearly the sum of $\#(-x,y)$ over $x,y\in\BB{Z}_{\geq 0}$ and $x=y=-1$ equals $n-1$. As a result, it follows from \eqref{eq:def of c} and \eqref{eq:nu-distrib} that the right hand side of \eqref{eq:probability of map from walk} is further equal to
\begin{equation}\label{eq:probability of map from walk further}
\frac{1}{\BB{P}\big[E(n,\ell,r)\big]}c^{\#(1,-1)}\cdot\prod_{x,y\in\BB{Z}_{\geq 0}}(c\,\omega_{y+1,x+1})^{\#(-x,y)}=\frac{c^{n-1}}{\BB{P}\big[E(n,\ell,r)\big]}\prod_{x,y\in\BB{Z}_{\geq 0}}(\omega_{y+1,x+1})^{\#(-x,y)}.
\end{equation}
Meanwhile, recall above Definition~\ref{defn:doub-or-map-1} that for all $a,b\in\BB{Z}_{\geq 1}$, a face $f$ in the bipolar-oriented planar map is of type $(a,b)$ if its left boundary path has $a$ edges and its right boundary path has $b$ edges. Then it follows from the KMSW procedure that for every $x,y\in\BB{Z}_{\geq 0}$, each $(-x,y)$ step of $\frk{Z}$ corresponds to a unique face of type $(y+1,x+1)$ in $\frk{m}$, and $\#(-x,y)$ equals the number of faces of type $(y+1,x+1)$ in $\frk{m}$. Combining this with \eqref{eq:probability of map from walk} and \eqref{eq:probability of map from walk further}, we finally obtain 
\begin{equation}\label{eq:conditional deistribution of Mn final}
\BB{P}[M_{n}=\frk{m}\mid E(n,\ell,r)]=\frac{c^{n-1}}{\BB{P}[E(n,\ell,r)]}\prod_{a,b\in\BB{Z}_{\geq 1}}(\omega_{a,b})^{f_{a,b}(\frk{m})}.
\end{equation}
The conclusion then follows from comparing \eqref{eq:conditional deistribution of Mn final} to \eqref{eq:distr-stbilized}.
\end{proof}

We then provide the following properties of the KMSW procedure. Recall from Definitions~\ref{defn:planar-map-with-missing-edges} and~\ref{defn:bound-edges} the definitions of the four boundaries $\pll\frk{m},\plr\frk{m},\pul\frk{m},\pur\frk{m}$ of a finite planar map $\frk{m}$ with missing edges.
\begin{lemma}\label{lem:four boundary}
Fix any $n\in\BB{Z}_{\geq 0}$. Let $\frk{Z}=(\frk{L},\frk{R}):\BB{Z}\cap[0,n]\to\Z^{2}$ be a two-dimensional walk with increments in $\mcl{I}$. For all $0\leq a\leq b\leq n$, let $\frk{m}_{a,b}$ be the planar map with missing edges and an acyclic orientation that is built from $\frk{Z}|_{[a,b]}$ by the KMSW procedure in Definition~\ref{def-kmsw}. Then the following holds. 
\begin{enumerate}[leftmargin=*,label=(\arabic*)]
\item\label{boundary:numbers} For every $0\leq a\leq b\leq n$, we have
\begin{equation}\label{eq:four boundary}
\begin{split}
&\#\pll\frk{m}_{a,b}=\frk{L}(a)-\min_{a\leq j\leq b}\frk{L}(j),\quad \#\plr\frk{m}_{a,b}=\frk{R}(a)-\min_{a\leq j\leq b}\frk{R}(j)+1,\\
&\#\pul\frk{m}_{a,b}=\frk{L}(b)-\min_{a\leq j\leq b}\frk{L}(j)+1,\quad \#\pur\frk{m}_{a,b}=\frk{R}(b)-\min_{a\leq j\leq b}\frk{R}(j).
\end{split}
\end{equation} 
\item\label{boundary:increasing-lower} For every $0\leq a\leq n$, the lower-left boundary $\pll \frk{m}_{a,b}$ (resp.\ lower-right boundary $\plr \frk{m}_{a,b}$) is increasing in $b\in [a,n]\cap\BB{Z}$.
\item\label{boundary:increasing-upper} For every $0\leq b\leq n$, the upper-left boundary $\pul \frk{m}_{a,b}$ (resp.\ upper-right boundary $\pur \frk{m}_{a,b}$) is decreasing in $a\in[0,b]\cap\BB{Z}$.
\item\label{boundary:souce or sink} For all $0\leq a\leq b\leq n$, every vertex on the lower-left boundary $\pll \frk{m}_{a,b}$ (resp.\ upper-right boundary $\pur \frk{m}_{a,b}$) is a source (resp.\ sink) in $\frk{m}_{a,b}$, i.e.~has no incoming (resp.\ outgoing) \emph{non-missing} edges in $\frk{m}_{a,b}$.
\end{enumerate}
\end{lemma}
\begin{proof}
Properties~\ref{boundary:numbers}, \ref{boundary:increasing-lower} and~\ref{boundary:souce or sink} all follow from Definition~\ref{def-kmsw} by fixing $a$ and applying an induction on $b$ that goes in increasing order. Property~\ref{boundary:increasing-upper} follows from Definition~\ref{def-kmsw} by fixing $b$ and applying an induction on $a$ that goes in decreasing order.
\end{proof}

The following lemma is also immediate from the finite KMSW procedure.

\begin{lemma}\label{lem:same endpoint characterization}
Fix any $n\in\BB{Z}_{\geq 0}$. Let $\frk{Z}=(\frk{L},\frk{R}):\BB{Z}\cap[0,n]\to\Z^{2}$ be a two-dimensional walk with increments in $\mcl{I}$, and let $\{(\frk{m}_{j},\lambda_{j})\}_{0\leq j\leq n}$ be the sequence of planar maps with missing edges, an acyclic orientation and an active edge associated with $\frk{Z}$ by the KMSW procedure in Definition~\ref{def-kmsw}. 

Then, for all $s\leq t$ in $\BB{Z}\cap[0,n]$, the active edges $\lambda_{s}$ and $\lambda_{t}$ have the same initial (resp.\ terminal) endpoint $\lambda_{s}^{-}=\lambda_{t}^{-}$ (resp.\ $\lambda_{s}^{+
}=\lambda_{t}^{+}$) if and only if 
\begin{equation}\label{eq:same endpoint characterization}
\frk{L}(s)=\frk{L}(t)=\min_{s\leq j\leq t}\frk{L}(j)\quad\big(\text{resp.\ }\frk{R}(s)=\frk{R}(t)=\min_{s\leq j\leq t}\frk{R}(j)\big).
\end{equation}
\end{lemma}
See Figure~\ref{fig-kmsw} left for an illustration.
\begin{proof}
By considering the KMSW procedure associated with $\frk{Z}|_{[s,t]}$, we only need to deal with the case $s=0$ and $t=n$. Because $\lambda_{0}^{-}=\lambda_{n}^{-}$ (resp.\ $\lambda_{0}^{+
}=\lambda_{n}^{+}$) if and only if 
\begin{equation}\label{eq:same endpoint characterization 0 and n}\#\pll\frk{m}_{n}=0\quad\text{and}\quad\#\pul\frk{m}_{n}=1\quad(\text{resp.\ }\#\plr\frk{m}_{n}=1\quad\text{and}\quad\#\pur\frk{m}_{n}=0),
\end{equation}
the conclusion follows from Lemma~\ref{lem:four boundary}\ref{boundary:numbers}.
\end{proof}

\subsection{Infinite KMSW procedure and the infinite \texorpdfstring{$\Omega$}{Omega}-weighted bipolar-oriented planar map}\label{subsec:inf-maps}

Recall the KMSW procedure in Definition~\ref{def-kmsw} for finite maps and walks. In this subsection, we generalize this inductive procedure to infinite maps and walks; see Definition~\ref{def:infinite KMSW}. We then use this infinite KMSW procedure to encode the infinite bipolar-oriented planar maps $(M_{-\infty,\infty},\lambda_{0})$ and $(M_{0,\infty},\lambda_{0})$ introduced in Section~\ref{sect:orient} that are constructed from the Benjamini-Schramm local limit of the random $\Omega$-weighted bipolar-oriented planar map of size $n$ as $n\to\infty$; see Proposition~\ref{prop:local-limit-res} and Lemma~\ref{lemma:local-limit-res-2}. Finally, properties of these infinite maps are proved in Lemmas~\ref{lem:symmetry of infinite map} and~\ref{lem:coalescence of leftmost and rightmost directed path}.\\

We first give the definition of the infinite KMSW procedure based on Definition~\ref{def-kmsw}. Recall the definition of a (possibly infinite) planar map with missing edges in Definition~\ref{defn:planar-map-with-missing-edges}. 

\begin{definition}[Infinite KMSW procedure]\label{def:infinite KMSW}
For every $n\in\BB{Z}$, the KMSW procedure can still be defined for $\frk Z : \BB Z_{\geq n} \to \BB Z^2$  with increments in $\mcl I=\big\{(1,-1)\big\}\cup\big\{(-x,y):x,y\in\BB{Z}_{\geq 0}\big\}$. In this case, for each $j\geq n$, we let $(\frk{m}_{n,j},\lambda_{j})$ be the finite map with an active edge built from $\frk{Z}|_{[n,j]}$ via the finite KMSW procedure of Definition~\ref{def-kmsw}, so that $(\frk{m}_{n,n},\lambda_{n})$ denotes the initial map consisting of a single active oriented edge $\lambda_{n}$. We then take $(\frk{m}_{n,\infty},\lambda_{n})$ as the increasing union of the maps $\big((\frk{m}_{n,j},\lambda_{j})\big)_{j\geq n}$, decorated with a root edge $\lambda_{n}$. When taking the increasing union, if a missing edge in $(\frk{m}_{n,j},\lambda_{j})$ is identified with a non-missing edge in $(\frk{m}_{n,j'},\lambda_{j'})$ for some $n\leq j\leq j'$, then it becomes a non-missing edge in $\frk{m}_{n,\infty}$. The same rule applies in the remainder of this definition.

Similarly, the KMSW procedure can still be defined for $\frk{Z}:\BB{Z}_{\leq n}\to \BB{Z}^{2}$ with increments in $\mcl{I}$. In this case, we repeat the definition in the last paragraph verbatim except that we replace $\frk{m}_{n,\infty}$ by $\frk{m}_{-\infty,n}$, replace $(\frk{m}_{n,j},\lambda_{j}),j\geq n$ with $(\frk{m}_{j,n},\lambda_{n}),j\leq n$, and replace $\frk{Z}|_{[n,j]}$ with $\frk{Z}|_{[j,n]}$.

The KMSW procedure can also be defined for bi-infinite walks $\frk Z : \BB Z \to \BB Z^2$ with increments in  $\mcl I$. In this case, for every $n\in\Z$, we construct the map $(\frk{m}_{n,\infty},\lambda_{n})$ decorated with the root edge $\lambda_{n}$ from $\frk Z |_{[n,\infty)}$ using the first paragraph. We then take $(\frk{m}_{-\infty,\infty},\lambda_{0})$, decorated with the root edge $\lambda_{0}$, as the increasing union of the maps $\big((\frk{m}_{n,\infty},\lambda_{n})\big)_{n\leq 0}$.
\end{definition}

\begin{remark}\label{rem:infinite KMSW mclZ}
To help the readers, we explain in more detail the construction in Definition~\ref{def:infinite KMSW} for the random walk $\mcl{Z}$ mentioned above. Recall from Definitions~\ref{defn:planar-map-with-missing-edges} and~\ref{defn:bound-edges} the definitions of the four boundaries $\pll\frk{m},\plr\frk{m},\pul\frk{m},\pur\frk{m}$ of a finite planar map $\frk{m}$ with missing edges.

The key feature for $\mcl{Z}$ is that its two coordinates oscillate between $-\infty$ and $\infty$ almost surely. That is, we have
\begin{equation}\label{eq:oscillate between infty}
\begin{split}
&\inf_{n\to\infty}\mcl{L}(n)=\inf_{n\to\infty}\mcl{L}(-n)=\inf_{n\to\infty}\mcl{R}(n)=\inf_{n\to\infty}\mcl{R}(-n)=-\infty,\quad\text{a.s.}\quad\text{and}\\
&\sup_{n\to\infty}\mcl{L}(n)=\sup_{n\to\infty}\mcl{L}(-n)=\sup_{n\to\infty}\mcl{R}(n)=\sup_{n\to\infty}\mcl{R}(-n)=\infty,\quad\text{a.s.}
\end{split}
\end{equation}
Fix any $n\in\BB{Z}$. Then Lemma~\ref{eq:four boundary}\ref{boundary:increasing-lower} implies that both the lower-left boundaries $\pll\frk{m}_{n,j}, j\geq n$ and the lower-right boundaries $\plr\frk{m}_{n,j},j\geq n$ are increasing sequences of sets. Thanks to Lemma~\ref{lem:four boundary}\ref{boundary:numbers} and \eqref{eq:oscillate between infty}, these two sequences of sets will increase to infinite sets as $j\to\infty$. The two limit infinite sets are respectively the infinite ``lower-left boundary'' $\pll\frk{m}_{n,\infty}$ and ``lower-right boundary'' $\plr\frk{m}_{n,\infty}$ of $\frk{m}_{n,\infty}$. On the other hand, again using Lemma~\ref{lem:four boundary}\ref{boundary:numbers}, \eqref{eq:oscillate between infty} implies that there are infinitely many $j\geq n$ such that the upper-left boundary $\pul\frk{m}_{n,j}$ only contains the current active edge $\lambda_{j}$, and that there are infinitely many $j\geq n$ such that the upper-right boundary $\pur\frk{m}_{n,j}$ is empty. Together with Definition~\ref{def-kmsw}, this implies that there is no edge or missing edge that can remain on the upper-left or upper-right boundary of $\frk{m}_{n,j}$ for infinite times. This further implies that $\frk{m}_{n,\infty}$ does not have a vertex with infinite degree, and that $\frk{m}_{n,\infty}$ does not have missing edges other than those in $\cup_{j\geq n}\pll\frk{m}_{n,j}$. In all, $\frk{m}_{n,\infty}$ is a half-plane infinite planar map with missing edges on $\pll\frk{m}_{n,\infty}$, whose boundary consists of edges in $\pll\frk{m}_{n,\infty}\cup\plr\frk{m}_{n,\infty}$.

Similarly, for every $n\in\BB{Z}$, $\frk{m}_{-\infty,n}$ is a half-plane infinite planar map with missing edges on its infinite ``upper-right boundary'' $\pur\frk{m}_{-\infty,n}=\cup_{j\leq n}\pur\frk{m}_{j,n}$, whose boundary consists of edges in the union of $\pur\frk{m}_{-\infty,n}$ and its infinite ``upper-left boundary'' $\pul\frk{m}_{-\infty,n}=\cup_{j\leq n}\pul\frk{m}_{j,n}$. 

Finally, $\frk{m}_{-\infty,\infty}$ will be a whole-plane infinite planar map with no missing edges. Indeed, $\frk{m}_{-\infty,\infty}$ can also be obtained by gluing $\frk{m}_{0,\infty}$ and $\frk{m}_{-\infty,0}$ edge by edge along their boundaries in a way that identifies their common root edge $\lambda_{0}$. Under this gluing, $\plr\frk{m}_{0,\infty}=\{\lambda_{0}\}\cup\pur\frk{m}_{-\infty,0}$ and $\pll\frk{m}_{0,\infty}\cup\{\lambda_{0}\}=\pul\frk{m}_{-\infty,0}$. Because $\plr\frk{m}_{0,\infty}$ is the lower-right boundary of $\frk{m}_{0,\infty}$ and every vertex on $\pur\frk{m}_{0,\infty}$ is a sink in $\frk{m}_{-\infty,0}$ by Lemma~\ref{lem:four boundary}\ref{boundary:souce or sink}, $\pur\frk{m}_{-\infty,0}$ is the rightmost directed path in $\frk{m}_{-\infty,\infty}$ from $\lambda_{0}^{+}$ to $\infty$. Similarly, because $\pul\frk{m}_{-\infty,0}$ is the upper-left boundary of $\frk{m}_{-\infty,0}$ and every vertex on $\pll\frk{m}_{0,\infty}$ is a source in $\frk{m}_{0,\infty}$ by Lemma~\ref{lem:four boundary}\ref{boundary:souce or sink}, $\pll\frk{m}_{0,\infty}$ is the leftmost directed path in $\frk{m}_{-\infty,\infty}$ from $-\infty$ to $\lambda_{0}^{-}$.
\end{remark}

We then show that the random $\Omega$-weighted bipolar-oriented planar map of size $n$ with fixed left and right boundary lengths in Definition~\ref{defn:doub-or-map-1} has a local limit as $n\to\infty$, and that the limit can be described by the infinite KMSW procedure. We stress that in the next proposition, every planar map has no missing edges.
\begin{proposition}\label{prop:local-limit-res}
Suppose the set of weights $\Omega=(\omega_{a,b})_{a,b\geq 1}$ satisfies the assumptions \eqref{eq:ass-weights-1}-\eqref{eq:ass-weights-3}.

For some $\ell,r\in\BB{Z}_{\geq 1}$, there exists an infinite increasing sequence $\{n_{k}\}_{k\geq 1}$ of distinct positive integers such that the following holds. There exist some absolute constants $c_{1},c_{2}>0$ and $\alpha\in(0,1)$, all depending on $\Omega,\ell,r$, such that for all $k\geq 1$, the event $E(n_{k},\ell,r)$ in \eqref{eq:def of E} happens with probability at least $c_{1}\exp(-c_{2}n_{k}^{\alpha})$. 

In addition, for any aforementioned $\ell,r\in\BB{Z}_{\geq 1}$ and sequence $\{n_{k}\}_{k\geq 1}$, as $k\to\infty$, the random $\Omega$-weighted bipolar-oriented planar map $M_{n_{k}}$ of size $n_{k}$ with left boundary length $\ell$ and right boundary length $r$ (Definition~\ref{defn:doub-or-map-1}), rooted at a uniformly chosen edge, converges in the Benjamini-Schramm local topology for directed planar maps (see e.g.~\cite[Definition 3.8]{bg-bipolar-directed}). The local limit is an infinite bipolar-oriented map $(M_{-\infty,\infty},\lambda_0)$ with no sink and no source, rooted at an edge $\lambda_{0}$.

Furthermore, the law of $(M_{-\infty,\infty},\lambda_0 )$ does not depend on the choice of $\ell,r\in\BB{Z}_{\geq 1}$ and the sequence $\{n_{k}\}_{k\geq 1}$, and can also be constructed as follows. Let $\mcl Z : \BB Z\to\BB Z^2$ be a bi-infinite random walk with i.i.d.\ increments in $\mcl{I}$ of distribution $\nu$ in \eqref{eq:nu-distrib}. Then applying the infinite KMSW procedure (Definition~\ref{def:infinite KMSW}) to $\mcl Z$ gives $(M_{-\infty,\infty},\lambda_0)$.
\end{proposition}

Proposition~\ref{prop:local-limit-res} is a standard generalization of the similar result in \cite[Proposition 3.16]{ghs-map-dist} for the uniform case. To prove Proposition~\ref{prop:local-limit-res}, we use the random walk encoding of the finite map in Corollary~\ref{cor:walk-encoding} to obtain the first statement on sub-exponential decay. To deduce the local limit, we then show that the encoding random walk conditioned to stay in a cone has a local limit as the size $n_{k}$ tends to infinity. This is further proved by combining the sub-exponential decay with standard large deviation principle techniques as in e.g.~\cite[Section 4.2]{shef-burger} and \cite[Section 3.2]{chen-fk}. More details are included in Appendix~\ref{sec:appendix proof} to address our much more general setting. 

As already mentioned in Section~\ref{sect:orient}, the local limit $(M_{-\infty,\infty},\lambda_{0})$ is called the infinite $\Omega$-weighted bipolar-oriented planar map.

\begin{remark}\label{rmk:boundary-issue}
We stress that \cite[Lemma 3.10]{bg-bipolar-directed} contains the additional claim that every boundary vertex has at least one outgoing edge. However, as pointed out in Remark~\ref{rem:no out going edge}, in our general case $(M_{n,\infty},\lambda_n)$ may contain vertices that have no outgoing edges; see the red boundary of the map on Figure~\ref{fig-bipolar} right.
\end{remark}

In the remainder of this work, we fix the bi-infinite random walk $\mcl{Z}$ with i.i.d.~increments in $\mcl{I}$ of distribution $\nu$ in \eqref{eq:nu-distrib} that is associated with $(M_{-\infty,\infty},\lambda_{0})$ by the infinite KMSW procedure. (The exact value of $\mcl{Z}(0)$ does not affect the infinite KMSW procedure, and will be specified when necessary.) For all $-\infty\leq a\leq b\leq \infty$, we use $M_{a,b}$ to denote the planar map with missing edges and an acyclic orientation that is built from $\mcl{Z}|_{[a,b]}$ by the KMSW procedure, which has starting edge $\lambda_{a}$ when $a$ is finite. (We simply assume that $M_{-\infty,-\infty}$ and $M_{\infty,\infty}$ are both empty maps.) In addition, for all $n\in\BB{Z}$, we use $\lambda_{n}$ to denote the edge in $M_{-\infty,\infty}$ corresponding to the step $\mcl{Z}(n)-\mcl{Z}(n-1)$, so that $\{\lambda_{n}\}_{a\leq n\leq b}$ gives an enumeration of all the non-missing edges in $M_{a,b}$ for all $-\infty\leq a\leq b\leq \infty$. 

The above paragraph gives a separate definition of the map with a marked edge $(M_{0,\infty},\lambda_{0})$ in Definition~\ref{defn-future-map}. In the following lemma, we show that these two definitions are equivalent. 

For all $n\in\BB{Z}$, let $\beta_{n}^L:\BB{Z}_{\geq 1}\to\mcl{E}(M_{-\infty,\infty})$ be the leftmost directed path in $M_{-\infty,\infty}$ from $-\infty$ to $\lambda_{n}^{-}$ so that $\beta_{n}^{L}(k),k\geq 1,$ enumerate all the edges on $\beta_{n}^{L}$ in reverse direction, and let $\beta_{n}^R:\BB{Z}_{\geq 1}\to\mcl{E}(M_{-\infty,\infty})$ be the rightmost directed path in $M_{-\infty,\infty}$ from $\lambda_{n}^{+}$ to $\infty$ so that $\beta_{n}^{R}(k),k\geq 1,$ enumerate all the edges on $\beta_{n}^{R}$ following the orientation. We remark that $\beta_{n}^{L},n\in\BB{Z}$ and $\beta_{n}^{R},n\in\BB{Z}$ both form an infinite tree, and the KMSW procedure can be seen as a mating of these two trees. See \cite[Sections 2 and 4]{kmsw-bipolar} for more explanations.

Because $M_{-\infty,\infty}$ is equipped with an acyclic orientation, the directed edges in $\beta_{n}^{L}\cup\{\lambda_{n}\}\cup\beta_{n}^{R}$ form an infinite directed simple path on $\BB{C}$, and it makes sense to talk about the left part and the right part of this simple path on $\BB{C}$.

\begin{lemma}\label{lemma:local-limit-res-2}
Almost surely, the following holds for all $n\in\BB{Z}$.

First, as $j$ varies, the lower-left boundaries $\pll M_{n,j}$ and the upper-right boundaries $\pur M_{-j,n}$ are two increasing sequences of sets where none of the sets contains $\lambda_{n}$, and the lower-right boundaries $\plr M_{n,j}$ and the upper-left boundaries $\pul M_{-j,n}$ are two increasing sequences of sets where all of the non-empty sets contain $\lambda_{n}$. In addition, we have
\begin{equation}\label{eq:boundary identification}
\pll M_{n,j}\uparrow \beta_{n}^{L},\quad \plr M_{n,j}\uparrow \{\lambda_{n}\}\cup\beta_{n}^{R},\quad \pul M_{-j,n}\uparrow \{\lambda_{n}\}\cup\beta_{n}^{L},\quad \pur M_{-j,n}\uparrow \beta_{n}^{R}.  
\end{equation}

Second, $M_{n,\infty}$ (resp.\ $M_{-\infty,n}$) is the submap of $(M_{-\infty,\infty},\lambda_0)$ consisting of the vertices, edges, and faces of $M_{-\infty,\infty}$ that lie weakly to the left (resp.\ right) of $\beta_{n}^{L}\cup\{\lambda_{n}\}\cup\beta_{n}^{R}$, where vertices on $\beta_{n}^{L}\cup\{\lambda_{n}\}\cup\beta_{n}^{R}$ are still vertices in $M_{n,\infty}$ (resp.\ $M_{-\infty,n}$), edges on $\{\lambda_{n}\}\cup\beta_{n}^{R}$ (resp.\ $\{\lambda_{n}\}\cup\beta_{n}^{L}$) are edges in $M_{n,\infty}$ (resp.\ $M_{-\infty,n}$), and edges on $\beta_{n}^{L}$ (resp.\ $\beta_{n}^{R}$) are missing edges in $M_{n,\infty}$ (resp.\ $M_{-\infty,n}$). 
\end{lemma}

See Remark~\ref{rem:infinite KMSW mclZ} for more explanations. In light of Lemma~\ref{lemma:local-limit-res-2}, for every $n\in\BB{Z}$, we simply call $\{\lambda_{n}\}\cup\beta_{n}^{R}$ (resp.\ $\beta_{n}^{L}$) the \textbf{right} (resp.\ \textbf{left}) \textbf{boundary} of $M_{n,\infty}$.
\begin{proof}
Fix an arbitrary $n\in\BB{Z}$. Recall the definitions of the four boundaries associated with a finite planar map with missing edges in Definition~\ref{defn:bound-edges}.  

Set $\beta_{n}^{R}(0)=\lambda_{n}$. We prove by induction in $k\geq 0$ that for every $k\geq 0$, $\beta_{n}^{R}(k)$ belongs to the union of $\{\lambda_{n}\}$ and the upper-right boundary $\pur M_{-j,n}$ for all sufficiently large $j\geq J(n,k)>0$. 

The $k=0$ case is trivial, and we can set $J(n,0)=|n|$. Suppose the claim holds for some $k\geq 0$. If $k=0$, then it follows from Definition~\ref{def-kmsw} that $\lambda_{n}$ is the common active edge of all the finite maps $M_{m,n},m\leq n$, so $\lambda_{n}^{+}$ is a vertex on the (possibly degenerate) upper-right boundary $\pur M_{m,n}$ for all $m\leq n$. If $k\geq 1$, then it follows from the induction hypothesis that $\beta_{n}^{R}(k)$ belongs to $\pur M_{-j,n}$ for all $j\geq J(n,k)$, so $\beta_{n}^{R}(k)^{+}$ is a vertex on $\pur M_{-j,n}$ for all $j\geq J(n,k)$. In all, we obtain that $\beta_{n}^{R}(k)^{+}$ is a vertex on the (possibly degenerate) upper-right boundary $\pur M_{-j,n}$ for all $j\geq J(n,k)$. Together with Lemma~\ref{lem:four boundary}\ref{boundary:souce or sink}, this further implies that $\beta_{n}^{R}(k)^{+}$ is a sink in $M_{-j,n}$ for all $j\geq J(n,k)$. Meanwhile, Lemma~\ref{lem:four boundary}\ref{boundary:increasing-upper} implies that $\pur M_{-j,n}$ is increasing in $j$. Since $\inf_{j\geq |n|}\mcl{R}(-j)=-\infty$, Lemma~\ref{lem:four boundary}\ref{boundary:numbers} further implies that these sets increase to an infinite set as $j\to\infty$. So there is one edge $e\in\mcl{E}(M_{-\infty,\infty})$ with $e^{-}=\beta_{n}^{R}(k)^{+}$ such that for all $j\geq J(n,k+1)\geq J(n,k)$ sufficiently large, $e\in\pur M_{-j,n}$. Thus, for all $j\geq J(n,k+1)$, the face $f$ in $\mcl{F}(M_{-\infty,\infty})$ that lies immediately to the right of $e$ belongs to $\mcl{F}(M_{-j,n})$. If $e$ is not the rightmost edge $\beta_{n}^{R}(k+1)$ with initial vertex $\beta_{n}^{R}(k)^{+}$, then $f$ is incident to another (non-missing) edge with initial vertex $\beta_{n}^{R}(k)^{+}$, which contradicts to the fact that $\beta_{n}^{R}(k)^{+}$ is a sink in all $M_{-j,n},j\geq J(n,k)$. Hence $e=\beta_{n}^{R}(k+1)$, and we have proved the claim for $k+1$.

Similarly, set $\beta_{n}^{L}(0)=\lambda_{n}$. We prove by induction in $k\geq 0$ that for every $k\geq 0$, $\beta_{n}^{L}(k)$ belongs to the union of $\{\lambda_{n}\}$ and the lower-left boundary $\pll M_{n,j}$ for all sufficiently large $j\geq J'(n,k)>0$. 

The $k=0$ case is trivial, and we can set $J'(n,0)=|n|$. Suppose the claim holds for some $k\geq 0$. If $k=0$, then it follows from Definition~\ref{def-kmsw} that $\lambda_{n}$ is the common starting edge of all the finite maps $M_{n,m},m\geq n$, so $\lambda_{n}^{-}$ is a vertex on the (possibly degenerate) lower-left boundary $\pll M_{n,m}$ for all $m\geq n$. If $k\geq 1$, then it follows from the induction hypothesis that $\beta_{n}^{L}(k)$ belongs to $\pll M_{n,j}$ for all $j\geq J'(n,k)$, so $\beta_{n}^{L}(k)^{-}$ is a vertex on $\pll M_{n,j}$ for all $j\geq J'(n,k)$. In all, we obtain that $\beta_{n}^{L}(k)^{-}$ is a vertex on the (possibly degenerate) lower-left boundary $\pll M_{n,j}$ for all $j\geq J'(n,k)$. Together with Lemma~\ref{lem:four boundary}\ref{boundary:souce or sink}, this further implies that $\beta_{n}^{L}(k)^{-}$ is a source in $M_{n,j}$ for all $j\geq J'(n,k)$. Meanwhile, Lemma~\ref{lem:four boundary}\ref{boundary:increasing-lower} implies that $\pll M_{n,j}$ is increasing in $j$. Since $\inf_{j\geq |n|}\mcl{L}(j)=-\infty$, Lemma~\ref{lem:four boundary}\ref{boundary:numbers} further implies that these sets increase to an infinite set as $j\to\infty$. So there is one edge $e\in\mcl{E}(M_{-\infty,\infty})$ with $e^{+}=\beta_{n}^{L}(k)^{-}$ such that for all $j\geq J'(n,k+1)\geq J'(n,k)$ sufficiently large, $e\in\pll M_{n,j}$. Thus, for all $j\geq J'(n,k+1)$, the face $f$ in $\mcl{F}(M_{-\infty,\infty})$ that lies immediately to the left of $e$ belongs to $\mcl{F}(M_{n,j})$. If $e$ is not the leftmost edge $\beta_{n}^{L}(k+1)$ with terminal vertex $\beta_{n}^{L}(k)^{-}$, then $f$ is incident to another (non-missing) edge with terminal vertex $\beta_{n}^{L}(k)^{-}$, which contradicts to the fact that $\beta_{n}^{L}(k)^{-}$ is a source in all $M_{n,j},j\geq J'(n,k)$. Hence $e=\beta_{n}^{L}(k+1)$, and we have proved the claim for $k+1$.

Now, consider the four sequences of sets $\pll M_{n,j}$, $\plr M_{n,j}$, $\pul M_{-j,n}$, $\pur M_{-j,n}$. These sequences are all increasing sequences by Lemma~\ref{lem:four boundary}\ref{boundary:increasing-lower} and~\ref{boundary:increasing-upper}. Note that $\lambda_{n}$ is the common starting edge of $M_{n,j},j\geq n$ and the common active edge of $M_{j,n},j\leq n$, so none of the sets in the first and the fourth sequence contains $\lambda_{n}$, while all the non-empty sets in the second and the third sequence contain $\lambda_{n}$. In addition, it follows from Definition~\ref{def-kmsw} that when doing the KMSW procedure, edges in the first sequence of sets are going to be identified with edges in the third sequence of sets except for $\lambda_{n}$, and edges in the fourth sequence of sets are going to be identified with edges in the second sequence of sets except for $\lambda_{n}$. Combining these with the previous two claims proved by induction, we obtain \eqref{eq:boundary identification}.

This further means that for all $j\geq n$ (resp.\ $j\leq n$), any segment of the boundary of $M_{n,j}$ (resp.\ $M_{j,n}$) does not cross the path $\beta_{n}^{L}\cup\{\lambda_{n}\}\cup\beta_{n}^{R}$. By taking $j\to\infty$ (resp.\ $j\to-\infty$), we obtain that $M_{n,\infty}$ (resp.\ $M_{-\infty,n}$) is only contained weakly in one side of $\beta_{n}^{L}\cup\{\lambda_{n}\}\cup\beta_{n}^{R}$ in $M_{-\infty,\infty}$, which can only be the left (resp.\ right) side by \eqref{eq:boundary identification} and Definition~\ref{defn:bound-edges} and~\ref{def:infinite KMSW}. In addition, edges in $\beta_{n}^{L}$ (resp.\ $\beta_{n}^{R}$) are missing edges in $M_{n,\infty}$ (resp.\ $M_{-\infty,n}$) by \eqref{eq:boundary identification} and Definition~\ref{def:infinite KMSW}. So $M_{n,\infty}$ (resp.\ $M_{-\infty,n}$) is a submap of the submap described in the statement of this lemma. Now, clearly $\lambda_{n}$ belongs to both $M_{n,\infty}$ and $M_{-\infty,n}$ by Definition~\ref{def:infinite KMSW}. In addition, the union of $M_{-\infty,n}$ and $M_{n,\infty}$ is $M_{-\infty,\infty}$ by Definitions~\ref{def-kmsw} and~\ref{def:infinite KMSW}, while each edge in $\mcl{E}(M_{-\infty,\infty})\setminus\{\lambda_{n}\}$ is exactly contained in one of the submaps in the statement of this lemma. As a result, $M_{n,\infty}$ (resp.\ $M_{-\infty,n}$) has to be exactly the submap described in the statement of this lemma.
\end{proof}

We then describe a simple but useful reflection symmetry of the map $(M_{-\infty,\infty},\lambda_{0})$. This symmetry couples $(M_{-\infty,\infty},\lambda_{0})$ with another infinite $\Omega^{*}$-weighted bipolar-oriented planar map having the dual set of weights $\Omega^{*}$ of $\Omega$, introduced as follows.

For any set of weights $\widetilde{\Omega}=(\widetilde{\omega}_{a,b})_{a,b\geq 1}$, define the dual set of weights $\widetilde{\Omega}^{*}=(\widetilde{\omega}^{*}_{a,b})$ of $\widetilde{\Omega}$ by 
\begin{equation}\label{eq:dual weight}
\widetilde{\omega}^{*}_{a,b}=\widetilde{\omega}_{b,a},\quad\text{for all }a,b\geq 1.    
\end{equation}
For any probability distribution $\widetilde{\nu}$ on $\mcl{I}$, define the dual distribution $\widetilde{\nu}^{*}$ of $\widetilde{\nu}$ on $\mcl{I}$ by
\begin{equation}\label{eq:dual distribution}
\widetilde{\nu}^{*}(-x,y)=\widetilde{\nu}(-y,x),\quad\text{for all }x,y\geq 0\text{ or }x=y=-1.
\end{equation}
Then $\widetilde{\Omega}$ is related with $\widetilde{\nu}$ by \eqref{eq:nu-distrib} if and only if $\widetilde{\Omega}^{*}$ is related with $\widetilde{\nu}^{*}$ in the same way, and $\widetilde{\Omega}$ (resp.\ $\widetilde{\nu}$) satisfies the assumptions \eqref{eq:ass-weights-1}-\eqref{eq:ass-weights-3} (resp.\ \eqref{eq:moment assumption}) if and only if $\widetilde{\Omega}^{*}$ (resp.\ $\widetilde{\nu}^{*}$) does. In particular, Proposition~\ref{prop:local-limit-res} and Lemma~\ref{lemma:local-limit-res-2} hold verbatim if we replace $\Omega$ and $\nu$ by $\Omega^{*}$ and $\nu^{*}$.

\begin{lemma}\label{lem:symmetry of infinite map}
For any orientation-reversing homeomorphism $\phi$ from $\BB{C}$ to itself, applying $\phi$ to the infinite $\Omega$-weighted bipolar-oriented planar map $(M_{-\infty,\infty},\lambda_{0})$ gives an infinite $\Omega^{*}$-weighted bipolar-oriented planar map $(\overline{M}_{-\infty,\infty},\overline{\lambda}_{0})$ where $\overline{\lambda}_{0}$ is the image of $\lambda_{0}$ under $\phi$.    
\end{lemma}
\begin{proof}
The idea is to use the reflection symmetry for finite maps, and then use Proposition~\ref{prop:local-limit-res} to pass this symmetry to the local limits.

Fix $\phi$. By Proposition~\ref{prop:local-limit-res}, there exist $\ell,r\in\BB{Z}_{\geq 1}$ and an infinite increasing sequence $\{n_{k}\}_{k\geq 1}$ of distinct positive integers such that 
\begin{enumerate}[leftmargin=*,label=(\arabic*)]
\item\label{existence of constants} There exist some absolute constants $c_{1},c_{2}>0$ and $\alpha\in(0,1)$, all depending on $\Omega,\ell,r$, such that for all $k\geq 1$, the event $E(n_{k},\ell,r)$ in \eqref{eq:def of E} happens with probability at least $c_{1}\exp(-c_{2}n_{k}^{\alpha})$.    
\item\label{local limit convergence} As $k\to\infty$, the random $\Omega$-weighted bipolar-oriented planar map $M_{n_{k}}$ of size $n_{k}$ with left boundary length $\ell$ and right boundary length $r$ (Definition~\ref{defn:doub-or-map-1}), rooted at a uniformly chosen edge $e_{k}$, converges in the Benjamini-Schramm local topology to $(M_{-\infty,\infty},\lambda_{0})$. 
\end{enumerate}

Suppose that for every $k\geq 1$, applying $\phi$ to $M_{n_{k}}$ gives $\overline{M}_{n_{k}}$, and applying $\phi$ to $e_{k}$ gives $\overline{e}_{k}$. Note that for every $a,b\in\BB{Z}_{\geq 1}$, applying $\phi$ to a face of type $(a,b)$ (recall above Definition~\ref{defn:doub-or-map-1}) gives a face of type $(b,a)$. As a result, it follows from Definition~\ref{defn:doub-or-map-1} that $\overline{M}_{n_
{k}}$ is a random $\Omega^{*}$-weighted bipolar-oriented planar map of size $n_{k}$ with left boundary length $r$ and right boundary length $\ell$. In addition, property~\ref{local limit convergence} further implies that $\overline{e}_{k}$ is a uniform edge in $\overline{M}_{n_{k}}$ and that $(\overline{M}_{n_{k}},\overline{e}_{k})$ converges in the local limit to $(\overline{M}_{-\infty,\infty},\overline{\lambda}_{0})$ as $k\to\infty$. Furthermore, $\Omega^{*}$ also satisfies the assumptions~\eqref{eq:ass-weights-1}-\eqref{eq:ass-weights-3} as $\Omega$ does. Therefore, to finish the proof using the uniqueness of local limit in Proposition~\ref{prop:local-limit-res}, it suffices to deduce property~\ref{existence of constants} for the same constants $c_{1},c_{2},\alpha$ and the event $E(n_{k},r,\ell)$ under the dual step distribution $\nu^{*}$ of $\nu$.

For this, we use Corollary~\ref{cor:walk-encoding}, which says that for every $k\geq 1$, under the step distribution $\nu$, the probability of $E(n_{k},\ell,r)$ is equal to $c^{n_{k}-1}C_{n_{k},\ell,r}$ where $c=(1+\sum_{a,b\geq 1}\omega_{a,b})^{-1}<\infty$ and $C_{n_{k},\ell,r}$ is the normalizing constant for the probability distribution of $M_{n_{k}}$ in \eqref{eq:distr-stbilized}. Again by Corollary~\ref{cor:walk-encoding}, for every $k\geq 1$, under the step distribution $\nu^{*}$, the probability of $E(n_{k},r,\ell)$ is equal to $c^{n_{k}-1}\overline{C}_{n_{k},r,\ell}$ for the same constant $c$ and the normalizing constant $\overline{C}_{n_{k},r,\ell}$ of the probability distribution of $\overline{M}_{n_{k}}$ in \eqref{eq:distr-stbilized}. Meanwhile, it follows from Definition~\ref{defn:doub-or-map-1} and reflection symmetry of finite maps that $C_{n_{k},\ell,r}=\overline{C}_{n_{k},r,\ell}$ for all $k\geq 1$. As a result, for every $k\geq 1$, the probability of $E(n_{k},\ell,r)$ under the step distribution $\nu$ is equal to the probability of $E(n_{k},r,\ell)$ under the step distribution $\nu^{*}$. The conclusion thus follows.
\end{proof}

In the remainder of the paper, we fix the orientation-reversing homeomorphism $\phi$ from $\BB{C}$ to itself and the infinite $\Omega^{*}$-weighted bipolar-oriented planar map $(\overline{M}_{-\infty,\infty},\overline{\lambda}_{0})=\big(\phi(M_{-\infty,\infty}),\phi(\lambda_{0})\big)$. We simply take $\phi$ as a reflection on $\BB{C}$, and interpret Lemma~\ref{lem:symmetry of infinite map} as a reflection symmetry.\\

The following lemma is also immediate from the infinite KMSW procedure.

\begin{lemma}\label{lem:coalescence of leftmost and rightmost directed path}
The following almost surely holds for the infinite $\Omega$-weighted bipolar-oriented planar map $(M_{-\infty,\infty},\lambda_{0})$. For every vertex $x$ in $M_{-\infty,\infty}$, denote by $P_{x}^{R}$ the rightmost directed path in $M_{-\infty,\infty}$ from $x$ to $\infty$. Then for all vertices $x,y$ in $M_{-\infty,\infty}$, the rightmost directed paths $P_{x}^{R}$ and $P_{y}^{R}$ must merge, i.e.~there are some $s,t\in\BB{Z}_{\geq 0}$ depending on $x$ and $y$ such that $P_{x}^{R}(s+n)=P_{y}^{R}(t+n)$ for all $n\in\BB{Z}_{\geq 0}$. The same merging property also holds when we replace rightmost by leftmost.
\end{lemma}
\begin{proof}
Fix two arbitrary vertices $x,y$ in $M_{-\infty,\infty}$. We first consider the rightmost setting. Since $(M_{-\infty,\infty},\lambda_{0})$ is a bipolar-oriented planar map with no sink and no source, and $\{\lambda_{n}\}_{n\in\BB{Z}}$ gives an enumeration for all the edges in $M_{-\infty,\infty}$, there exist $i,j\in\BB{Z}$ such that $\lambda_{i}^{+}=x$ and $\lambda_{j}^{+}=y$. Then it follows from Lemma~\ref{lemma:local-limit-res-2} that all the non-missing edges on the boundary of $M_{i,\infty}$ form the set $\{\lambda_{i}\}\cup P_{x}^{R}$, and all the non-missing edges on the boundary of $M_{j,\infty}$ form the set $\{\lambda_{j}\}\cup P_{y}^{R}$. Without loss of generality, assume $i<j$. Then Definitions~\ref{def-kmsw} and~\ref{def:infinite KMSW} further imply that $M_{i,\infty}$ is the union of $M_{j,\infty}$ and $M_{i,j-1}$, and the non-missing edges on the boundary of $M_{i,\infty}$ only differ by finitely many edges with the non-missing edges on the boundary of $M_{j,\infty}$. So $P_{x}^{R}$ and $P_{y}^{R}$ only differ by finitely many edges, and they must merge as a consequence.

As for the leftmost setting, consider $(\overline{M}_{-\infty,\infty},\overline{\lambda}_{0})=\big(\phi(M_{-\infty,\infty}),\phi(\lambda_{0})\big)$. Applying the rightmost statement to the vertices $\phi(x)$ and $\phi(y)$ in $(\overline{M}_{-\infty,\infty},\overline{\lambda}_{0})$ implies that the rightmost directed path $\overline{P}_{\phi(x)}^{R}$ in $\overline{M}_{-\infty,\infty}$ from $\phi(x)$ to $\infty$ and the rightmost directed path $\overline{P}_{\phi(y)}^{R}$ in $\overline{M}_{-\infty,\infty}$ from $\phi(y)$ to $\infty$ must merge. Because applying $\phi$ to $\overline{P}_{\phi(x)}^{R}$ and $\overline{P}_{\phi(y)}^{R}$ exactly gives the leftmost directed path in $M_{-\infty,\infty}$ from $x$ to $\infty$ and the leftmost directed path in $M_{-\infty,\infty}$ from $y$ to $\infty$ respectively, these two leftmost directed paths must merge in $(M_{-\infty,\infty},\lambda_{0})$.
\end{proof}

\subsection{Conditional independence for finite Boltzmann maps}\label{subsec:conditional independence}

In this subsection, we introduce a certain $\Omega$-weighted bipolar-oriented planar map of Boltzmann-distributed size (Definition~\ref{def-boltzmann-lr}), and prove a conditional independence property of this map (Lemma~\ref{lem-lr-ind}). Roughly speaking, we prove that the left and right parts of this Boltzmann map cut by the leftmost (resp.\ rightmost) XDP geodesic (Definition~\ref{def-geodesic}) from the source of the map to the sink of the map are conditionally independent given the length of this leftmost (resp.\ rightmost) XDP geodesic. This conditional independence property is key to the proof of the independence of increments of the Busemann function $\mcl{X}$ along the boundary of $M_{0,\infty}$ in Theorem~\ref{thm-busemann-property}\ref{item-busemann-ind}. This subsection is the counterpart of \cite[Section 3.3]{bg-bipolar-directed}, and the proof of Lemma~\ref{lem-lr-ind} is essentially the same as that of \cite[Lemma 3.15]{bg-bipolar-directed}. \\

Recall the notation $\op{LDP}$ and $\op{SDP}$ from Definition~\ref{def-ldp}. 

\begin{definition} \label{def-geodesic}  
Let $\XDP \in \{\op{LDP}, \op{SDP}\}$. 
Let $\frk{m}$ be a finite planar map equipped with an acyclic orientation of its edges, and fix arbitrary $x,y\in\mcl V(\frk{m})$. 
We say that a directed path $\frk{p} : [1,|\frk{p}|]\cap\BB Z \to \mcl E(\frk{m})$ from $x$ to $y$ is an \textbf{$\XDP$ geodesic} if the length $|\frk{p}|$ of $\frk{p}$ is equal to $\XDP_\frk{m}(x,y)$ (Definition~\ref{def-ldp}). We say that $\frk{p}$ is the \textbf{leftmost} (resp.\ \textbf{rightmost}) \textbf{$\XDP$ geodesic in $\frk{m}$ from $x$ to $y$} if every $\XDP$ geodesic in $\frk{m}$ from $x$ to $y$ lies weakly to the right (resp.\ left) of $\frk{p}$ when standing at $x$ and looking towards $y$. That is, every $\XDP$ geodesic from $x$ to $y$ lies in the submap of $\frk{m}$ bounded by $\frk{p}$, the rightmost (resp.\ leftmost) directed path starting from $x$, and the rightmost (resp.\ leftmost) directed path ending at $y$, including the vertices and edges lying on the three paths.
\end{definition}
 
It is clear that in the above definition, if there is a directed path in $\frk{m}$ from $x$ to $y$, then there is a unique leftmost (resp.\ rightmost) $\XDP$ geodesic in $\frk{m}$ from $x$ to $y$. \\

Let $\frk{m}$ be an arbitrary bipolar-oriented planar map. Recall that we use $s(\frk m)$ to denote the size of $\frk m$ (i.e., its number of edges) and that for all $a,b\in\BB{Z}_{\geq 1}$, we use $f_{a,b}(\frk{m})$ to denote the number of non-external faces of type $(a,b)$ in $\frk{m}$ (i.e.~non-external faces of $\frk{m}$ whose left boundary paths have $a$ edges and whose right boundary paths have $b$ edges). Finally, recall the set of weights $\Omega=(\omega_{a,b})_{a,b \geq 1}$ from \eqref{eq:defn-weights} that satisfies the assumptions \eqref{eq:ass-weights-1}-\eqref{eq:ass-weights-3}. The following definition is the same as Definition~\ref{defn:doub-or-map-1} except that the size of the map is not deterministic but random according to a Boltzmann distribution. 
 
\begin{definition} \label{def-boltzmann-lr}
Fix any $\ell,r\in\BB{Z}_{\geq 1}$. Let $\mcl{M}=\mcl{M}_{\ell ,r}$ be the set of finite bipolar-oriented planar maps with $\ell$ left boundary edges and $r$ right boundary edges. The \textbf{random $\Omega$-weighted bipolar-oriented planar map} $M$ (with $\ell$ left boundary edges and $r$ right boundary edges) is the random bipolar-oriented planar map with distribution (here we set $0^{0}=1$)
\begin{equation}\label{eq:boltzmann-lr}
\BB{P}(M = \frk{m}) = 
\begin{cases}
\dfrac{c^{s(\frk{m})}}{C_{\ell,r}}\displaystyle\prod_{a,b\geq 1}(\omega_{a,b})^{f_{a,b}(\frk m)},\quad &\text{if $\frk m\in\mcl{M}$,}\\
0,&\text{otherwise},
\end{cases}
\quad \text{where }c=\Big(1+\sum_{a,b\geq 1}\omega_{a,b}\Big)^{-1}<\infty
\end{equation}
and $C_{\ell,r}>0$ is a normalizing constant\footnote{Again, we are implicitly assuming that the weights are such that $\prod_{a,b\geq 1} (\omega_{a,b})^{f_{a,b}(\frk m)}>0$ for at least one $\frk m\in\mcl{M}_{\ell,r}$.}.
\end{definition}

\begin{figure}
\centering
\includegraphics[width=0.5\linewidth]{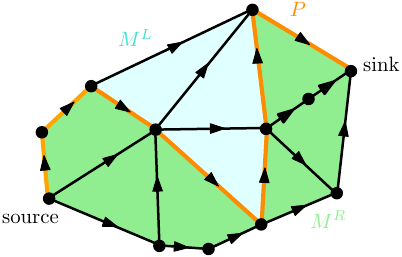}
\caption{A random $\Omega$-weighted bipolar-oriented planar map $M$ with left boundary length $\ell=4$ and
right boundary length $r=5$. In orange, the leftmost LDP geodesic $P$ from the source to the sink, as introduced in Definition~\ref{def-geodesic}. The map $M^{L}$ (resp.\ $M^{R}$) is the submap of $M$ consisting of the vertices, edges, and faces of $M$ in the lightblue (resp. lightgreen) region including the vertices and edges which lie on the orange leftmost XDP geodesic $P$. Note that the lightblue map $M^{L}$ does not contain any other geodesic from the source to the sink other than P, while the lightgreen map $M^{R}$ contains additional geodesics. By Lemma~\ref{lem-lr-ind}, the submaps $M^{L}$ and $M^{R}$ are conditionally independent given the length of $P$.}
\label{fig-bipolar-map-cond-ind}
\end{figure}

See Figure~\ref{fig-bipolar-map-cond-ind} for an illustration. We now prove that the above distribution is well-defined, in the sense that $C_{\ell,r}$, the total unnormalized mass, is finite.

\begin{lemma}\label{lem-boltzmann-finite}
Fix any $r\in\BB Z_{\geq 1}$, and write $\mcl{M}_{r}=\cup_{\ell\geq 1}\mcl{M}_{\ell,r}$. Let
$\mcl Z=(\mcl L,\mcl R):\BB Z\to\BB Z^2$ be the random walk with i.i.d.~increments in $\mcl{I}$ of distribution $\nu$ in \eqref{eq:nu-distrib}. We further assume $\mcl{Z}(0)=(0,0)$. Let $\tau_{r}$ be the smallest $n\in\BB Z_{\geq 1}$ for which
$\mcl R(n)=-r$, and let
\begin{equation}\label{eq:def of E(r)}
E(r):=
\big\{
\mcl L(n)\geq 0,\ \forall n\in[0,\tau_{r}]\cap\BB Z
\big\}.
\end{equation}
Then, conditioning on $E(r)$, the image $M(r)$ of $\mcl Z|_{[0,\tau_{r}-1]}$ under the KMSW procedure in Definition~\ref{def-kmsw} has the distribution
\begin{equation}\label{eqn-boltzmann-right}
\BB{P}[M(r) = \frk{m}\mid E(r)] = 
\begin{cases}
\dfrac{1}{C_{r}}c^{s(\frk{m})}\displaystyle\prod_{a,b\geq 1}(\omega_{a,b})^{f_{a,b}(\frk m)},\ &\text{if $\frk m\in\mcl{M}_{r}$,}\\
0,&\text{otherwise},
\end{cases}
\ \text{where }c=\Big(1+\sum_{a,b\geq 1}\omega_{a,b}\Big)^{-1}<\infty
\end{equation}
and $C_{r}=\BB{P}[E(r)]\in(0,1)$ is the normalizing constant.
\end{lemma}

Note that the map in Definition~\ref{def-boltzmann-lr} can be obtained from the map in \eqref{eqn-boltzmann-right} by fixing the left boundary length, and is thus well-defined.

\begin{proof}[Proof of Lemma~\ref{lem-boltzmann-finite}]
We deduce the lemma using the proof of Corollary~\ref{cor:walk-encoding}. Recall the event $E(n,\ell,r)$ in \eqref{eq:def of E}. It is clear that we must have $\mcl{Z}(\tau_{r})-\mcl{Z}(\tau_{r}-1)=(1,-1)$ under the event $E(r)$. In addition, comparing \eqref{eq:def of E} to \eqref{eq:def of E(r)} implies that the set of walks $\mcl{Z}|_{[0,\tau_{r}-1]}$ satisfying $E(r)$ is exactly the union of the set of walks $\mcl{Z}|_{[0,n-1]}$ satisfying $E(n,\ell,r)$ where the union is taken over all $n,\ell\in\BB{Z}_{\geq 1}$. Let $\frk{Z}$ be an arbitrary walk in the set, and suppose $\frk{Z}$ is associated with the map $\frk{m}$ via the KMSW procedure in Definition~\ref{def-kmsw}. Then Definition~\ref{def-kmsw} implies that the length of $\frk{Z}$ is equal to $s(\frk{m})-1$. Now, \eqref{eq:probability of map from walk}-\eqref{eq:conditional deistribution of Mn final} have already proved that without any conditioning,
\begin{equation}\label{eq:no conditioning}
\BB{P}\big[\mcl{Z}|_{[0,s(\frk{m})-1]}=\frk{Z}\big]=c^{s(\frk{m})-1}\prod_{a,b\geq 1}(\omega_{a,b})^{f_{a,b}(\frk{m})}. \end{equation}
As a result, 
\begin{equation}\label{eq:conditional law}
\begin{split}
\BB{P}[M(r)=\frk{m}\mid E(r)]&=\frac{1}{\BB{P}[E(r)]}\BB{P}\big[\mcl{Z}|_{[0,s(\frk{m})-1]}=\frk{Z},\mcl{Z}\big(s(\frk{m})\big)-\mcl{Z}\big(s(\frk{m})-1\big)=(1,-1)\big]\\
&=\frac{1}{\BB{P}[E(r)]}c^{s(\frk{m})}\prod_{a,b\geq 1}(\omega_{a,b})^{f_{a,b}(\frk{m})}. 
\end{split}
\end{equation}
Comparing this to \eqref{eqn-boltzmann-right} then yields the conclusion.
\end{proof}

We are now ready to state the conditional independence result. Note that for any finite bipolar-oriented planar map $\frk{m}$, since the left boundary path of the external face of $\frk{m}$ is a directed path in $\frk{m}$ from its source to its sink, the leftmost (resp.\ rightmost) XDP geodesic in $\frk{m}$ from its source to its sink always exists.

\begin{lemma} \label{lem-lr-ind}
Fix $\XDP \in \{\op{LDP},\op{SDP}\}$ and any $\ell,r\in\BB{Z}_{\geq 1}$. Assume that the normalizing constant $C_{\ell,r}$ in Definition~\ref{def-boltzmann-lr} is positive. Let $M$ be an $\Omega$-weighted bipolar-oriented map with left boundary length $\ell$ and right boundary length $r$ (Definition~\ref{def-boltzmann-lr}), and let $P$ be the leftmost $\XDP$ geodesic in $M$ from its source $x$ to its sink $y$ (Definition~\ref{def-geodesic}). 
Let $M^L$ (resp.\ $M^R$) be the submap of $M$ consisting of the vertices, edges, and faces of $M$ that lie weakly to the left (resp.\ right) of $P$, including the vertices and edges that lie on $P$. Then $M^L$ and $M^R$ are conditionally independent given the length $|P| = \XDP_{M}(x,y)$ of $P$. In addition, the same result holds verbatim if $P$ is the rightmost $\XDP$ geodesic in $M$ from $x$ to $y$.
\end{lemma}

See Figure~\ref{fig-bipolar-map-cond-ind} for an illustration. Lemma~\ref{lem-lr-ind} is the generalization of~\cite[Lemma 3.15]{bg-bipolar-directed}. Note that \cite[Lemma 3.15]{bg-bipolar-directed} only considers the leftmost case, while here we consider both the leftmost case and rightmost case. That said, given the leftmost case, the rightmost case follows from a simple reflection symmetry.
\begin{proof}
We first consider the leftmost case. It suffices to prove that for any $h$ such that $\BB{P}[|P|=h]>0$, $M^L$ and $M^R$ are conditionally independent given $\{|P| = h\}$. Fix one such $h$. Let $\mcl{M}^{L}_{\ell,h}$ be the set of bipolar-oriented planar maps having  $\ell$ edges on their left boundary and $h$ edges on their right boundary, with the further property that the right boundary is the \emph{unique} $\XDP$ geodesic in the map from the source to the sink. Let $\mcl{M}^{R}_{h,r}$ be the set of bipolar-oriented planar maps having $h$ left boundary edges and $r$ right boundary edges, with the further property that the left boundary is a (not necessarily unique) $\XDP$ geodesic in the map from the source to the sink. (There is an asymmetry in the definitions because we consider the leftmost $\XDP$ geodesic.) Finally, let $\mcl{M}_{\ell,r}^{h}$ be the set of all bipolar-oriented planar maps in $\mcl{M}$ with the property that the XDP distance from the source to the sink is equal to $h$. 
 
Consider the mapping $\Phi$ from $\mcl{M}^{L}_{\ell,h} \times \mcl{M}^{R}_{h,r}$ to $\mcl{M}_{\ell,r}^{h}$ that takes any $(\frk m^L , \frk m^R) \in \mcl{M}^{L}_{\ell,h} \times \mcl{M}^{R}_{h,r}$ to the map $\Phi(\frk m^L,\frk m^R) \in \mcl{M}_{\ell,r}^{h}$ obtained by identifying the right boundary of $\frk m^L$ with the left boundary of $\frk m^R$ in a way that respects the orientations of the edges. Then $\Phi$ is a bijection from $\mcl{M}^{L}_{\ell,h} \times \mcl{M}^{R}_{h,r}$ to $\mcl{M}_{\ell,r}^{h}$. Indeed, the inverse bijection $\Phi^{-1}$ of $\Phi$ is given by cutting an element of $\mcl{M}_{\ell,r}^{h}$ along its leftmost XDP geodesic in the map from the source to the sink and taking the two submaps formed by the cutting.   

Fix an arbitrary $\frk m \in \mcl M_{\ell,r}^{h}$, and let $(\frk m^L,\frk m^R) = \Phi^{-1}(\frk m)$. Then the edge set of $\frk m$ is the union of the edge sets of $\frk m^L$ and $\frk m^R$. This is a disjoint union, except that the $h$ edges on the leftmost XDP geodesic in $\frk m$ from its source to its sink are counted twice. As a result, we have
\begin{equation} \label{eqn-edgescount}
s(\frk m)
=s(\frk m^L)+s(\frk m^R)-h.  
\end{equation}
Moreover, for all $a,b\geq 1$, the set of faces of type $(a,b)$ in $\frk{m}$ is the disjoint union of the sets of faces of type $(a,b)$ in $\frk m^L$ and $\frk m^R$. Hence
\begin{equation} \label{eqn-qcount}
f_{a,b}(\frk m)
=f_{a,b}(\frk m^L)+f_{a,b}(\frk m^R),\quad\text{for all }a,b\geq 1.  
\end{equation}
Combining \eqref{eqn-edgescount} and \eqref{eqn-qcount} with Definition~\ref{def-boltzmann-lr} then implies that 
\begin{equation}\label{eq:probability decomposition}
\begin{split}
\BB P\Big[ M(\ell,r) &= \frk m \,\Big|\, |P| = h \Big] = \frac{c^{s(\frk m)}}{C_{\ell,r}\BB P[|P| = h]}  \prod_{a,b\geq 1} (\omega_{a,b})^{f_{a,b}(\frk m)}\\
&= \frac{c^{-h} }{C_{\ell, r} \BB P[|P| = h]}  \cdot \Big(c^{s(\frk m^L)} \prod_{a,b\geq 1} (\omega_{a,b})^{f_{a,b}(\frk m^L)}\Big)\cdot \Big(c^{s(\frk m^R)} \prod_{a,b\geq 1} (\omega_{a,b})^{f_{a,b}(\frk m^R)}\Big).
\end{split}
\end{equation}
The right hand side of \eqref{eq:probability decomposition} is a constant times something depending only on $\frk m^L$ times something depending only on $\frk m^R$, which gives the desired conditional independence. 

We then consider the rightmost case. Recall the dual set of weights $\Omega^{*}$ of $\Omega$ in \eqref{eq:dual weight}, which satisfies the assumptions \eqref{eq:ass-weights-1}-\eqref{eq:ass-weights-3} as $\Omega$ does. Also recall that $\phi$ is a reflection on $\BB{C}$. Then for every $a,b\in\BB{Z}_{\geq 1}$, applying $\phi$ to a face of type $(a,b)$ (recall above Definition~\ref{defn:doub-or-map-1}) gives a face of type $(b,a)$. As a result, it follows from Definition~\ref{def-boltzmann-lr} that $\overline{M}=\phi(M)$ is a random $\Omega^{*}$-weighted bipolar-oriented planar map with left boundary length $r$ and right boundary length $\ell$. In addition, $P$ is the rightmost XDP geodesic in $M$ from $x$ to $y$ if and only if $\overline{P}=\phi(P)$ is the leftmost XDP geodesic in $\overline{M}$ from its source $\overline{x}=\phi(x)$ to its sink $\overline{y}=\phi(y)$. Therefore, applying the leftmost case result to $\overline{M
}$ and $\overline{P}$ yields the rightmost case result for $M$ and $P$.
\end{proof}

\section{Cut vertices, geodesics and independence in the quadrant map}\label{sec:quadrant map}
In this section, we work on the quadrant map $(\wh{M},\wh{\lambda}_{0})$ (Definition~\ref{def-uiqbot}). Later on, we will prove (Proposition~\ref{prop-future-map-law}) that this map has the same law as the submap of $(M_{0,\infty},\lambda_{0})$ (Definition~\ref{defn-future-map}) lying between the leftmost and rightmost directed paths in $M_{0,\infty}$ from the initial vertex $\lambda_{0}^{-}$ of the root edge $\lambda_{0}$ to $\infty$. 

Most of the main definitions and results in this section are introduced and stated in Section~\ref{subsec:setting and main statement}. We then prove these results in Sections~\ref{subsec:cut vertex quadrant map} and~\ref{subsec:independence quadrant map}. Finally, we will prove an additional property of the quadrant map in Section~\ref{subsec:first bead} that will be later used in the proof of Theorem~\ref{thm-busemann-property}\ref{item-busemann-sup}.\\

This section is parallel to \cite[Section 4]{bg-bipolar-directed}. Several arguments in \cite{bg-bipolar-directed} work verbatim under our much more general setting except for a few minor differences and generalizations. For these arguments, we cite their counterparts in \cite{bg-bipolar-directed} for details and only emphasize the differences and generalizations. To help the readers, we intentionally keep the numbering of the main definitions, propositions and lemmas in this section from Definition~\ref{def-uiqbot} to Proposition~\ref{prop:left-right independence geodesic} in line with their counterparts in \cite{bg-bipolar-directed}. For each corresponding pair of parallel statements across the two papers, the only difference in their numbering is the section number (e.g.~the counterparts of our Definitions~\ref{def-uiqbot} and~\ref{def-cut-vertex-gen} are \cite[Definitions 4.1 and 4.2]{bg-bipolar-directed}).\\

Recall Section~\ref{subsec:notation} for necessary notation.

\subsection{Definitions and results}\label{subsec:setting and main statement}
We start with the following definition on random walks. Recall that $\mcl Z=(\mcl L,\mcl R) : \BB {Z} \to \BB Z^2$ is a bi-infinite random walk with i.i.d.~increments in $\mcl{I}$ of distribution $\nu$ in \eqref{eq:nu-distrib}. Let $\wh{\mcl Z} = (\wh{\mcl L} , \wh{\mcl R}):\BB{Z}_{\geq 0}\to\BB{Z}^{2}$ be the one-sided infinite random walk obtained from $\mcl Z|_{[0,\infty)}$ by conditioning $\mcl L$ to stay non-negative for all time in the sense of~\cite[Theorem 1]{bd-conditioning}\footnote{The setting of \cite[Theorem 1]{bd-conditioning} is only for one-dimensional random walks, but it can be applied here in the following way. Our $\mcl{Z}|_{[0,\infty)}=(\mcl{L},\mcl{R})|_{[0,\infty)}$ can be obtained by first sampling $\mcl{L}$ according to its marginal law, and then sampling steps of $\mcl{R}$ according to their conditional law given $\mcl{L}$. We can apply \cite[Theorem 1]{bd-conditioning} when sampling $\mcl{L}$ and conditioning on it to stay non-negative, and it is clear that the conditional law of the steps of $\mcl{R}$ given $\mcl{L}$ is the same before and after the extra conditioning on $\mcl{L}$.}. To describe this process more explicitly, we introduce the subsequent definitions and notation following \cite[Section 2]{bd-conditioning}. 

Let $(H,T)=\big((H_{k},T_{k})\big)_{k\geq 0}$ be the strict descending ladder process of the one-dimensional random walk $\mcl{L}|_{[0,\infty)}$. That is, $T_{0}=0$, and 
\begin{equation}\label{eq:ascending ladder process}
H_{k}=-\mcl{L}(T_{k}),\quad T_{k+1}=\min\big\{j>T_{k}:\mcl{L}(j)<-H_{k}\big\},\quad\text{for all }k\geq 0,   
\end{equation}
(Note that since $\mcl{L}|_{[0,\infty)}$ has i.i.d.~steps of zero mean and finite variance by \eqref{eq:moment assumption}, the stopping times $T_{k},k\geq 0$ are almost surely all finite. In addition, our convention differs from that of \cite[Section 2]{bd-conditioning} by a sign. That is, \cite[Section 2]{bd-conditioning} considers the strict ascending ladder process of $-\mcl{L}|_{[0,\infty)}$, while we consider the strict descending ladder process of $\mcl{L}|_{[0,\infty)}$.) The random variable $H_{1}$ (resp.\ $T_{1}$) is known as the first strict descending ladder height (resp.\ epoch) of $\mcl{L}|_{[0,\infty)}$. 

Let $\BB{P}_{0}$ be the law of $\mcl{L}|_{[0,\infty)}$ normalized to start from $0$ at time $0$. Then the renewal function associated with $H_{1}$ is 
\begin{equation}\label{eq:renewal function}
U(x):=\sum_{k\geq 0}\BB{P}_{0}[H_{k}\leq x],\quad x\in\BB{R}_{\geq 0}.    
\end{equation}
(We choose to use the notation $U(x)$ instead of $V(x)$ as in \cite[Section 2]{bd-conditioning} to avoid a conflict of notation with another $V(x)$ that appears later.) In particular, $U(0)=1$. We remark that the function $U$ is made explicit in \cite[(4.1)]{bg-bipolar-directed} as $U(x)=[x]+1,x\in\BB{R}_{\geq 0}$ under their uniform bipolar-oriented triangulation setting. For our much more general setting, we do not need an explicit formula for $U$, but only need to know that $U$ grows asymptotically linearly in $x$; see Lemma~\ref{lem:aymptotic linear}.

Now, fix an arbitrary $z=(x,y)\in \BB{Z}_{\geq 0} \times \BB Z$, and write $\BB{P}_{z}$ (resp.\ $\wh{\BB P}_z$) for the law of $\mcl{Z}|_{[0,\infty)}$ (resp.\ $\wh{\mcl Z}$), normalized to start from $z$ at time $0$. Then $\wh{\BB{P}}_{z}$ is defined as the $h$-transform of $\BB{P}_{z}$ by acting the function $U$ on the first coordinate. That is,  $\wh{\BB{P}}_{z}$ is the law of the time-homogeneous Markov chain on $\BB{Z}_{\geq 0}\times\BB{Z}$ with the transition function
\begin{equation}\label{eq:transition function}
\wh{p}\big((x_{1},y_{1}),(x_{2},y_{2})\big)=\frac{U(x_{2})}{U(x_{1})}\nu(x_{2}-x_{1},y_{2}-y_{1}),\quad(x_{1},y_{1}),(x_{2},y_{2})\in\BB{Z}_{\geq 0}\times\BB{Z}.  
\end{equation}
Equivalently, for each $n \geq 0$, the $\wh{\BB P}_z$-law of $\wh{\mcl Z}|_{[0,n]}$ is obtained by weighting the $\BB P_z$-law of $\mcl Z|_{[0,n]}$ by  
\begin{equation}\label{eqn-cond-walk-rn}
\frac{U\big(\mcl{L}(n)\big)}{U(x)}\BB 1\big\{\mcl L(j) \geq 0\text{ for all }j\in [0,n]\cap\BB Z\big\}. 
\end{equation} 
Note that since $\mcl{L}$ and $\mcl{R}$ are correlated under $\BB{P}_{z}$, the law of $\wh{\mcl{R}}$ under $\wh{\BB{P}}_{z}$ is not the same as the law of $\mcl{R}$ under $\BB{P}_{z}$.\\

We are now ready to give the following definition. We stress that the map defined below almost surely has no missing edges.
\begin{definition} \label{def-uiqbot}
Suppose $\wh{\mcl{Z}}$ is normalized to start from $(0,0)$ at time $0$ and has law $\wh{\BB{P}}_{(0,0)}$. Let $(\wh M,\wh{\lambda}_{0})$ be the infinite bipolar-oriented planar map obtained from $\wh{\mcl Z}$ via the infinite KMSW procedure in Definition~\ref{def:infinite KMSW}, where the root edge $\wh{\lambda}_{0}$ of $\wh M$ is the edge where the KMSW procedure starts. We call $(\wh{M},\wh{\lambda}_{0})$ the \textbf{quadrant map}.
\end{definition}

The infinite bipolar-oriented planar map $\wh M$ almost surely has no missing edges, has a unique source, which is the initial vertex $\wh{\lambda}_{0}^{-}$, and has no sink (the sink is ``at $\infty$''). This will be clear after Proposition~\ref{prop-future-map-law}, where we prove that $(\wh{M},\wh{\lambda}_{0})$ has
the same law as the “first quadrant” in the infinite $\Omega$-weighted bipolar-oriented planar map $(M_{-\infty,\infty},\lambda_{0})$ bounded by $\beta_{0}$ and $\{\lambda_
{0}\}\cup\beta_{0}^{R}$, the leftmost and rightmost directed paths in $(M_{0,\infty},\lambda_{0})$ from the initial vertex $\lambda_{0}^{-}$ to $\infty$; see Figure~\ref{fig-flow-line-def} for an illustration. This is the main reason behind the choice of the name ``quadrant map''. We define the \textbf{left} (resp.\ \textbf{right}) \textbf{boundary} of $(\wh{M},\wh{\lambda}_{0})$ to be the path on the boundary of the external face of $\wh{M}$ from $\wh{\lambda}_{0}^{-}$ to $\infty$ with the external face
immediately to the left (resp. right). Proposition~\ref{prop-future-map-law} will imply that these two paths have the same law as $\beta_{0}$ and $\{\lambda_{0}\}\cup\beta_{0}^{R}$ respectively.

In particular,  $\wh{\lambda}_{0}$ is the first edge on the right boundary of $(\wh{M},\wh{\lambda}_{0})$. Indeed, $\wh{\lambda}_{0}$ is the starting edge of all the finite maps built from $\wh{\mcl{Z}}|_{[0,n]},n\geq 0$ via the finite KMSW procedure in Definition~\ref{def-kmsw}, and thus lies on the lower-right boundaries (recall Definitions~\ref{defn:planar-map-with-missing-edges} and~\ref{defn:bound-edges}) of all these maps. So it also lies on the right boundary of $(\wh{M},\wh{\lambda}_{0})$ by Definition~\ref{def:infinite KMSW}.\\

\noindent\textbf{Remark.}
To help the readers, we explain in more detail the construction in Definition~\ref{def-uiqbot}. Recall from Definitions~\ref{defn:planar-map-with-missing-edges} and~\ref{defn:bound-edges} the definitions of the four boundaries $\pll\frk{m},\plr\frk{m},\pul\frk{m},\pur\frk{m}$ of a finite planar map $\frk{m}$ with missing edges.

For every $j\in\BB{Z}_{\geq 0}$, write $\wh{M}_{0,j}$ as the map with missing edges and an acyclic orientation built from $\wh{\mcl{Z}}|_{[0,j]}$ via the KMSW procedure in Definition~\ref{def-kmsw} under the law $\wh{\BB{P}}_{(0,0)}$, so that $\wh{M}$ is the increasing union of $\wh{M}_{0,j},j\geq 0$ by Definition~\ref{def:infinite KMSW}. Then since $\wh{\mcl{L}}(0)=0$ and $\wh{\mcl{L}}(j)\geq 0$ for all $j\geq 0$ under $\wh{\BB{P}}_{(0,0)}$, Lemma~\ref{lem:four boundary}\ref{boundary:numbers} implies that the lower-left boundary $\pll\wh{M}_{0,j}$ is empty for all $j\geq 0$. Furthermore, one can show that almost surely under $\wh{\BB{P}}_{(0,0)}$, $\inf_{j\geq 0}\wh{\mcl{R}}(j)=-\infty$, and there are infinitely many $j\geq 0$ such that $\wh{\mcl{R}}(j)\leq \wh{\mcl{R}}(n),\ \forall n\leq j-1$; see Lemma~\ref{lem:convergence to Brownian motion}. For any such $j$, Lemma~\ref{lem:four boundary}\ref{boundary:numbers} implies that the upper-right boundary $\pur\wh{M}_{0,j}$ is empty. Together with Definition~\ref{def-kmsw}, this means that no missing edge can stay on the upper-right boundary of $\wh{M}_{0,j}$ for infinite times. Using the above two properties, Definition~\ref{def:infinite KMSW} implies that almost surely under $\wh{\BB{P}}_{(0,0)}$, $\wh{M}$ has no missing edges, a unique source $\wh{\lambda}_{0}^{-}$, and no sink.

Now, Lemma~\ref{lem:four boundary}\ref{boundary:increasing-lower} implies that the lower-right boundaries $\plr\wh{M}_{0,j},j\geq 0$ form an increasing sequence of sets. Thanks to Lemma~\ref{lem:four boundary}\ref{boundary:numbers} and the fact that $\inf_{j\geq 0}\wh{\mcl{R}}(j)=-\infty$ a.s., almost surely under $\wh{\BB{P}}_{(0,0)}$, these sets increase to an infinite set as $j\to\infty$. The limit infinite set becomes  the right boundary of $\wh{M}$. Meanwhile, later on, Lemma~\ref{lem:stay above} will imply that almost surely under $\wh{\BB{P}}_{(0,0)}$, $\lim_{j\to\infty}\wh{\mcl{L}}(j)=\infty$, and there are infinitely many $j\geq 0$ such that $\wh{\mcl{L}}(j)< \wh{\mcl{L}}(n),\ \forall n>j$. For any such $j$, Lemma~\ref{lem:four boundary}\ref{boundary:numbers} implies that the active edge $\wh{\lambda}_{j}$ of $\wh{M}_{0,j}$ will stay on the upper-left boundary $\pll\wh{M}_{0,n}$ for all $n\geq j$. These edges will form the left boundary of $\wh{M}$.\\

We remark that in \cite{bg-bipolar-directed} and under the uniform bipolar-oriented triangulation setting, the quadrant map $(\wh{M},\wh{\lambda}_{0})$ is called the uniform infinite quarter-plane bipolar-oriented triangulation (UIQBOT). Finally, we expect, but do not prove in this work that $\wh{M}$ is the (directed) Benjamini-Schramm local limit of a random $\Omega$-weighted bipolar-oriented planar map of a fixed size in Definition~\ref{defn:doub-or-map-1} around its source when the size and the left and right boundary lengths all tend to infinity.\\

The first main result in this subsection is that the quadrant map $(\wh{M},\wh{\lambda}_{0})$ almost surely has infinitely many cut vertices, defined below.
\begin{definition} \label{def-cut-vertex-gen}
A vertex $v$ of $\wh{M}$ is a \textbf{cut vertex of $\wh{M}$} if $v$ lies on both the left and right boundaries of $\wh{M}$.
\end{definition}
Equivalently, $v$ is a cut vertex of $\wh{M}$ if and only if either $v$ is the unique source vertex $\wh{\lambda}_{0}^{-}$ of $\wh{M}$ or removing $v$ disconnects $\wh{M}$.  
\begin{proposition}\label{prop-cut-vertex-gen} 
Under the law $\wh{\BB{P}}_{(0,0)}$, almost surely, the map $\wh{M}$ has infinitely many cut vertices. 
\end{proposition}

We will prove Proposition~\ref{prop-cut-vertex-gen} using estimates for the random walk $\wh{\mcl{Z}}$. Proposition~\ref{prop-cut-vertex-gen} will play an essential role in the proof of the existence of the Busemann function (Theorem~\ref{thm-busemann}). The reason is that the existence of cut vertices forces any two sufficiently long directed paths in $\wh{M}$ (which has the same law as a submap of $M_{0,\infty}$ by Proposition~\ref{prop-future-map-law}) to have a vertex in common. Taking these paths as XDP geodesics will allow us to verify the
condition \eqref{eqn-busemann-lim-2} for Theorem~\ref{thm-busemann}.

\begin{remark}\label{rem:wedge}
Proposition~\ref{prop-cut-vertex-gen} may be surprising in light of known facts in the continuum. Indeed, from mating of trees theory (see, e.g., \cite[Theorems 1.3 and 3.5]{ag-disk}) the map $\wh{M}$ is the discrete
analog of a $\gamma$-LQG wedge of weight $\gamma^{2}/2$ for the $\gamma$ in \eqref{eq:rho-corr}. The walk $\wh{\mcl{Z}}$ is the discrete analog of the left/right boundary length process for an $\text{SLE}_{16/\gamma^{2}}(8/\gamma^{2}-4,0)$ curve on this LQG wedge. Weight $\gamma^{2}/2$ is exactly the critical weight for a $\gamma$-LQG wedge to have cut points: a $\gamma$-LQG wedge of weight $W\geq \gamma^{2}/2$ is homeomorphic to the half-plane, whereas a $\gamma$-LQG wedge of weight $W<\gamma^{2}/2$ is homeomorphic to a countable string of domains that are each homeomorphic to a disk with two marked
points, glued together end-to-end \cite[Sections 4.2 and 4.4]{wedges}. Intuitively, the reason why our
infinite planar map $\wh{M}$ has cut vertices whereas its continuum counterpart is homeomorphic to the half-plane is that the cut vertices of $\wh{M}$ are very sparse, so they disappear when one passes to the
scaling limit.
\end{remark}

As an easy consequence of Proposition~\ref{prop-cut-vertex-gen}, we get that infinite XDP geodesics in the quadrant map
exist. The following definition generalizes Definition~\ref{def-geodesic} to infinite planar maps.

\begin{definition} \label{def-infinite-geo}
Let $\frk{m}$ be an infinite planar map equipped with an acyclic orientation, and fix an arbitrary $x\in\mcl{V}(\frk{m})$. A directed path $\frk{p} : \BB{Z}_{\geq 1} \to \mcl E(\frk{m})$ starting from $x$ is an \textbf{$\XDP$ geodesic in $\frk{m}$ from $x$ to $\infty$} if for any integers $1 \leq a \leq b < \infty$, the path $\frk{p}|_{[a,b]}$ is the longest (if $\XDP = \op{LDP}$) or shortest (if $\XDP = \op{SDP}$) directed path between its starting and ending vertices. We say that $\frk{p}$ is the \textbf{leftmost} (resp.\ \textbf{rightmost}) $\XDP$ \textbf{geodesic in $\frk{m}$ from $x$ to $\infty$} if any other $\XDP$ geodesic in $\frk{m}$ from $x$ to $\infty$ lies weakly to the right (resp.\ left) of $\frk{p}$. That is, any such $\XDP$ geodesic is contained in the submap of $\frk{m}$ lying to the right (resp.\ left) of $\frk{p}$ and to the left (resp.\ right) of the rightmost (resp.\ leftmost) directed path in $\frk{m}$ from $x$ to $\infty$, including the vertices and edges on these paths. 
\end{definition}

It is clear that in the above definition, for every $x\in\mcl{V}(\frk{m})$, if the leftmost XDP geodesic in $\frk{m}$ from $x$ to $\infty$ exists, then it is unique, and the leftmost and rightmost directed paths in $\frk{m}$ from $x$ to $\infty$ both exist. The same holds if we replace leftmost with rightmost.

\begin{lemma}\label{lem:leftmost directed geodesic in quadrant map}
Let $(\wh{M},\wh{\lambda}_{0})$ be the quadrant map as in Definition~\ref{def-uiqbot}. Under the law $\wh{\BB{P}}_{(0,0)}$, almost surely, for each vertex $x$ in $\wh{M}$, there is a unique leftmost $\XDP$ geodesic in $\wh{M}$ from $x$ to $\infty$. In addition, the same result holds verbatim if we replace leftmost with rightmost. 
\end{lemma}

The next proposition extends Lemma~\ref{lem-lr-ind} to the infinite map $\wh{M}$. This proposition will play an essential role in the proof of the independence of Busemann increments (Theorem~\ref{thm-busemann-property}~\ref{item-busemann-ind}).
\begin{proposition}\label{prop:left-right independence geodesic}
Let $(\wh{M},\wh{\lambda}_{0})$ be the quadrant map as in Definition~\ref{def-uiqbot}. By Lemma~\ref{lem:leftmost directed geodesic in quadrant map}, there is a unique leftmost $\XDP$ geodesic $\wh{P}$ in $\wh{M}$ from $\wh{\lambda}_{0}^{-}$ to $\infty$. Let $\wh{M}^{L}$ and $\wh{M}^{R}$ be respectively the submaps of $\wh{M}$ consisting of the vertices, edges and faces of $\wh{M}$ that lie weakly to the left and right of $\wh{P}$ (including the vertices and edges on $\wh{\BB{P}}$). Then $\wh{M}^{L}$ and $\wh{M}^{R}$ are independent. In addition, the same result holds verbatim if we replace leftmost with rightmost.
\end{proposition}

Note that \cite[Lemma 4.6 and Proposition 4.7]{bg-bipolar-directed} only consider the leftmost case, while here their generalized counterparts, Lemma~\ref{lem:leftmost directed geodesic in quadrant map} and Proposition~\ref{prop:left-right independence geodesic}, consider both the leftmost case and the rightmost case. Strictly speaking, only the leftmost case is needed to prove the main results of this work, while the rightmost case will be needed for some results that will be useful in a future work that includes all the authors of this paper \cite{BBGW26}; see Section~\ref{subsec:busemann vertical}. That said, replacing the leftmost convention with the rightmost convention does not affect any part of the proofs.\\

Proposition~\ref{prop-cut-vertex-gen} and Lemma~\ref{lem:leftmost directed geodesic in quadrant map} will be proved in Section~\ref{subsec:cut vertex quadrant map}, and Proposition~\ref{prop:left-right independence geodesic} will be proved in Section~\ref{subsec:independence quadrant map}.

\subsection{Existence of cut vertices in the quadrant map}\label{subsec:cut vertex quadrant map}   
In this subsection, we prove Proposition~\ref{prop-cut-vertex-gen} and Lemma~\ref{lem:leftmost directed geodesic in quadrant map}. The proofs follow the idea of the proofs of \cite[Proposition 4.3 and Lemma 4.6]{bg-bipolar-directed} in \cite[Section 4.2]{bg-bipolar-directed}. However, since we are in a much more general setting, quite a lot of details need to be adapted. We try to be consistent with the structure of \cite[Section 4.2]{bg-bipolar-directed}, and skip the parts in \cite[Section 4.2]{bg-bipolar-directed} that remain verbatim.\\

We first prove Proposition~\ref{prop-cut-vertex-gen}. The following lemma reduces the proof of Proposition~\ref{prop-cut-vertex-gen} to random walk estimates. We introduce the following notation. For every $n\in\BB{Z}_{\geq 1}$, write $\wh{\lambda}_{n}$ for the edge in $\wh{M}$ corresponding to the step $\wh{\mcl{Z}}(n)-\wh{\mcl{Z}}(n-1)$ in the infinite KMSW procedure in Definition~\ref{def:infinite KMSW} that builds $\wh{M}$ from $\wh{\mcl{Z}}$, so that $\{\wh{\lambda}_{n}\}_{n\in\BB{Z}_{\geq 0}}$ gives an enumeration of all the edges in $\wh{M}$. In addition, for all $0\leq a\leq b\leq \infty$, we use $\wh{M}_{a,b}$ to denote the planar map with missing edges and an acyclic orientation that is built from $\wh{\mcl{Z}}|_{[a,b]}$ by the KMSW procedure in Definitions~\ref{def-kmsw} and~\ref{def:infinite KMSW}, so that $\wh{M}_{0,\infty}=\wh{M}$. (We simply assume that $\wh{M}_{\infty,\infty}$ is an empty map.)
\begin{lemma}\label{lem:cut vertex random walk}
Under the law $\wh{\BB{P}}_{(0,0)}$, the following holds almost surely for every $n\in\BB{Z}_{\geq 0}$. First, the following two properties are equivalent.
\begin{enumerate}[leftmargin=*]
\item\label{cut vertex} The vertex $\wh{\lambda}_{n}^{-}$ is a cut vertex of $\wh{M}$ (Definition~\ref{def-cut-vertex-gen}) and $\wh{\lambda}_{j}^{-}\neq \wh{\lambda}_{n}^{-}$ for each $0\leq j\leq n-1$.
\item\label{An and Bn} The event $A_{n}\cap B_{n}$ occurs, where 
\begin{equation}\label{eq:def of An and Bn}
A_{n}:=\Big\{\wh{\mcl{R}}(n)\leq \wh{\mcl{R}}(j)-1,\forall 0\leq j\leq n-1\Big\}\quad\text{and}\quad B_{n}:=\Big\{\wh{\mcl{L}}(j)\geq \wh{\mcl{L}}(n),\ \forall j\geq n\Big\}.    
\end{equation}
\end{enumerate}
Second, when the above two properties hold and $n>0$, $\wh{\mcl{Z}}(n)-\wh{\mcl{Z}}(n-1)=(1,-1)$, and $\wh{M}_{0,n-1}$ is the submap of $\wh{M}$ between the cut vertices $\wh{\lambda}_{0}^{-}$ and $\wh{\lambda}_{n}^{-}$.
\end{lemma}

Lemma~\ref{lem:cut vertex random walk} is the generalization of \cite[Lemma 4.8]{bg-bipolar-directed}. Note that \cite[Lemma 4.8]{bg-bipolar-directed} only contains the first equivalence statement, while our second statement will be useful in the proof of Lemma~\ref{lem:first bead distribution} in Section~\ref{subsec:first bead}.
\begin{proof}
The case when $n=0$ is trivial by definitions, and we fix $n\in\BB{Z}_{\geq 1}$. We first prove the first equivalence statement. Suppose that \ref{cut vertex} holds. Then we must have $\wh{\mcl{Z}}(n)-\wh{\mcl{Z}}(n-1)=(1,-1)$. Otherwise, Definition~\ref{def-kmsw} implies that either $\wh{\lambda}_{n}^{-}=\wh{\lambda}_{j}^{-}$ for some $0\leq j\leq n-1$, or the lower-left boundary $\pll\wh{M}_{0,n}$ is not empty, which means that $\wh{\mcl{L}}(n)<0$ by Lemma~\ref{lem:four boundary}\ref{boundary:numbers} and violates the non-negativity of $\wh{\mcl{L}}$. Now, since $\wh{\lambda}_{n}^{-}$ lies on the right boundary of $\wh{M}$, which is the union of $\wh{M}_{0,n},n\geq 0$ by Definition~\ref{def:infinite KMSW}, the face in $\wh{M}_{0,n}$ that lies immediately to the right of $\wh{\lambda}_{n}^{-}$ is the external face of $\wh{M}_{0,n}$. As a result, by checking the cases of Definition~\ref{def-kmsw}, we must fall into Case~\ref{step:(1,-1)}\ref{step (1,-1):empty} when constructing $(\wh{M}_{0,n},\wh{\lambda}_{n})$ from $(\wh{M}_{0,n-1},\wh{\lambda}_{n-1})$. So $\#\plr\wh{M}_{0,n}=\#\plr\wh{M}_{0,n-1}+1$, which implies that $A_{n}$ occurs by Lemma~\ref{lem:four boundary}\ref{boundary:numbers}. Meanwhile, since $\wh{\lambda}_{n}^{-}$ also lies on the left boundary of $\wh{M}$, it follows from Definition~\ref{def-kmsw} and~\ref{def:infinite KMSW} that the lower-left boundary $\pll\wh{M}_{n,j}$ is empty for all $j\geq n$. So $B_{n}$ also occurs by Lemma~\ref{lem:four boundary}\ref{boundary:numbers}.

On the other hand, suppose that \ref{An and Bn} holds. The case $n=0$ is trivial, and we assume $n>0$. Then because $A_{n}$ occurs, Lemma~\ref{lem:four boundary}\ref{boundary:numbers} implies that $\wh{\lambda}_{n}\in \plr\wh{M}_{0,n}\setminus \plr\wh{M}_{0,n-1}$. As a result, by checking the cases of Definition~\ref{def-kmsw}, we must fall into Case~\ref{step:(1,-1)}\ref{step (1,-1):empty} when constructing $(\wh{M}_{0,n},\wh{\lambda}_{n})$ from $(\wh{M}_{0,n-1},\wh{\lambda}_{n-1})$. Thus $\wh{\lambda}_{n}^{-}$ lies on both the lower-right boundary $\plr\wh{M}_{0,n-1}$ and the (possibly degenerate) upper-right boundary $\pur\wh{M}_{0,n-1}$. So $\wh{\lambda}_{n}^{-}$ is a sink in $\wh{M}_{0,n-1}$ by Lemma~\ref{lem:four boundary}\ref{boundary:souce or sink}, and $\wh{\lambda}_{j}^{-}\neq \wh{\lambda}_{n}^{-}$ for each $0\leq j\leq n-1$. In addition, because $B_{n}$ occurs, Lemma~\ref{lem:four boundary}\ref{boundary:numbers} implies that the lower-left boundary $\pll\wh{M}_{n,j}$ is empty for all $j\geq n$. Combining this with the fact that we fall into Case~\ref{step:(1,-1)}\ref{step (1,-1):empty} when constructing $(\wh{M}_{0,n},\wh{\lambda}_{n})$ from $(\wh{M}_{0,n-1},\wh{\lambda}_{n-1})$, Definition~\ref{def-kmsw} then further implies that for all $j\geq n$, removing the vertex $\wh{\lambda}_{n}^{-}$ disconnects $\wh{M}_{0,j}$ into two parts: $\wh{M}_{0,n-1}$ and $\wh{M}_{n,j}$. Sending $j\to\infty$ and using Definition~\ref{def:infinite KMSW}, we obtain that removing the vertex $\wh{\lambda}_{n}^{-}$ disconnects $\wh{M}=\wh{M}_{0,\infty}$ into two parts: $\wh{M}_{0,n-1}$ and $\wh{M}_{n,\infty}$. So $\wh{\lambda}_{n}^{-}$ is a cut vertex of $\wh{M}$.

We then prove the second statement. As we have proved in the last paragraph that we are in Definition~\ref{def-kmsw} Case~\ref{step:(1,-1)}\ref{step (1,-1):empty} when constructing $(\wh{M}_{0,n},\wh{\lambda}_{n})$ from $(\wh{M}_{0,n-1},\wh{\lambda}_{n-1})$, the second statement follows directly from Definition~\ref{def-kmsw}.
\end{proof}

By Lemma~\ref{lem:cut vertex random walk}, Proposition~\ref{prop-cut-vertex-gen} is equivalent to the statement that almost surely under $\wh{\BB{P}}_{(0,0)}$, there are infinitely many $n\in\BB{Z}_{\geq 0}$ such that the events $A_{n}$ and $B_{n}$ in \eqref{eq:def of An and Bn} both occur. To prove this statement, we first observe that the set of such $n$ is a discrete-time renewal process under $\wh{\BB{P}}_{(0,0)}$. This is the generalization of \cite[Lemma 4.9]{bg-bipolar-directed}, whose statement and proof remain verbatim and are thus skipped here. After this, we then use estimates for the
random walk $\wh{\mcl{Z}}$ to obtain that $\sum_{n=1}^{\infty}\wh{\BB{P}}_{(0,0)}[A_{n}\cap B_{n}]=\infty$ (Lemma~\ref{lem:sum of probability is infinity}). This is the generalization of \cite[Lemma 4.12]{bg-bipolar-directed}, whose proof needs adaptation to our much more general setting. This result will then further imply $\sum_{n=1}^{\infty}\mathbbm{1}_{A_{n}\cap B_{n}}=\infty$ almost surely under $\wh{\BB{P}}_{(0,0)}$ by the same standard argument for discrete-time renewal processes as in \cite[Proof of Proposition 4.3]{bg-bipolar-directed}.\\

Skipping the verbatim counterpart of \cite[Lemma 4.9]{bg-bipolar-directed}, we now adapt the proof of \cite[Lemma 4.12]{bg-bipolar-directed} based on \cite[Lemmas 4.10 and 4.11]{bg-bipolar-directed} to obtain the proof of our Lemma~\ref{lem:sum of probability is infinity} based on Lemmas~\ref{lem:aymptotic linear}-\ref{lem:convergence to Brownian motion}. 

The following result is not needed in \cite{bg-bipolar-directed} but necessary here. Recall the renewal function $U$ associated with the one-dimensional random walk $\mcl{L}$ in \eqref{eq:renewal function} that is used in the $h$-transform of $\wh{\BB{P}}_{z}$ from $\BB{P}_{z}$ in \eqref{eq:transition function}. In \cite[(4.1)]{bg-bipolar-directed} under their uniform bipolar-oriented triangulation setting, the function $U$ is made explicit as $U(x)=[x]+1,x\in\BB{R}_{\geq 0}$. For our much more general setting, we do not give an explicit formula for $U$. Instead, we only need the following standard result that $U$ grows asymptotically linearly in $x$. 
\begin{lemma}\label{lem:aymptotic linear}
Let $U$ be as in \eqref{eq:renewal function}. Under the assumption \eqref{eq:moment assumption} for the i.i.d.~step distribution of $\mcl{L}$, there exists a positive constant $c_{U}=c_{U}(\Omega)$ such that $U(x)/x\to c_{U}$ as $x\to\infty$.    
\end{lemma} 
\begin{proof}
Recall in \eqref{eq:ascending ladder process} the definition of the strict descending ladder process $(H,T)=\big((H_{k},T_{k})\big)_{k\geq 0}$ of $\mcl{L}|_{[0,\infty)}$, and that we use $\BB{P}_{0}$ to denote the law of $\mcl{L}|_{[0,\infty)}$ normalized to start from $0$ at time $0$. Let $\BB{E}_{0}$ be the corresponding expectation of $\BB{P}_{0}$. Because $\mcl{L}$ has i.i.d.~steps of zero mean and finite variance by \eqref{eq:moment assumption}, it follows from the Wiener-Hopf factorization that $\BB{E}_{0}[H_{1}]<\infty$. (See e.g.~\cite[p.~612 Section XVIII.5 Theorem 1]{feller-book} for a reference.) So the renewal theorem implies that for every $t$ that is a multiple of the span of the distribution of $H_{1}$ (i.e.~the largest $\lambda$ such that the distribution of $H_{1}$ is supported on $\{k\lambda\}_{k\in\BB{Z}_{\geq 1}}$), we have
\begin{equation}\label{eq:renewwal theorem}
\lim_{x\to\infty}\frac{U(x)-U(x-t)}{t}=\frac{1}{\BB{E}_{0}[H_{1}]}\in(0,\infty).
\end{equation}
(See e.g.~\cite[p.~360 Section XI.1]{feller-book} for a reference.) This equation then clearly implies
\begin{equation}\label{eq:asymptotic linear}
\lim_{x\to\infty}\frac{U(x)}{x}=\frac{1}{\BB{E}_{0}[H_{1}]}\in(0,\infty).   \qedhere 
\end{equation}
\end{proof} 

We then give the generalization of \cite[Lemma 4.10]{bg-bipolar-directed}. Note that in the following lemma, we are essentially in the one-dimensional setting.
\begin{lemma}[{\cite[Lemma 4.1]{CC08}}]\label{lem:stay above}
Let $U$ be as in \eqref{eq:renewal function}. For all $(x,y)\in\BB{Z}_{\geq 0}\times \BB{Z}$ and $s\in[0,x]\cap\BB{Z}$, we have
\begin{equation}\label{eq:stay above general s}
\wh{\BB{P}}_{(x,y)}\Big[\wh{\mcl{L}}(j)\geq x-s,\ \forall j\geq 0\Big]=\frac{U(s)}{U(x)}.
\end{equation}
\end{lemma}

We then give the generalization of \cite[Lemma 4.11]{bg-bipolar-directed}. For the probability distribution $\nu$ in \eqref{eq:nu-distrib}, write $\sigma_{L}$ and $\sigma_{R}$ for the standard deviation of $L$ and $R$ when we set $(L,R)\sim \nu$, and recall that we use $\rho$ to denote the correlation of $L$ and $R$.
\begin{lemma}\label{lem:convergence to Brownian motion}
Suppose the step distribution $\nu$ of $\mcl{Z}$ satisfies \eqref{eq:ass-weights-1} and \eqref{eq:moment assumption}. Then under $\wh{\BB{P}}_{(0,0)}$, the re-scaled walk $\Big\{n^{-1/2}\Big(\wh{\mcl{L}}\big([tn])/\sigma_{L}, \wh{\mcl{R}}\big([tn])/\sigma_{R}\Big)\Big\}_{t\geq 0}$ converges in law with respect to the topology of uniform convergence on compact subsets of $[0,\infty)$ as $n\to\infty$. The limiting process is a 2d Brownian motion of correlation $\rho$ starting from $(0,0)$ at time $0$ and conditioned to stay in the closed right half plane $\big\{(a,b)\in\BB{R}^{2}:a\geq 0\big\}$ for all time. Equivalently, if we let $\mcl{A}$ be a $3d$ Bessel process and $\mcl{B}$ be an independent standard 1d Brownian motion, then the limiting process is $\big(\mcl{A},\rho\mcl{A}+\sqrt{1-\rho^{2}}\mcl{B}\big)$.
\end{lemma}
\begin{proof}
We want to apply \cite[Theorem 2]{dw-limit} with the cone $K$ being equal to the open right half plane $\big\{(a,b)\in\BB{R}^{2}:a>0\big\}$. (Note that $K$ does not contain any point $(0,b)$ for any $b\in\BB{R}$, while $\wh{\mcl{Z}}$ is conditioned to stay non-negative under the law $\wh{\BB{P}}_{(0,0)}$.) That said, the assumptions in \cite[below (2)]{dw-limit} need to be checked, and we provide the technical details in Appendix~\ref{sec:assumption check}.
\end{proof}

We are now ready to prove the following lemma as the generalization of \cite[Lemma 4.12]{bg-bipolar-directed}.

\begin{lemma}\label{lem:sum of probability is infinity}
With $A_{n}$ and $B_{n}$ as in \eqref{eq:def of An and Bn}, we have
\begin{equation}\label{eq:sum of probability is infinity}
\sum_{n=0}^{\infty}\wh{\BB{P}}_{(0,0)}\big[A_{n}\cap B_{n}\big]=\infty.    
\end{equation}
\end{lemma}
\begin{proof}
The proof is verbatim as the proof of \cite[Lemma 4.12]{bg-bipolar-directed}, except that we replace \cite[Lemma 4.10]{bg-bipolar-directed} by Lemma~\ref{lem:stay above} (note that $U(0)=1$), replace \cite[Lemma 4.11]{bg-bipolar-directed} by Lemma~\ref{lem:convergence to Brownian motion}, and, when $n$ is sufficiently large, lose an extra factor $c_{U}=c_{U}(\Omega)>0$ in Lemma~\ref{lem:aymptotic linear} when deducing the counterparts of \cite[(4.4)]{bg-bipolar-directed} and the equations after, which does not affect the argument.    
\end{proof}

\begin{proof}[Proof of Proposition~\ref{prop-cut-vertex-gen}]
The proof is verbatim as \cite[Proof of Proposition 4.3]{bg-bipolar-directed}, except that we replace \cite[Lemma 4.8]{bg-bipolar-directed} by Lemma~\ref{lem:cut vertex random walk} and replace \cite[Lemma 4.12]{bg-bipolar-directed} by Lemma~\ref{lem:sum of probability is infinity}. Note that \cite[Lemma 4.9]{bg-bipolar-directed} remains unchanged, and is not replaced by our Lemma~\ref{lem:aymptotic linear}.
\end{proof}

\begin{proof}[Proof of Lemma~\ref{lem:leftmost directed geodesic in quadrant map}]
For the leftmost case, the proof is verbatim as the proof of \cite[Lemma 4.6]{bg-bipolar-directed}, except that we replace \cite[Proposition 4.3]{bg-bipolar-directed} by Proposition~\ref{prop-cut-vertex-gen} and replace \cite[Definition 3.13]{bg-bipolar-directed} by Definition~\ref{def-geodesic}. For the rightmost case, the verbatim argument still works after we replace every ``leftmost'' into ``rightmost''.
\end{proof}

\subsection{Independence in the quadrant map}\label{subsec:independence quadrant map}
In this subsection, we prove Proposition~\ref{prop:left-right independence geodesic}.
\begin{proof}[Proof of Proposition~\ref{prop:left-right independence geodesic}]
For the leftmost case, the proof is verbatim as that of \cite[Proposition 4.7]{bg-bipolar-directed}, which consists of the whole \cite[Section 4.3]{bg-bipolar-directed}, except for the following differences or generalizations. 

First, all the definitions and results in \cite[Section 4.1]{bg-bipolar-directed} shall be replaced by their generalized counterparts in Section~\ref{subsec:setting and main statement}. For each pair of these parallel statements in two papers, their numbering only differs in the section number (e.g.~the counterparts of our Definitions~\ref{def-uiqbot} and~\ref{def-cut-vertex-gen} are \cite[Definitions 4.1 and 4.2]{bg-bipolar-directed}). The remaining differences or generalizations are recorded as below in the order that they appear in the proofs.
\begin{enumerate}[leftmargin=*,label=(\arabic*)]
\item We remark that \cite[Lemma 4.9]{bg-bipolar-directed} remains unchanged and is not replaced by Lemma~\ref{lem:aymptotic linear}. We also remark that under our generalized setting, the stopping times $\tau_{k}^{R},k\in\BB{Z}_{\geq 0}$ in \cite[(4.7)]{bg-bipolar-directed} are still well-defined because the walk $\wh{\mcl{R}}$ is still downward-skip free, i.e.~its increments have support in $\BB{Z}_{\geq -1}$, and are still all finite almost surely under $\wh{\BB{P}}_{(0,0)}$ since $\inf_{j\geq 0}\wh{\mcl{R}}(j)=-\infty$ a.s. under $\wh{\BB{P}}_{(0,0)}$; see Lemma~\ref{lem:convergence to Brownian motion}. In addition, although not needed in the proof, for every $k\in\BB{Z}_{\geq 0}$, $\wh{\lambda}_{\tau_{k}^{R}}$ is still the $(k+1)$-th edge on the right boundary of $\wh{M}$.
\item In the statement of \cite[Lemma 4.13]{bg-bipolar-directed}, the Boltzmann bipolar-oriented triangulation with fixed left and right boundary lengths is defined in \cite[Definition 3.14]{bg-bipolar-directed}. Here, this definition is replaced by Definition~\ref{def-boltzmann-lr}, where the counterpart object is called the random $\Omega$-weighted bipolar-oriented planar map (with fixed left and right boundary lengths).
\item In the proof of \cite[Lemma 4.13]{bg-bipolar-directed}, \cite[Lemma 3.11]{bg-bipolar-directed} shall be replaced by Lemma~\ref{lem-boltzmann-finite}.
\item\label{conditional independence lemma} In the proof of \cite[Lemma 4.14]{bg-bipolar-directed}, \cite[Lemma 3.15]{bg-bipolar-directed} shall be replaced by the leftmost case of Lemma~\ref{lem-lr-ind}.
\item In the proof of \cite[Lemma 4.15]{bg-bipolar-directed}, \cite[(4.2)]{bg-bipolar-directed} shall be replaced by \eqref{eq:def of An and Bn}.
\end{enumerate}

For the rightmost case, the verbatim argument still works after we replace every ``leftmost'' into ``rightmost''. In particular, in item~\ref{conditional independence lemma} above, the leftmost case of Lemma~\ref{lem-lr-ind} is replaced by the rightmost case of the same lemma.
\end{proof}

\subsection{Law of the first bead}\label{subsec:first bead}
In this subsection, we prove another property of the quadrant map in Definition~\ref{def-uiqbot}; see Lemma~\ref{lem:first bead distribution}. This result will be useful in the proof of Theorem~\ref{thm-busemann-property}\ref{item-busemann-sup}.\\

We stress that all the planar maps in this subsection do not have missing edges (recall Definitions~\ref{defn:planar-map-with-missing-edges} and~\ref{defn:bound-edges}).

\begin{definition}\label{def:bead}
A \textbf{bead} is a finite bipolar-oriented planar map $\frk{m}$ with at least one edge such that the left and right boundary paths of $\frk{m}$ have no common vertices other than the source and sink of $\frk{m}$.    
\end{definition} 
See Figure~\ref{fig-bipolar} left for an example of a bead. In particular, the map consisting of a single directed edge is a bead.\\

For the rest of this subsection, we recall Section~\ref{subsec:notation} and the part of Section~\ref{subsec:setting and main statement} before Proposition~\ref{prop-cut-vertex-gen} for necessary background terminology and notation. 

\begin{figure}
\centering
\includegraphics[width=0.5\linewidth]{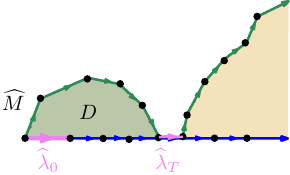}
\caption{Illustration for the first bead $D$ of $(\wh{M},\wh{\lambda}_{0})$ colored in green. The reader can compare this figure to Figure~\ref{fig-flow-line-def} right bottom.}
\label{fig-first-bead}
\end{figure}
Let $(\wh{M},\wh{\lambda}_{0})$ be the quadrant map from Definition~\ref{def-uiqbot}. Thanks to Proposition~\ref{prop-cut-vertex-gen}, under the law $\wh{\BB{P}}_{(0,0)}$, almost surely, $\wh{M}$ has infinitely many cut vertices defined in Definition~\ref{def-cut-vertex-gen}. Let $D$ be the finite submap of $\widehat M$ between its unique source (i.e.~the initial vertex of $\wh{\lambda}_{0}$) and the first subsequent cut vertex of the left and right boundaries of $\wh{M}$ in the order that respects the orientations of these boundary paths. Then $D$ is a bead by Definition~\ref{def:bead}. We call $D$ the \textbf{first bead} of $\wh{M}$. See Figure~\ref{fig-first-bead} for an illustration. 

\begin{lemma}\label{lem:first bead distribution}
Let $\nu$ be the distribution in \eqref{eq:nu-distrib}. Let $(\wh{M},\wh{\lambda}_{0})$ be the quadrant map in Definition~\ref{def-uiqbot}. For every non-external face $F$ in a bipolar-oriented planar map, denote by $\ell_{F}$ (resp.\ $r_{F}$) the left (resp.\ right) boundary length of $F$. Then the distribution of the first bead $D$ of $\wh{M}$ is given by
\begin{equation}\label{eq:first bead distribution} 
\wh{\BB{P}}_{(0,0)}[D=\mathfrak d]=\nu(1,-1)^{\#\mcl E(\mathfrak d)-\#\mcl F(\mathfrak d)} \prod_{F\in\mcl F(\mathfrak d)}\nu(1-r_F,\ell_F-1),\quad\text{for every finite bead }\frk{d}.
\end{equation}     
\end{lemma}
\begin{proof}
Fix an arbitrary finite bead $\frk{d}$. Recall that for every $n\geq 1$, $\wh{\lambda}_{n}$ is the edge in $\wh{M}$ corresponding to the step $\wh{\mcl{Z}}(n)-\wh{\mcl{Z}}(n-1)$ in the infinite KMSW procedure that builds $\wh{M}$ from $\wh{\mcl{Z}}$. 

Let $T$ be the first positive time such that $\wh{\lambda}_{T}^{-}$ is a cut vertex of $\wh{M}$ and $\wh{\lambda}_{j}^{-}\neq \wh{\lambda}_{T}^{-}$ for each $0\leq j\leq T-1$. Then by Lemma~\ref{lem:cut vertex random walk}, the submap of $\wh{M}$ between its unique source and $\wh{\lambda}_{T}^{-}$ corresponds to $\wh{\mcl{Z}}|_{[0,T-1]}$ under the infinite KMSW procedure that builds $\wh{M}$ from $\wh{\mcl{Z}}$. Combined with the minimality of $T$, this further means that the aforementioned submap is exactly the first bead $D$ of $\wh{M}$. As a result, again using Lemma~\ref{lem:cut vertex random walk}, we obtain that the event $\{D=\frk{d}\}$ implies the following three events.
\begin{enumerate}[leftmargin=*,label=\arabic*]
\item\label{KMSW and frkd} Applying the KMSW procedure in Definition~\ref{def-kmsw} to $\wh{\mcl{Z}}|_{[0,T-1]}$ gives $\frk{d}$.
\item\label{(1,-1) step} We have $\wh{\mcl{Z}}(T)-\wh{\mcl{Z}}(T-1)=(1,-1)$.
\item\label{L large} We have $\wh{\mcl{L}}(j)\geq \wh{\mcl{L}}(T)$ for all $j\geq T$.
\end{enumerate}
On the other hand, we prove that the intersection of the above three events also implies the event $\{D=\frk{d}\}$. Recall the definitions of a planar map with missing edges and its four boundaries from Definitions~\ref{defn:planar-map-with-missing-edges} and~\ref{defn:bound-edges}. Then since $\frk{d}$ has no missing edges, $\#\pur\frk{d}=0$. So the event in~\ref{KMSW and frkd} implies that $\wh{\mcl{R}}(T-1)=\min_{0\leq j\leq T-1}\wh{\mcl{R}}(j)$ by our choice of $T$ and Lemma~\ref{lem:four boundary}\ref{boundary:numbers}. Together with the events in~\ref{(1,-1) step} and~\ref{L large}, these three events imply the event $\{D=\frk{d}\}$ by Lemma~\ref{lem:cut vertex random walk}.

Denote by $E$ the event in \ref{KMSW and frkd}. Then given the event $E$, we have $T=\#\mcl{E}(\frk{d})$ by Definition~\ref{def-kmsw}. Combining this with the last paragraph, the Markov property of $\wh{\mcl{Z}}$ on the deterministic time $\#\mcl{E}(\frk{d})$ then further gives
\begin{equation}\label{eq:compute the distribution using three events}
\begin{split}
\wh{\BB{P}}_{(0,0)}[D=\frk{d}]&=\wh{\BB{P}}_{(0,0)}\Big[E,\ \wh{\mcl{Z}}(T)-\wh{\mcl{Z}}(T-1)=(1,-1),\ \wh{\mcl{L}}(j)\geq \wh{\mcl{L}}(T),\forall j\geq T\Big]\\
&=\wh{\BB{P}}_{(0,0)}\Big[E,\ \wh{\mcl{Z}}(T)-\wh{\mcl{Z}}(T-1)=(1,-1)\Big]\cdot\wh{\BB{P}}_{\wh{\mcl{Z}}(T)}\Big[\wh{\mcl{L}}(j)\geq \wh{\mcl{L}}(0),\forall j\geq 0\Big].
\end{split}
\end{equation}
Recall that $U(0)=1$ by \eqref{eq:renewal function}. Then \eqref{eqn-cond-walk-rn} and Lemma~\ref{lem:stay above} imply that the right hand side of \eqref{eq:compute the distribution using three events} is further equal to 
\begin{equation}\label{eq:further computation}
\begin{split}
&\quad\ \frac{U\Big(\mcl{L}(T)\Big)}
{U(0)}\BB{P}_{(0,0)}\Big[E,\ \mcl{Z}(T)-\mcl{Z}(T-1)=(1,-1)\Big]\cdot \frac{1}{U\Big(\mcl{L}(T)\Big)}\\
&=\BB{P}_{(0,0)}\Big[E,\ \mcl{Z}(T)-\mcl{Z}(T-1)=(1,-1)\Big].  
\end{split}
\end{equation}
Now, it follows from Definition~\ref{def-kmsw} that under the event $E\cap\big\{\wh{\mcl{Z}}(T)-\wh{\mcl{Z}}(T-1)=(1,-1)\big\}$, we have (1) the number of edges $\#\mcl{E}(\frk{d})$ of $\frk{d}$ equals $T$; (2) every non-external face $F\in\mcl{F}(\frk{d})$ corresponds to exactly one $(1-r_{F},\ell_{F}-1)$ step $\wh{\mcl{Z}}(j)-\wh{\mcl{Z}}(j-1)$ for some $1\leq j\leq T-1$; and (3) all the other steps of $\wh{\mcl{Z}}|_{[0,T]}$ are $(1,-1)$ steps, and the number of such steps is $\#\mcl{E}(\frk{d})-\#\mcl{F}(\frk{d})$ by (1) and (2). So
\begin{equation}\label{eq:final reduction}
\BB{P}_{(0,0)}\Big[E,\ \wh{\mcl{Z}}(T)-\wh{\mcl{Z}}(T-1)=(1,-1)\Big]=\nu(1,-1)^{\#\mcl E(\mathfrak d)-\#\mcl F(\mathfrak d)} \prod_{F\in\mcl F(\mathfrak d)}\nu(1-r_F,\ell_F-1).    
\end{equation}
Combining \eqref{eq:compute the distribution using three events}-\eqref{eq:final reduction} yields the conclusion.
\end{proof}

\section{Proofs of main results}\label{sec:proof}

In this section, we prove the main results of this work. We provide further setup for the proofs in Section~\ref{subsec:further setup}. Then, Theorem~\ref{thm-busemann} is proved in Section~\ref{subsec:busemann}, Theorem~\ref{thm-busemann-property} is proved in Section~\ref{subsec:busemann property}, and Proposition~\ref{prop-busem-vert} is proved in Section~\ref{subsec:busemann vertical}. The proof of Proposition~\ref{prop-future-map-law} in Section~\ref{subsec:further setup} is postponed until Section~\ref{subsec:quadrant proof}.\\

Recall Section~\ref{subsec:notation} for necessary notation. We also recall other notation and conventions that will be used frequently all over this section. 

Throughout this section, all the maps are coupled together and are encoded by the same random walk $\mcl{Z}=(\mcl{L},\mcl{R}):\BB{Z}\to\BB{Z}^{2}$ with i.i.d.~increments in $\mcl{I}$ of the distribution $\nu$ in \eqref{eq:nu-distrib} via the finite or infinite KMSW procedure in Definitions~\ref{def-kmsw} and~\ref{def:infinite KMSW}. 

For all $-\infty\leq a\leq b\leq \infty$, $M_{a,b}$ is the planar map with missing edges (Definitions~\ref{defn:planar-map-with-missing-edges} and~\ref{defn:bound-edges}) and an acyclic orientation that is built from $\mcl{Z}|_{[a,b]}$ by the KMSW procedure. (We simply assume that $M_{-\infty,-\infty}$ and $M_{\infty,\infty}$ are both empty maps.) In particular, the infinite $\Omega$-weighted bipolar-oriented planar map $M_{-\infty,\infty}$ is introduced in Section~\ref{sect:orient}, and $M_{0,\infty}$ is introduced in Definition~\ref{defn-future-map}. In addition, for all $n\in\BB{Z}$, $\lambda_{n}$ is the edge in $M_{-\infty,\infty}$ that corresponds to the step $\mcl{Z}(n)-\mcl{Z}(n-1)$ in the KMSW procedure, so that $\{\lambda_{n}\}_{a\leq n\leq b}$ gives an enumeration of all the edges in $M_{a,b}$ for all $-\infty\leq a\leq b\leq \infty$, $\lambda_{0}$ is the root edge of $M_{-\infty,\infty}$, and $\lambda_{n}$ is the root edge of $M_{n,\infty}$ for every $n\in\BB{Z}$. 

As introduced in and below Lemma~\ref{lemma:local-limit-res-2}, for every $n\in\BB{Z}$, the left boundary of $M_{n,\infty}$ is the leftmost directed path $\beta_{n}^{L}:\BB{Z}_{\geq 1}\to\mcl{E}(M_{-\infty,\infty})$ in $M_{-\infty,\infty}$ from $-\infty$ to $\lambda_{n}^{-}$ where $\beta_{n}^{L}(k),k\geq 1$ enumerate all the edges on $\beta_{n}^{L}$ in the reverse direction, and all the edges on $\beta_{n}^{L}$ are missing edges in $M_{n,\infty}$. The right boundary of $M_{n,\infty}$ is the union of $\{\lambda_{n}\}$ and the rightmost directed path $\beta_{n}^{R}:\BB{Z}_{\geq 1}\to\mcl{E}(M_{-\infty,\infty})$ in $M_{-\infty,\infty}$ from $\lambda_{n}^{+}$ to $\infty$ where $\beta_{n}^{R}(k),k\geq 1$ enumerate all the edges on $\beta_{n}^{R}$ following the orientation, and all the edges on $\{\lambda_{n}\}\cup\beta_{n}^{R}$ are non-missing edges in $M_{n,\infty}$. See Figure~\ref{fig-flow-line-def} left for an illustration.

In addition, as introduced above Theorem~\ref{thm-busemann}, $\{x_{k}\}_{k\in\BB{Z}}$ are the vertices on the boundary $\beta_{0}^{R}\cup\{\lambda_{0}\}\cup\beta_{0}^{L}$ of $M_{0,\infty}$ that have an outgoing edge in $M_{0,\infty}$, enumerated in directed order (i.e.~from west to east) so that $\lambda_{0}^{-}=x_{0}$ and $\lambda_{0}^{+}=x_{1}$. These vertices are the vertices with respect to which we define and study the Busemann function $\mcl{X}:\BB{Z}\to\BB{Z}$ in Theorems~\ref{thm-busemann} and~\ref{thm-busemann-property}.\\

\noindent{\textbf{Remark 4.0}} We remark that given the results in Sections~\ref{sect:KMSW} and~\ref{sec:quadrant map}, all the arguments in this section, except for the proof of the non-trivial support in Theorem~\ref{thm-busemann-property}\ref{item-busemann-sup}, do not rely on the assumptions \eqref{eq:ass-weights-1}-\eqref{eq:ass-weights-3} for the set of weights $\Omega$ in Definition~\ref{defn:doub-or-map-1}. The assumptions \eqref{eq:ass-weights-1}-\eqref{eq:ass-weights-3} are only used to deduce the results in Sections~\ref{sect:KMSW} and~\ref{sec:quadrant map}. (There are some places in this section where we emphasize that the assumptions \eqref{eq:ass-weights-1}-\eqref{eq:ass-weights-3} are also satisfied for the dual set of weights $\Omega^{*}$ of $\Omega$ introduced in \eqref{eq:dual weight}. That said, we stress this point only to ensure that the results in Sections~\ref{sect:KMSW} and~\ref{sec:quadrant map} hold verbatim for the infinite $\Omega^{*}$-weighted bipolar-oriented planar map $(\overline{M}_{0,\infty},\lambda_{0})$ introduced in Lemma~\ref{lem:symmetry of infinite map}, obtained by applying a reflection $\phi$ to $(M_{0,\infty},\lambda_{0})$.)

\subsection{Further setup}\label{subsec:further setup}
In this subsection, we provide further setup for the proofs of main results. 

First, for every $n\in\BB{Z}$, we introduce the ``first quadrant'' submap $(\wh{M}_{n,\infty},\lambda_{n})$ of $(M_{n,\infty},\lambda_{n})$ bounded by the leftmost and rightmost directed paths in $(M_{-\infty,\infty},\lambda_{n})$ from $\lambda_{n}^{-}$ to $\infty$. We then state (Proposition~\ref{prop-future-map-law}) two properties of $(\wh{M}_{n,\infty},\lambda_{n}),n\in\BB{Z}$. First, $(\wh{M}_{n,\infty},\lambda_{n})$ and its complement in $(M_{n,\infty},\lambda_{n})$ are independent. This property will be important in proving the independence property of the increments of the Busemann function $\mcl{X}$ along the boundary of $M_{0,\infty}$ (Theorem~\ref{thm-busemann-property}\ref{item-busemann-ind}). Second, for every $n\in\BB{Z}$, $(\wh{M}_{n,\infty},\lambda_{n})$ has the same law as the quadrant map $(\wh{M},\wh{\lambda}_{0})$ in Definition~\ref{def-uiqbot}. After this, the results in Section~\ref{subsec:setting and main statement} can then be used in the following subsections to prove the main results in this paper. The proof of Proposition~\ref{prop-future-map-law} is postponed until Section~\ref{subsec:quadrant proof}.

Second, we prove two lemmas. We show (Lemma~\ref{lem:other characterization}) that any vertex $x\in\mcl{V}(M_{n,\infty})$ lies in $(\wh{M}_{n,\infty},\lambda_{n})$ if and only if there is a directed path in $(M_{n,\infty},\lambda_{n})$ from $\lambda_{n}^{-}$ to $x$. Then, for every $k\in\BB{Z}$, we give (Lemma~\ref{lem:characterization of tauk}) a stopping time characterization of the first time $\tau_{k}\geq 0$ such that the initial vertex $\lambda_{\tau_{k}}^{-}$ is $x_{k}$. Combined with the strong Markov property of $\mcl{Z}$, this stopping time characterization for $\tau_{k},k\in\BB{Z}$ would be very useful in this section, especially in proving the independence and stationarity of the increments of the Busemann function $\mcl{X}$ in Theorem~\ref{thm-busemann-property}\ref{item-busemann-ind} and~\ref{item-busemann-stationary}.\\ 

\begin{figure}
\centering
\includegraphics[width=\linewidth]{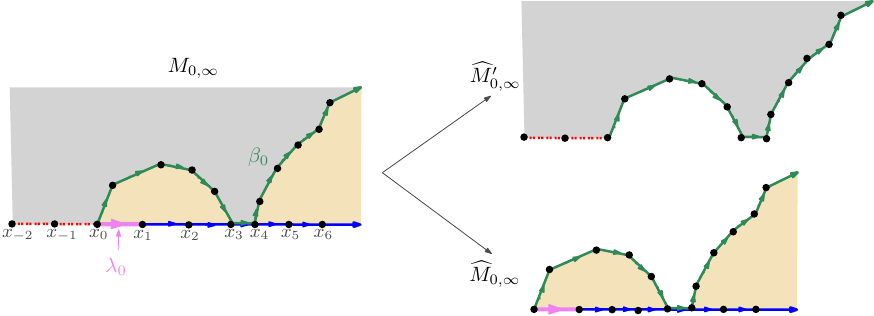}
\caption{Illustration of the definitions of the maps $\wh{M}_{n,\infty}$ and $\wh{M}_{n,\infty}'$ obtained from $M_{n,\infty}$ and $\beta_{n}$, in the case when $n=0$. Note that the vertices and edges on $\beta_{n}$ belong to both $\wh{M}_{n,\infty}$ and $\wh{M}_{n,\infty}'$.}
\label{fig-flow-line-def}
\end{figure}

We first give the following definitions. See Figure~\ref{fig-flow-line-def} for an illustration.

Fix an arbitrary $n\in\BB{Z}$. Denote by 
\begin{equation}\label{eq:left and right boundary of quadrant map n}
\beta_{n}:\BB{Z}_{\geq 1}\to\mcl{E}(M_{-\infty,\infty})  
\end{equation}
the leftmost directed path 
in $M_{-\infty,\infty}$ from $\lambda_{n}^{-}$ to $\infty$; see the green path in Figure~\ref{fig-flow-line-def} for an illustration. (We intentionally keep the same notation of $\beta_{n}$ as that of \cite[(5.1)]{bg-bipolar-directed}.)

The path $\beta_{n}$ is contained in $M_{n,\infty}$. In other words, $\beta_{n}$ is also the leftmost directed path in $M_{n,\infty}$ from $\lambda_{n}^{-}$ to $\infty$. Indeed, $\beta_{n}(1)$ stays on the left of $\beta_{n}^{L}\cup\{\lambda_{n}\}\cup\beta_{n}^{R}$ by definition. In addition, since the orientation on $M_{-\infty,\infty}$ is acyclic, $\beta_{n}$ will not intersect with $\beta_{n}^{L}$ except at $\lambda_{n}^{-}$. Furthermore, $\beta_{n}$ cannot cross $\beta_{n}^{R}$ from left to right by definition. As a result, $\beta_{n}$ always stays weakly to the left of $\beta_{n}^{L}\cup\{\lambda_{n}\}\cup\beta_{n}^{R}$, and thus lies in $M_{n,\infty}$ by Lemma~\ref{lemma:local-limit-res-2}. In particular, when $n=0$, $\beta_{0}$ is exactly the path $\beta_{0}^{V}$ introduced above Proposition~\ref{prop-busem-vert}; see the light green path in Figure~\ref{fig-geo-slice} for an illustration.\\

As we have said, $\beta_{n}^{L}$ and $\beta_{n}$ only intersect at $\lambda_{n}^{-}$. So the directed edges in $\beta_{n}^{L}\cup\beta_{n}$ form an infinite directed simple path on $\BB{C}$, and it makes sense to talk about the left part and the right part of this simple path on $\BB{C}$. Let $\wh{M}_{n,\infty}$ (resp.\ $\wh{M}'_{n,\infty}$) be the submap of $M_{n,\infty}$ whose vertex set and edge set are respectively the restrictions of $\mcl{V}(M_{n,\infty})$ and $\mcl{E}(M_{n,\infty})$ to the right (resp.\ left) of $\beta_{n}^{L}\cup\beta_{n}$, including the vertices and edges on $\beta_{n}$ (resp.\ $\beta_{n}^{L}\cup\beta_{n}$). (Note that the vertices and edges on $\beta_{n}$ are not included in the definition of $\wh{M}'_{n,\infty}$ in \cite[above Proposition 5.1]{bg-bipolar-directed}. Here they are included for technical reasons.) We also take $\lambda_{n}$ as the \textbf{root edge} in $\wh{M}_{n,\infty}$. See Figure~\ref{fig-flow-line-def} for an illustration. By definition, $\wh{M}_{n,\infty}$ has no missing edges, because all the missing edges in $M_{n,\infty}$ lie on $\beta_{n}^{L}$. That said, these missing edges remain missing edges in $\wh{M}'_{n,\infty}$. 

We call $\beta_{n}^{L}$ and $\beta_{n}$ respectively the \textbf{left and right boundary of $\wh{M}'_{n,\infty}$}. In particular, $\wh{M}'_{n,\infty}$ shares the same left boundary with $M_{n,\infty}$. We also call $\beta_{n}$ and $\{\lambda_{n}\}\cup \beta_{n}^{R}$ respectively the \textbf{left and right boundary of $\wh{M}_{n,\infty}$}. In particular, $\wh{M}_{n,\infty}$ shares the same right boundary with $M_{n,\infty}$. Note that the boundary $\beta_{n}^{L}\cup\beta_{n}$ of $\wh{M}'_{n,\infty}$ is a simple path, but the boundary $\beta_{n}\cup\{\lambda_{n}\}\cup\beta_{n}^{R}$ of $\wh{M}_{n,\infty}$ is not, because $\beta_{n}$ and $\beta_{n}^{R}$ are \emph{not} disjoint almost surely; see Figure~\ref{fig-flow-line-def} for an illustration.

In \cite[Section 5.1]{bg-bipolar-directed}, $\wh{M}_{n,\infty}$ is defined as the submap of $M_{n,\infty}$ induced by the vertices of $M_{n,\infty}$ that are reachable by a directed path in $M_{n,\infty}$ starting from $\lambda_n^{-}$. Lemma~\ref{lem:other characterization} below will show that this definition is equivalent to the definition above. Before this, we state the following proposition. 

\begin{proposition}\label{prop-future-map-law}
For each $n\in\BB Z$, the maps $(\wh{M}_{n,\infty},\lambda_{n})$ and 
$\wh{M}'_{n,\infty}$ are independent. Furthermore, for every $n\in\BB{Z}$, the map $(\wh{M}_{n,\infty},\lambda_{n})$ has the same law as the quadrant map $(\wh{M},\wh{\lambda}_{0})$ introduced in Definition~\ref{def-uiqbot}. 
\end{proposition}

Proposition~\ref{prop-future-map-law} is the generalization of \cite[Proposition 5.1]{bg-bipolar-directed}, and will be proved in Section~\ref{subsec:quadrant proof}.

We then give the first lemma in this subsection.
\begin{lemma}\label{lem:other characterization}
The following holds almost surely for all $n\in\BB{Z}$. Fix any $n\in\BB{Z}$. For any vertex $x$ in $\wh{M}_{n,\infty}$, there is a directed path in $\wh{M}_{n,\infty}$ from $\lambda_{n}^{-}$ to $x$. In addition, for any vertex $x$ in $\wh{M}'_{n,\infty}$ that does not lie on $\beta_{n}$, there is no directed path in $M_{-\infty,\infty}$ from $\lambda_{n}^{-}$ to $x$. 
\end{lemma}
\begin{proof}
Fix any $n\in\BB{Z}$. We first prove the first claim. Fix an arbitrary $x\in\mcl{V}(\wh{M}_{n,\infty})$. There is nothing to prove when $x=\lambda_{n}^{-}$. If $x\neq \lambda_{n}^{-}$, then since $\mcl{E}(M_{n,\infty})=\{\lambda_{j}\}_{j\geq n}$, there exists $m> n$ such that $\lambda_{m}^{-}=x$. By Lemma~\ref{lemma:local-limit-res-2}, the left boundary $\beta_{m}^{L}$ of $M_{m,\infty}$ is the leftmost directed path in $M_{-\infty,\infty}$ from $-\infty$ to $x$. Meanwhile, since $M_{n,\infty}$ is the union of $M_{n,m}$ and $M_{m,\infty}$ by Definition~\ref{def:infinite KMSW}, and $M_{n,m}$ is finite, the left boundaries $\beta_{m}^{L}$ and $\beta_{n}^{L}$ of $M_{m,\infty}$ and $M_{n,\infty}$ differ by only finitely many edges. As $x\in\mcl{V}(\wh{M}_{n,\infty})\setminus\lambda_{n}^{-}$, $x\notin\beta_{n}^{L}$, and we can consider the largest $k\geq 1$ such that $\beta_{m}^{L}(k)$ does not lie on $\beta_{n}^{L}$. By the uniqueness of leftmost directed path, $\beta_{m}^{L}\big([1,k]\big)=\beta_{m}^{L}\setminus\beta_{n}^{L}$. In addition, because $m\geq n$, $M_{m,\infty}$ is a submap of $M_{n,\infty}$, whose missing edges all lie on $\beta_{n}^{L}$, so all the edges in $\beta_{m}^{L}\big([1,k]\big)=\beta_{m}^{L}\setminus\beta_{n}^{L}$ are non-missing edges in $M_{n,\infty}$. Now, the choice of $k$ ensures that $\beta_{m}(k)^{-}\in\beta_{n}$. As a result, either $\beta_{m}^{L}(k)$ intersects with $\beta_{n}$, or $\beta_{m}^{L}(k)^{+}$ lies strictly on the left of $\beta_{n}^{L}\cup\beta_{n}$. In the latter case, $\beta_{m}^{L}\big([1,k-1]\big)$ has to intersect with $\beta_{n}$ since $\beta_{m}^{L}(1)^{+}=x$ lies on the right of $\beta_{n}^{L}\cup\beta_{n}$. In any case, $\beta_{m}^{L}\big([1,k]\big)$ intersects with $\beta_{n}$ at some point $y$. The part of $\beta_{m}^{L}\big([1,k])$ from $y$ to $x$ has to stay weakly to the right of $\beta_{n}$ by the definition of $\beta_{n}$, and concatenating this part after the part of $\beta_{n}$ from $\lambda_{n}^{-}$ to $y$ gives a directed path in $\wh{M}_{n,\infty}$ from $\lambda_{n}^{-}$ to $x$.

We then prove the second claim. Fix an arbitrary vertex $x$ in $\wh{M}'_{n,\infty}$ that does not lie on $\beta_{n}$. Assume the opposite that there is a directed path $\beta$ in $M_{-\infty,\infty}$ from $\lambda_{n}^{-}\in\beta_{n}$ to $x$. Consider the last intersection point $y$ of $\beta$ and $\beta_{n}$, which cannot be $x$ by assumption. Let $e$ be the next edge in $\beta$ after $y$ so that $e^{-}=x$ and $e^{+}\notin\beta_{n}$. If $e$ lies on the left of $\beta_{n}^{L}\cup\beta_{n}$, then it violates the leftmost property of $\beta_{n}$; while if $e$ lies on the right of $\beta_{n}^{L}\cup\beta_{n}$, then the part of $\beta$ from $e^{+}$ to $x$ has to intersect with $\beta_{n}$ again since $x$ lies on the left of $\beta_{n}^{L}\cup\beta_{n}$. In any case, we obtain a contradiction.
\end{proof}

We then move on to the other lemma in this subsection. Define
\begin{equation}\label{eq:def of tauk}
\tau_{k}:=\inf\big\{n\geq 0: \lambda_{n}^{-}=x_{k}\},\quad\text{for all }k\in\BB{Z}.   
\end{equation}
That $\tau_{k}$ exists for all $k\in\BB{Z}$ follows from the fact that all the $x_{k},k\in\BB{Z}$ have at least one outgoing edge in $M_{0,\infty}$. Clearly $\tau_{0}=0$. Recall from the beginning of Section~\ref{subsec:setting and main statement} the strict descending ladder process $(H,T)=\big((H_{k},T_{k})\big)_{k\geq 0}$ of the one-dimensional random walk $\mcl{L}|_{[0,\infty)}$. 

\begin{figure}
\centering
\includegraphics[width=\linewidth]{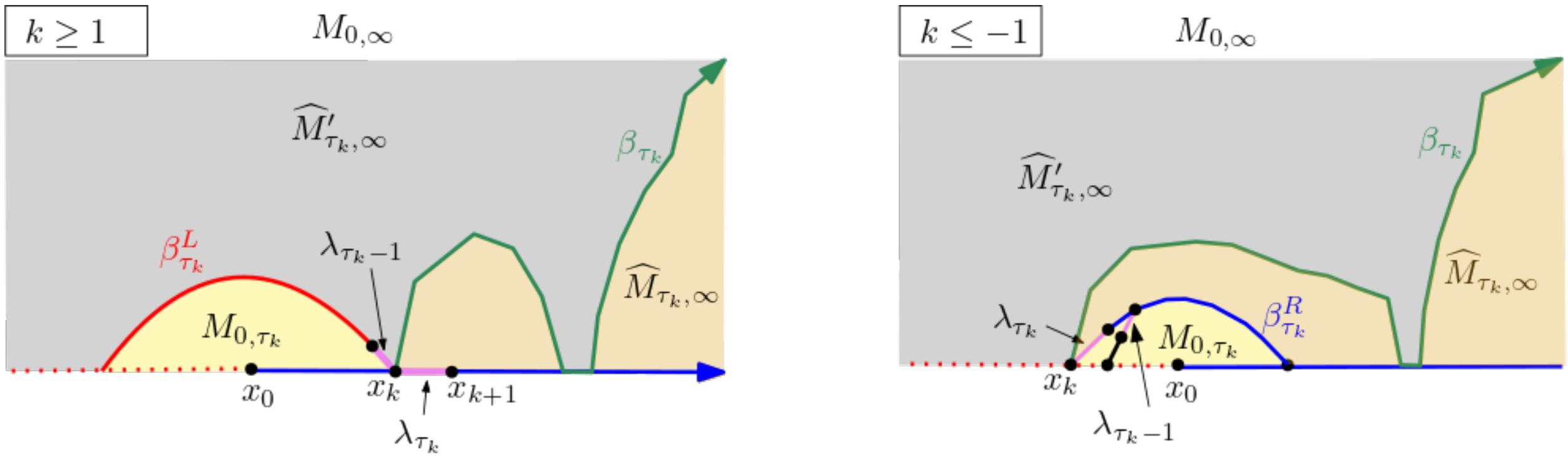}
\caption{Illustration for the stopping times $\tau_{k}$ in the case when $k\geq 1$ (left) and $k\leq -1$ (right).}
\label{fig-directed-contain}
\end{figure}
\begin{lemma}\label{lem:characterization of tauk}
Almost surely, we have
\begin{equation}\label{eq:characterization for tauk}
\tau_{-k}=T_{k}\quad\text{and}\quad \tau_{k}=\inf\big\{n\geq 0:\mcl{R}(n)=-k\big\},\quad\text{for all }k\geq 0.    
\end{equation}
In addition, for all $k\geq 0$, $\lambda_{\tau_{k}}=\beta_{0}^{R}(k)$.
\end{lemma}
See Figure~\ref{fig-directed-contain} for an illustration. Lemma~\ref{lem:characterization of tauk} says that the vertices $\{x_{-k}\}_{k\geq 0}$ are characterized by the strict descending ladder process of $\mcl{L}$, and that the vertices $\{x_{k}\}_{k\geq 0}$ are characterized by the strict descending ladder process of $\mcl{R}$. Note that as $\mcl{Z}$ only has increments in $\mcl{I}=\big\{(1,-1)\big\}\cup\big\{(-x,y)\big\}_{x,y\in\BB{Z}_{\geq 0}}$, the walk $\mcl{R}$ is downward-skip free, i.e.~has steps in $\BB{Z}_{\geq -1}$. 
\begin{proof}
The times $T_{k}$ (resp.\ $\inf\big\{n\geq 0:\mcl{R}(n)=-k\big\}$), $k\geq 0$ are almost surely all finite because $\mcl{L}|_{[0,\infty)}$ (resp.\ $\mcl{R}|_{[0,\infty)}$) has i.i.d.~steps of zero mean and finite variance by \eqref{eq:moment assumption}. In the following proof, we will use several times that for all $0\leq j\leq \infty$, $\{\lambda_{i}\}_{0\leq i\leq j}=\mcl{E}(M_{0,j})$.

We first prove $\tau_{-k}=T_{k}$ for all $k\geq 0$ by an induction on $k$. We actually prove a stronger result using induction: for all $k\geq 0$, $\tau_{-k}=T_{k}$, and is the first time when $x_{-k}\in\mcl{V}(M_{0,\tau_{-k}})$. This result clearly holds when $k=0$. Now suppose this result holds for some $k\geq 0$. Lemma~\ref{lemma:local-limit-res-2} implies that the left boundary $\beta_{0}^{L}$ of $M_{0,\infty}$ is the increasing limit of $\pll M_{0,j},j\geq 0$. So by the induction hypothesis, $x_{-k-1}$, which is a vertex on $\beta_{0}^{L}$ on the west of $x_{-k}$, is not a vertex in $M_{0,\tau_{-k}}$. In addition, for any $T_{k}<j<T_{k+1}$, it follows from Lemma~\ref{lem:four boundary}\ref{boundary:numbers} that $\#\pll M_{0,j}=\#\pll M_{0,\tau_{-k}}$, and $x_{-k-1}$ is not a vertex in $M_{0,j}$ either. That said, by using Lemma~\ref{lem:four boundary}\ref{boundary:numbers} again and the definition of $T_{k+1}$, we obtain that $\#\pll M_{0,T_{k+1}}>\#\pll M_{0,T_{k+1}-1}$. As a result, by checking the cases of Definition~\ref{def-kmsw}, we must fall into Case~\ref{step:(-x,y)}\ref{step (-x,y):not enough} when constructing $M_{0,T_{k+1}}$ from $M_{0,T_{k+1}-1}$, through which we add the vertex $x_{-k-1}$ into $M_{0,T_{k+1}}$ for the first time as the vertex $\lambda_{T_{k+1}}^{-}$. So the induction can be completed.

For every $k\geq 0$, write $\eta_{k}=\inf\big\{n\geq 0:\mcl{R}(n)=-k\big\}$. Set $\beta_{0}^{R}(0):=\lambda_{0}$. We then prove  $\tau_{k}=\eta_{k}$ and $\lambda_{\tau_{k}}=\beta_{0}^{R}(k)$ for all $k\geq 0$ by an induction on $k$. This result clearly holds when $k=0$. Now suppose this result holds for some $k\geq 0$. Lemma~\ref{lemma:local-limit-res-2} implies that the right boundary $\{\lambda_{0}\}\cup\beta_{0}^{R}$ of $M_{0,\infty}$ is the increasing limit of $\plr M_{0,j},j\geq 0$. So by the induction hypothesis, $x_{k+1}=\beta_{0}^{R}(k)^{+}=\lambda_{\eta_{k}}^{+}$, and $\plr M_{0,\eta_{k}}$ at least contains all the $k+1$ edges $\lambda_{0}$ and $\beta_{0}^{R}(j),1\leq j\leq k$. On the other hand, Lemma~\ref{lem:four boundary}\ref{boundary:numbers} implies $\#\plr M_{0,\eta_{k}}=k+1$, so $\plr M_{0,\eta_{k}}$ exactly consists of all the $k+1$ edges $\lambda_{0}$ and $\beta_{0}^{R}(j),1\leq j\leq k$. In addition, for any $\eta_{k}<j<\eta_{k+1}$ it follows from Lemma~\ref{lem:four boundary}\ref{boundary:numbers} that $\#\plr M
_{0,j}=\#\plr M_{0,\eta_{k}}=k+1$, and thus $\plr M_{0,j}=\plr M_{0,\eta_{k}}$ . So for all $\eta_{k}\leq j<\eta_{k+1}$, $x_{k+1}$ is the east ending point of both $\plr M_{0,j}$ and $\pur M_{0,j}$, and thus is a sink in $M_{0,j}$ by Lemma~\ref{lem:four boundary}\ref{boundary:souce or sink}. That said, by using Lemma~\ref{lem:four boundary}\ref{boundary:numbers} again and the definition of $\eta_{k+1}$, we obtain that $\#\plr M_{0,\eta_{k
+1}}=k+2>k+1=\#\plr M_{0,\eta_{k+1}-1}$. As a result, by checking the cases of Definition~\ref{def-kmsw}, we must fall into Case~\ref{step:(1,-1)}\ref{step (1,-1):empty} when constructing $M_{0,\eta_{k+1}}$ from $M_{0,\eta_{k+1}-1}$, through which we add the edge $\lambda_{\eta_{k+1}}\in\plr M_{0,\eta_{k+1}}\subseteq \{\lambda_{0}\}\cup\beta_{0}^{R}$ that points from $x_{k+1}$ to $x_{k+2}$, which is also the edge $\beta_{0}^{R}(k+1)$. So the induction can be completed.
\end{proof}

\subsection{Existence of the first Busemann function}\label{subsec:busemann}
In this subsection, we prove Theorem~\ref{thm-busemann}. Two main ingredients in the proof are Propositions~\ref{prop-cut-vertex-gen} and~\ref{prop-future-map-law}, which suggest that there are infinitely many vertices in $M_{0,\infty}$ that force all sufficiently long directed paths in $M_{0,\infty}$ to go through them.
\begin{proof}[Proof of Theorem~\ref{thm-busemann}]
The proof is verbatim as the proof of \cite[Theorem 1.4]{bg-bipolar-directed} in \cite[Section 5.2]{bg-bipolar-directed}, except for the following differences or generalizations recorded in the order that they appear in the proofs.
\begin{enumerate}[leftmargin=*,label=(\arabic*)]
\item\label{Lemma 5.2 adapation} In the statement of \cite[Lemma 5.2]{bg-bipolar-directed}, \cite[(5.2)]{bg-bipolar-directed} shall be replaced by \eqref{eq:def of tauk}, and \cite[UIQBOT (Definition 4.1)]{bg-bipolar-directed} shall be replaced by quadrant map (Definition~\ref{def-uiqbot}). In addition, the map $\wh{M}_{\tau_{k},\infty}$ remains the still, and here it is defined three paragraphs above Proposition~\ref{prop-future-map-law}.
\item\label{Lemma 5.2 proof adaptation} In the proof of \cite[Lemma 5.2]{bg-bipolar-directed}, \cite[(5.3)]{bg-bipolar-directed} shall be replaced by Lemma~\ref{lem:characterization of tauk}; \cite[Proposition 5.1]{bg-bipolar-directed} shall be replaced by Proposition~\ref{prop-future-map-law}; \cite[Lemma 3.10]{bg-bipolar-directed} shall be replaced by Lemma~\ref{lemma:local-limit-res-2}; and \cite[(5.2)]{bg-bipolar-directed} shall be replaced by \eqref{eq:def of tauk}.
\item In the proof of \cite[Lemma 5.3]{bg-bipolar-directed}, \cite[Proposition 4.3]{bg-bipolar-directed} shall be replaced by Proposition~\ref{prop-cut-vertex-gen}; \cite[(5.2)]{bg-bipolar-directed} shall be replaced by \eqref{eq:def of tauk}; and \cite[(5.1)]{bg-bipolar-directed} shall be replaced by \eqref{eq:left and right boundary of quadrant map n}.
\item In \cite[Proof of Theorem 1.4]{bg-bipolar-directed}, \cite[(1.2)]{bg-bipolar-directed} shall be replaced by \eqref{eqn-busemann-lim-2}.\qedhere
\end{enumerate}
\end{proof}

\subsection{Qualitative properties of the first Busemann function}\label{subsec:busemann property}
In this subsection, we prove Theorem~\ref{thm-busemann-property}. The main proofs follow those in \cite[Section 5.3]{bg-bipolar-directed}. The only generalization we make is that \cite[Section 5.3]{bg-bipolar-directed} only considers leftmost XDP geodesics (Definitions~\ref{def-geodesic} and~\ref{def-infinite-geo}), while we consider both the leftmost XDP geodesics and the rightmost XDP geodesics. Only the leftmost case is needed for the proof of Theorem~\ref{thm-busemann-property}, and the rightmost case is needed in the next subsection. That said, as we have already generalized Lemma~\ref{lem:leftmost directed geodesic in quadrant map} and Proposition~\ref{prop:left-right independence geodesic} to include the rightmost case, all the arguments in this section work in the same way for the rightmost case.\\

We now go through the arguments in \cite[Section 5.3]{bg-bipolar-directed} to prove Theorem~\ref{thm-busemann-property}\ref{item-busemann-ind}-\ref{item-busemann-pos}. Instead of giving a more concise summary, we record the lemmas for future reference in the next subsection. The extra property Theorem~\ref{thm-busemann-property}\ref{item-busemann-sup} that appears in our much more general setting will be proved at the end of this subsection. 

Fix $q=L$ ($L$ for ``left'') or $q=R$ ($R$ for ``right'') throughout this subsection. Because the arguments are robust, we use $q$ in the notation to refer to either leftmost convention or rightmost convention, and use $q$-most to refer to either leftmost or rightmost.

\begin{lemma}[{\cite[Lemma 5.4]{bg-bipolar-directed}}]\label{lem:coalescence of geodesics}
Almost surely, for each $k\in\BB{Z}$, there exists a unique $q$-most $\XDP$ geodesic $P_{x_{k}}^{q}$ in $M_{0,\infty}$ from $x_{k}$ to $\infty$. These $q$-most $\XDP$ geodesics coalesce, in the sense that for any $k,k'\in\BB{Z}$, there exist $\theta_{k},\theta'_{k}\in\BB{Z}_{\geq 0}$ such that $P_{x_{k}}^{q}(t+\theta_{k})=P_{x_{k'}}^{q}(t+\theta'_{k})$ for each $t\in\BB{Z}_{\geq 1}$.   
\end{lemma}

In the remainder of this subsection, without more emphasis, our $q$-most XDP geodesics $P_{x_{k}}^{q},k\in\BB{Z}$ in the above lemma are always used in place of \cite[Lemma 5.4, leftmost XDP geodesics $P_{x_{k}},k\in\BB{Z}$]{bg-bipolar-directed}. 
\begin{proof}
The proof is verbatim as that of \cite[Lemma 5.4]{bg-bipolar-directed} except for the following differences or generalizations recorded in the order that they appear in the proofs.
\begin{enumerate}[leftmargin=*,label=(\arabic*)]
\item \cite[(5.2)]{bg-bipolar-directed} shall be replaced by \eqref{eq:def of tauk}
\item \cite[UIQBOT]{bg-bipolar-directed} shall be replaced by the quadrant map in Definition~\ref{def-uiqbot}
\item Note that \cite[Lemmas 5.2 and 5.3]{bg-bipolar-directed} remain unchanged, except that the statement of \cite[Lemma 5.2]{bg-bipolar-directed} is adapted in the way of adaptation \ref{Lemma 5.2 adapation} in the proof of Theorem~\ref{thm-busemann}.
\item \cite[Lemma 4.6]{bg-bipolar-directed} shall be replaced by the $q$-most case in Lemma~\ref{lem:leftmost directed geodesic in quadrant map}. \qedhere
\end{enumerate}
\end{proof}

The following lemma is the main input in the proofs of the independent and stationary increments properties in Theorem~\ref{thm-busemann-property}\ref{item-busemann-ind} and~\ref{item-busemann-stationary}. It is a consequence of the $q$-most case in Proposition~\ref{prop:left-right independence geodesic}.

\begin{figure}
\centering
\includegraphics[width=\linewidth]{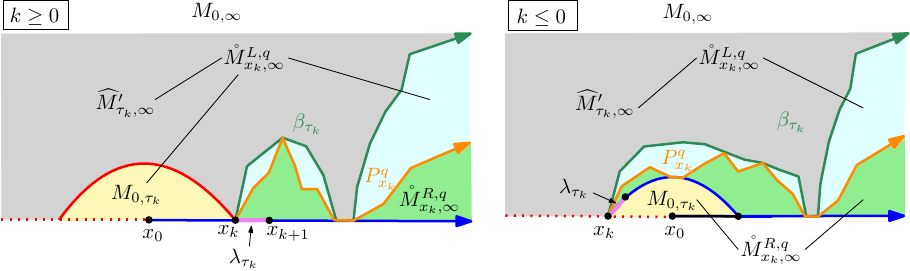}
\caption{Illustration for Lemma~\ref{lem:left right independence and stationarity}. In both figures, the yellow part denotes $M_{0,\tau_{k}}$; the gray part denotes $\wh{M}_{\tau_{k},\infty}'$; and the blue (resp.\ green) part denotes the part of $\wh{M}_{\tau_{k},\infty}$ that lies weakly on the left (resp.\ right) of $P_{x_{k}}^{q}$. \textbf{Left:} When $k\geq 0$, $\mathring{M}_{x_{k},\infty}^{L,q}$ consists of the union of the yellow, gray and blue parts, while $\mathring{M}_{x_{k},\infty}^{R,q}$ consists of the green part. \textbf{Right:} When $k\leq 0$, $\mathring{M}_{x_{k},\infty}^{L,q}$ consists of the union of the gray and blue parts, while $\mathring{M}_{x_{k},\infty}^{R,q}$ consists of the union of the yellow and green parts.}
\label{fig-geo-infty-ind}
\end{figure}

\begin{lemma}[{\cite[Lemma 5.5]{bg-bipolar-directed}}]\label{lem:left right independence and stationarity}
For $k\in\BB{Z}$, let $\mathring{M}_{x_{k},\infty}^{L,q}$ (resp.\ $\mathring{M}_{x_{k},\infty}^{R,q}$) be the submap of $M_{0,\infty}$ lying to the left (resp.\ right) of the $q$-most $\XDP$ geodesic $P_{x_{k}}^{q}$ of Lemma~\ref{lem:coalescence of geodesics} including the vertices and edges lying on $P_{x_{k}}^{q}$. Then $\mathring{M}_{x_{k},\infty}^{L,q}$ and $\mathring{M}_{x_{k},\infty}^{R,q}$ are independent. Furthermore, if 
$k\geq 0$, then $\mathring{M}_{x_{k},\infty}^{R,q}\overset{d}{=}\mathring{M}_{x_{0},\infty}^{R,q}$, and if $k\leq 0$, then $\mathring{M}_{x_{k},\infty}^{L,q}\overset{d}{=}\mathring{M}_{x_{0},\infty}^{L,q}$.
\end{lemma}

See Figure~\ref{fig-geo-infty-ind} for an illustration. In the remainder of this subsection, without more emphasis, our $\mathring{M}_{x_{k},\infty}^{L,q}$ and  $\mathring{M}_{x_{k},\infty}^{R,q}$, $k\in\BB{Z}$ in the above lemma are always used in place of \cite[Lemma 5.5, $\mathring{M}_{x_{k},\infty}^{L}$ and  $\mathring{M}_{x_{k},\infty}^{R}$, $k\in\BB{Z}$]{bg-bipolar-directed}. 
\begin{proof}
The proof is verbatim as that of \cite[Lemma 5.5]{bg-bipolar-directed} except for the following differences or generalizations. Besides the ones that are already mentioned in the proof of Lemma~\ref{lem:coalescence of geodesics}, we record the others in the order that they appear in the proofs.
\begin{enumerate}[leftmargin=*,label=(\arabic*)]
\item \cite[Definition 3.3]{bg-bipolar-directed} shall be replaced by Definition~\ref{def-kmsw}.
\item \cite[(5.3)]{bg-bipolar-directed} shall be replaced by Lemma~\ref{lem:characterization of tauk}.
\item The maps $\wh{M}_{\tau_{k},\infty}$ and $\wh{M}'_{\tau_{k},\infty}$ that are defined in \cite[just above Proposition 5.1]{bg-bipolar-directed} are now defined in Section~\ref{subsec:further setup}.
\item \cite[Proposition 5.1]{bg-bipolar-directed} shall be replaced by Proposition~\ref{prop-future-map-law}.
\item \cite[Proposition 4.7]{bg-bipolar-directed} shall be replaced by the $q$-most case in Proposition~\ref{prop:left-right independence geodesic}.\qedhere
\end{enumerate}  
\end{proof}

For $k\in\BB{Z}$, let $P_{x_{k}}^{q}$ be the $q$-most XDP geodesic in $M_{0,\infty}$ from $x_{k}$ to $\infty$, as in Lemma~\ref{lem:coalescence of geodesics}. We now use Lemma~\ref{lem:geodesic slice} to decompose $M_{0,\infty}$ into countably many independent ``geodesic slices''
lying between successive $q$-most XDP geodesics $P_{x_{k-1}}^{q}$ and $P_{x_{k}}^{q}$. For all $k\in\BB{Z}$, let $\theta_{k}^{-},\theta_{k}\in\BB{Z}_{\geq 0}$ be the smallest numbers such that
\begin{equation}\label{eq:def of thetak}
P_{x_{k-1}}^{q}(t+\theta_{k}^{-})=P_{x_{k}}^{q}(t+\theta_{k}),\quad\text{for all }t\in\BB{Z}_{\geq 1}.    
\end{equation}
Such numbers exist by Lemma~\ref{lem:coalescence of geodesics}. We then provide the following definition for future reference.

\begin{figure}
\centering
\includegraphics[width=0.7\linewidth]{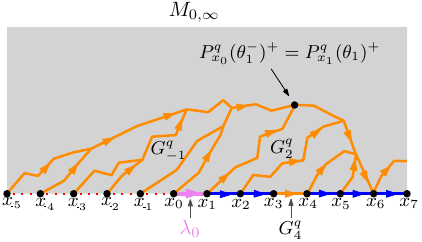}
\caption{Illustration for the $q$-most XDP geodesic slices $G_{k}^{q},k\in\BB{Z}$ defined in Definition~\ref{def:geodesic slice G} (regions between the orange paths). For $k\geq 1$, $G_{k}^{q}$ can consist of a single edge (which means that $\theta_{k}^{-}=1$ and $\theta_{k}=0$) as
shown for $G_{4}^{q}$, but for $k\leq 0$ this is not possible since $M_{0,\infty}$ does not include the boundary edges to the left of $x_{0}$.}
\label{fig-geo-slice-1}
\end{figure}
\begin{definition}\label{def:geodesic slice G}
For all $k\in\BB{Z}$, let $G_k^{q}$ be the (directed) submap of $M_{0,\infty}$ consisting of the vertices, edges, and faces of $M_{0,\infty}$ that lie between $P_{x_{k-1}}^{q}\big([1,\theta_{k}^{-}]\big)$ and $P_{x_k}^{q}\big([1,\theta_{k}]\big)$, including the vertices and edges that lie on these $\XDP$ geodesic segments. For any $k\in\BB{Z}$, we call $G_k^{q}$ a \textbf{$q$-most $\XDP$ geodesic slice}.     
\end{definition}
See Figure~\ref{fig-geo-slice-1} for an illustration. In the remainder of this subsection, without more emphasis, our $G_{k}^{q}$, $k\in\BB{Z}$ in the above Definition are always used in place of \cite[Lemma 5.6, $G_{k}$, $k\in\BB{Z}$]{bg-bipolar-directed}.
\begin{lemma}[{\cite[Lemma 5.6]{bg-bipolar-directed}}]\label{lem:geodesic slice}
The maps $G_{k}^{q},k\in\BB{Z}$ are independent. Furthermore, the maps $G_{k}^{q},k\geq 1$ all have the same law, and the maps $G_{k}^{q},k\leq 0$ all have the same law.    
\end{lemma}
\begin{proof}
The proof is verbatim as that of \cite[Lemma 5.6]{bg-bipolar-directed} except that \cite[Lemma 5.5]{bg-bipolar-directed} shall be replaced by Lemma~\ref{lem:left right independence and stationarity}.
\end{proof}

\begin{lemma}[{\cite[Lemma 5.7]{bg-bipolar-directed}}]\label{lem:thetak determines busemann}
Let $\theta_{k},\theta_{k}^{-},k\in\BB{Z}$ be as in \eqref{eq:def of thetak}. Then the Busemann function $\mcl{X}$ in Theorem~\ref{thm-busemann} satisfies
\begin{equation}\label{eq:busemann difference}
\mcl{X}(k)-\mcl{X}(k-1)=\theta_{k}-\theta_{k}^{-},\quad\text{for all }k\in\BB{Z}. \end{equation}
\end{lemma}
\begin{proof}
The proof is verbatim as that of \cite[Lemma 5.7]{bg-bipolar-directed}, except that the definition of the Busemann function $\mcl{X}$ in \cite[Theorem 1.4]{bg-bipolar-directed} shall be replaced by Definition~\ref{defn-busemann-geo}.
\end{proof}
\begin{proof}[Proof of Theorem~\ref{thm-busemann-property}\ref{item-busemann-ind}-\ref{item-busemann-pos}]
The proof is verbatim as that in \cite[after Lemma 5.7]{bg-bipolar-directed} except for the following differences or generalizations recorded in the order that they appear in the proofs.
\begin{enumerate}[leftmargin=*,label=(\arabic*)]
\item \cite[Lemma 5.7]{bg-bipolar-directed} shall be replaced by Lemma~\ref{lem:thetak determines busemann}.
\item The definition of the Busemann function $\mcl{X}$ in \cite[Theorem 1.4]{bg-bipolar-directed} shall be replaced by Definition~\ref{defn-busemann-geo}, while \cite[Theorem 1.4]{bg-bipolar-directed} itself shall be replaced by Theorem~\ref{thm-busemann}.
\item \cite[Lemma 5.6]{bg-bipolar-directed} shall be replaced by Lemma~\ref{lem:geodesic slice}. \qedhere
\end{enumerate}
\end{proof}
\begin{proof}[Proof of Theorem~\ref{thm-busemann-property}\ref{item-busemann-sup}]
We know from Proposition~\ref{prop-future-map-law} that $(\wh{M}_{0,\infty},\lambda_{0})$ has the same law as the quadrant map $(\wh{M},\wh{\lambda}_{0})$. Recall the definition of the first bead of the quadrant map above Lemma~\ref{lem:first bead distribution}, and let $D$ be the first bead of $(\wh{M}_{0,\infty},\lambda_{0})$. Then Lemma~\ref{lem:first bead distribution} implies that there is positive probability that $D$ only contains the single edge $\lambda_{0}$ pointing from $x_{0}$ to $x_{1}$. In this case, because Lemma~\ref{lem:other characterization} implies that all the directed paths in $M_{0,\infty}$ that start from $x_{0}=\lambda_{0}^{-}$ have to lie in $\wh{M}_{0,\infty}$, any directed path in $M_{0,\infty}$ starting from $x_{0}$ has to visit $x_{1}$ in its first step, and $\mcl{X}(1)=-1$.

By the non-triviality assumption~\eqref{eq:ass-weights-1} and the mean-zero assumption~\eqref{eq:ass-weights-2}, there exist $a_{1}>b_{1}\geq 1$ and $b_{2}>a_{2}\geq 1$ such that $\omega_{a_{1},b_{1}}$ and $\omega_{a_{2},b_{2}}$ are both strictly positive. Thanks to \eqref{eq:nu-distrib}, this further implies that $\nu(1-b_{1},a_{1}-1)$ and $\nu(1-b_{2},a_{2}-1)$ are both strictly positive. Now, for $i=1,2$, let $\frk{d}_{i}$ be the bipolar-oriented planar map consisting of a single face of left boundary length $a_{i}$ and right boundary length $b_{i}$. Fix any $i\in\{1,2\}$. Then Lemma~\ref{lem:first bead distribution} implies that there is positive probability that $D=\frk{d}_{i}$. In this case, again using Lemma~\ref{lem:other characterization} as in the last paragraph, all the directed paths in $M_{0,\infty}$ that start from $x_{0}=\lambda_{0}^{-}$ have to contain exactly one of the boundaries of $\frk{d}_{i}$; while all sufficiently long directed paths in $M_{0,\infty}$ that start from $x_{1}=\lambda_{0}^{+}$ must follow the right boundary of $\frk{d}_{i}$ in its first $(b_{i}-1)$ steps. Therefore, in the LDP case, under the positive probability event $\{D=\frk{d}_{1}\}$, we have $\mcl{X}(1)=b_{1}-1-a_{1}<-1$; while in the SDP case, under the positive probability event $\{D=\frk{d}_{2}\}$, we have $\mcl{X}(1)=b_{2}-1-a_{2}>-1$. The conclusion thus follows.
\end{proof}

\subsection{Busemann function on another natural interface}\label{subsec:busemann vertical}
In this subsection, we prove Proposition~\ref{prop-busem-vert}. The main idea is to use the reflection symmetry of $(M_{-\infty,\infty},\lambda_{0})$ in Lemma~\ref{lem:symmetry of infinite map} to exchange the roles of leftmost outgoing paths and rightmost outgoing paths.\\

Recall from \eqref{eq:dual weight} the dual set of weights $\Omega^{*}$ of $\Omega$, which also satisfies the assumptions \eqref{eq:ass-weights-1}-\eqref{eq:ass-weights-3}. Also recall from Lemma~\ref{lem:symmetry of infinite map} and below the reflection $\phi$ on $\BB{C}$ as well as the infinite $\Omega^{*}$-weighted bipolar-oriented planar map $(\overline{M}_{-\infty,\infty},\overline{\lambda}_{0})=\big(\phi(M_{-\infty,\infty}),\phi(\lambda_{0})\big)$. In general, our strategy is to first apply the results in the last subsection to $(\overline{M}_{-\infty,\infty},\overline{\lambda}_{0})$, then use the reflection symmetry in Lemma~\ref{lem:symmetry of infinite map} to obtain results in $(M_{-\infty,\infty},\lambda_{0})$, and finally deduce Proposition~\ref{prop-busem-vert} from these results.  

Before going to the main arguments, we first introduce some notation. All the results in the last subsection are obtained for an arbitrary leftmost or rightmost convention $q\in\{L,R\}$. We fix the same $q$ throughout this subsection, and still add $q$ in the notation to reveal the $q$-most convention. The exact choice of $q$ does not affect any part of the argument. 

Recall the beginning of this section and Section~\ref{subsec:further setup} for objects on $(M_{-\infty,\infty},\lambda_{0})$. We can introduce the same counterpart objects on $(\overline{M}_{-\infty,\infty},\overline{\lambda}_{0})$, adding a bar for notation. In particular, in $(\overline{M}_{-\infty,\infty},\lambda_{0})$, we 
\begin{enumerate}[leftmargin=*,label=(\arabic*)]
\item use $\{\overline{x}_{k}\}_{k\in\BB{Z}}$ to denote the counterpart vertices of $\{x_{k}\}_{k\in\BB{Z}}$;
\item use $\overline{\beta}_{k},\overline{\beta}_{k}^{R}$, $k\in\BB{Z}$ to denote the counterpart infinite directed paths of $\beta_{k},\beta_{k}^{R}$, $k\in\BB{Z}$;
\item use $(\overline{\wh{M}}_{k,\infty},\overline{\lambda}_{k})$, $k\in\BB{Z}$ to denote the counterpart maps of $(\wh{M}_{k,\infty},\lambda_{k})$; and 
\item use $\overline{\tau}_{k},k\in\BB{Z}$ to denote the counterpart stopping times of $\tau_{k},k\in\BB{Z}$.\\
\end{enumerate}

Recall the leftmost directed paths $\beta_{-1}^{V}$ and $\beta_{0}^{V}$ above Proposition~\ref{prop-busem-vert}. Then we have $\beta_{-1}^{V}=\beta_{\tau_{-1}}$ and $\beta_{0}^{V}=\beta_{0}$. Consider the leftmost directed path $\beta_{1}^{V}:=\beta_{\tau_{1}}$ in $M_{-\infty,\infty}$ from $x_{1}$ to $\infty$, and let $\overline{\beta}_{1}^{V}$ be the counterpart leftmost directed path of $\beta_{1}^{V}$ in $\overline{M}_{-\infty,\infty}$ from $\overline{x}_{1}$ to $\infty$. Since $\phi(\lambda_{0})=\overline{\lambda}_{0}$, we have $\phi(x_{1})=\overline{x}_{1}$, and thus $\phi(\beta_{1}^{V})=\overline{\beta}_{0}^{R}$, $\phi(\beta_{0}^{R})=\overline{\beta}_{1}^{V}$, and $\phi(\wh{M}_{\tau_{1},\infty})=\overline{\wh{M}}_{\overline{\tau}_{1},\infty}$ (both viewed as unrooted maps). See also Figure~\ref{fig-four-lines} for an illustration.

Recall above Proposition~\ref{prop-busem-vert} that the vertices along $\beta_{0}^{V}$ are labeled in directed order (i.e.~from south to north) by $\{y_{k}\}_{k\in\BB{Z}_{\geq 0}}$ so that $y_{0}=x_{0}$. We will use the following general argument several times.

\begin{argument}\label{general argument}
Thanks to Lemma~\ref{lem:other characterization}, for every $k\geq 0$, all the directed paths in $M_{0,\infty}$ starting from $x_{k}$ are contained in $\wh{M}_{0,\infty}$. As a result, when we restrict to $k\geq 0$, Theorems~\ref{thm-busemann} and~\ref{thm-busemann-property} and all the results in the last subsection can be stated as properties of $\wh{M}_{0,\infty}$. It then follows from Lemma~\ref{lem:characterization of tauk} and the strong Markov property of $\mcl{Z}$ that these properties also hold for $\wh{M}_{\tau_{1},\infty}$. Since the dual set of weights $\Omega^{*}$ satisfies the same assumptions \eqref{eq:ass-weights-1}-\eqref{eq:ass-weights-3} as $\Omega$, these properties further hold for $\overline{\wh{M}}_{\overline{\tau}_{1},\infty}$. Because $\phi(\wh{M}_{\tau_{1},\infty})=\overline{\wh{M}}_{\overline{\tau}_{1},\infty}$, applying the reflection symmetry in Lemma~\ref{lem:symmetry of infinite map} then gives reflected counterparts of these properties for $\wh{M}_{\tau_{1},\infty}$. Using Lemma~\ref{lem:characterization of tauk} and the strong Markov property of $\mcl{Z}$ again, the same reflected properties hold for $\wh{M}_{0,\infty}$. At this point, the reflected properties are now stated in terms of $y_{k},k\geq 0$, but in the setting of $\wh{M}_{0,\infty}$. To translate them back to the setting of $M_{0,\infty}$, we use Lemma~\ref{lem:other characterization} again, and obtain that for every $k\geq 0$, all the directed paths in $M_{0,\infty}$ starting from $y_{k}$ are contained in $\wh{M}_{0,\infty}$. 

Note that when $q\in\{L,R\}$ is fixed, properties under the $q$-most convention change into $\overline{q}$-most convention after reflection where $\{\overline{q}\}=\{L,R\}\setminus\{q\}$. That said, as $q$ is arbitrary in $\{L,R\}$, so is $\overline{q}$. In light of this, all the results in this subsection hold and are still stated under the $q$-most convention.
\end{argument}

Combining Lemma~\ref{lem:coalescence of geodesics} with Argument~\ref{general argument} yields the following result.

\begin{figure}
\centering
\includegraphics[width=0.7\linewidth]{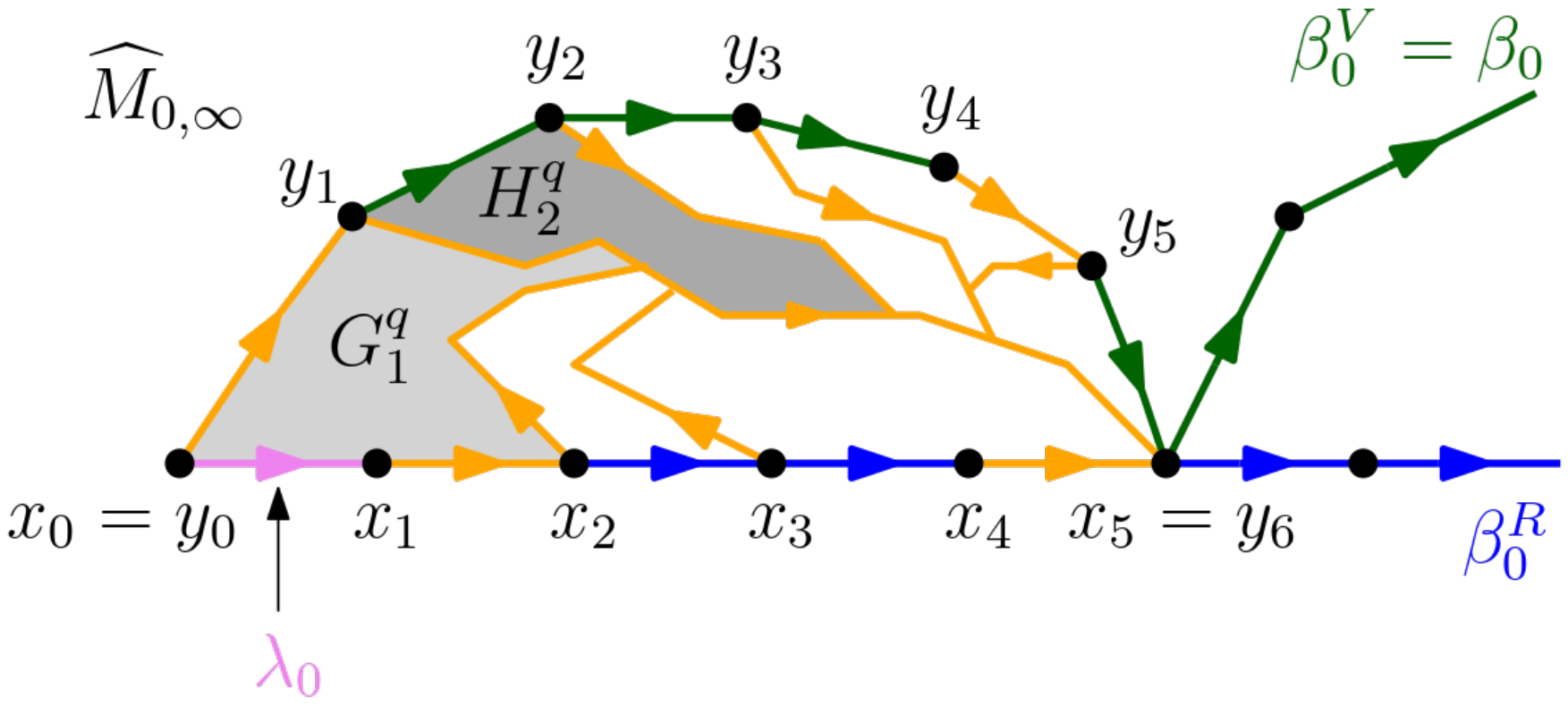}
\caption{Illustration for Definition~\ref{def:geodesic slice H}. The $q$-most XDP geodesics in $M_{0,\infty}$ from $x_{k},k\in\BB{Z}$ and $y_{k},k\in\BB{Z}_{\geq 0}$ to $\infty$ are colored orange. In this example, $G_{2}^{q}$ is the single edge on $\beta_{0}^{R}$ from $x_{1}$ to $x_{2}$, and $H_{1}^{q}$ is the single edge on $\beta_{0}^{V}=\beta_{0}$ from $x_{0}=y_{0}$ to $y_{1}$.}
\label{fig-geo-slice-all}
\end{figure}

\begin{lemma}\label{lem:coalescence of geodesics reflected}
Almost surely, for each $k\in\BB{Z}_{\geq 0}$, there exists a unique $q$-most $\XDP$ geodesic $P_{y_{k}}^{q}$ in $M_{0,\infty}$ from $y_{k}$ to $\infty$. These $q$-most $\XDP$ geodesics coalesce, in the sense that for any $k,k'\in\BB{Z}_{\geq 0}$, there exist $\overline{\theta}_{k},\overline{\theta}'_{k}\in\BB{Z}_{\geq 0}$ such that $P_{y_{k}}^{q}(t+\overline{\theta}_{k})=P_{y_{k'}}^{q}(t+\overline{\theta}'_{k})$ for each $t\in\BB{Z}_{\geq 1}$.   
\end{lemma}

See Figure~\ref{fig-geo-slice-all} for an illustration.
\begin{proof}[Proof of Proposition~\ref{prop-busem-vert}]
Combining Theorem~\ref{thm-busemann} with Argument~\ref{general argument} gives the existence of the Busemann function $\mcl{Y}$. Combining Theorem~\ref{thm-busemann-property} with Argument~\ref{general argument} further shows that $\mcl{Y}$ satisfies Properties \ref{Y:independent}-\ref{Y:support}. 

We then prove Property~\ref{Y:independent of X}. For all $k\geq 1$, let $P_{x_{k}}^{q}$ (resp.\ $P_{y_{k}}^{q}$) be the $q$-most XDP geodesic in $M_{0,\infty}$ from $x_{k}$ (resp.\ $y_{k}$) to $\infty$, as defined in Lemma~\ref{lem:coalescence of geodesics} (resp.\ Lemma~\ref{lem:coalescence of geodesics reflected}). These paths all lie in $\wh{M}_{0,\infty}$ by Lemma~\ref{lem:other characterization}. Now, since $x_{0}=y_{0}$, $P_{x_{0}}^{q}=P_{y_{0}}^{q}$. In addition, it follows from the uniqueness of infinite $q$-most XDP geodesics that all the paths $P_{x_{k}}^{q},k\geq 0$ (resp.\  $P_{y_{k}}^{q},k\geq 0$) all lie weakly to the right (resp.\ left) of $P_{x_{0}}^{q}=P_{y_{0}}^{q}$ in $\wh{M}_{0,\infty}$. See Figure~\ref{fig-geo-slice-all} for an illustration. Furthermore, Lemma~\ref{lem:thetak determines busemann} implies that $\mcl{X}|_{[0,\infty)}$ is determined by $P_{x_{k}}^{q},k\geq 0$, and combining Lemma~\ref{lem:thetak determines busemann} with Argument~\ref{general argument} implies that $\mcl{Y}$ is determined by $P_{y_{k}}^{q},k\geq 0$. Property~\ref{Y:independent of X} then follows from the $q$-most case of Proposition~\ref{prop:left-right independence geodesic}.

We finally prove the last statement. Thanks to Lemma~\ref{lem:other characterization}, for every $k\geq 0$, all the directed paths in $M_{0,\infty}$ starting from $y_{k}$ are contained in $\wh{M}_{0,\infty}$. As a result, the existence of the Busemann function $\mcl{Y}$ and Properties~\ref{Y:independent}-\ref{Y:support} can all be stated as properties of $\wh{M}_{0,\infty}$. Therefore, it follows from Lemma~\ref{lem:characterization of tauk} and the strong Markov property of $\mcl{Z}$ that these properties also hold for $\wh{M}_{\tau_{-1},\infty}$. At this point, these properties are now stated in terms of $z_{k},k\geq 0$, but in the setting of $\wh{M}_{\tau_{-1},\infty}$. To translate them back to the setting of $M_{0,\infty}$, we use the adapted version of \cite[Lemma 5.2]{bg-bipolar-directed} in adaptation~\ref{Lemma 5.2 adapation} in the proof of Theorem~\ref{thm-busemann}, and obtain that for every $k\geq 0$, all the directed paths in $M_{0,\infty}$ starting from $z_{k}$ are contained in $\wh{M}_{\tau_{-1},\infty}$.
\end{proof}

The last lemma will be useful in another work \cite{BBGW26} that includes the all the authors of this paper. The remainder of this subsection can be skipped on a first reading. 

To state the lemma, we introduce the counterpart of \eqref{eq:def of thetak} and Definition~\ref{def:geodesic slice G} for $\beta_{0}$ and $y_{k},k\geq 0$. For all $k\in\BB{Z}_{\geq 1}$, let $\overline{\theta}_{k}^{-},\overline{\theta}_{k}\in\BB{Z}_{\geq 0}$ be the smallest numbers such that 
\begin{equation}\label{eq:def of thetak again}
P_{y_{k-1}}^{q}(t+\overline{\theta}_{k}^{-})=P_{y_{k}}^{q}(t+\overline{\theta}_{k}),\quad\text{for all }t\in\BB{Z}_{\geq 1}.    
\end{equation}
Such numbers exist by Lemma~\ref{lem:coalescence of geodesics reflected}.

\begin{definition}\label{def:geodesic slice H}
For all $k\in\BB{Z}_{\geq 1}$, let $H_k^{q}$ be the (directed) submap of $M_{0,\infty}$ consisting of the vertices, edges, and faces of $M_{0,\infty}$ that lie between $P_{y_{k-1}}^{q}\big([1,\theta_{k}^{-}]\big)$ and $P_{y_k}^{q}\big([1,\theta_{k}]\big)$, including the vertices and edges that lie on these $\XDP$ geodesic segments. For any $k\in\BB{Z}_{\geq 1}$, we call $H_k^{q}$ a \textbf{$q$-most $\XDP$ geodesic slice}.     
\end{definition}
See Figure~\ref{fig-geo-slice-all} for an illustration.
\begin{lemma}\label{lem:geodesic slice G and H}
The maps $G_{k}^{q},k\geq 1$ in Definition~\ref{def:geodesic slice G} are i.i.d. The maps $H_{k}^{q},k\geq 1$ in Definition~\ref{def:geodesic slice H} are i.i.d. Furthermore, $G_{k}^{q},k\geq 1$ and $H_{k}^{q},k\geq 1$ are independent. 
\end{lemma}
\begin{proof}
The first claim follows from Lemma~\ref{lem:geodesic slice}. The second claim follows from combining Lemma~\ref{lem:geodesic slice} with Argument~\ref{general argument}. Finally, as implied by the proof of Property~\ref{Y:independent of X} in the proof of Proposition~\ref{prop-busem-vert}, $G_{k}^{q},k\geq 1$ (resp.\ $H_{k}^{q},k\geq 1$) are all submaps of $\wh{M}_{0,\infty}$ that lie weakly to the right (resp.\ left) of $P_{x_{0}}^{q}=P_{y_{0}}^{q}$. The final claim then follows from the $q$-most case of Proposition~\ref{prop:left-right independence geodesic}.
\end{proof}

\subsection{Proof of Proposition~\ref{prop-future-map-law}: An independence property and the identification of the quadrant map}\label{subsec:quadrant proof}
In this subsection, we prove Proposition~\ref{prop-future-map-law}. The proof adapts some arguments of \cite[Proposition 5.1]{bg-bipolar-directed} in \cite[Section 5.5]{bg-bipolar-directed} to fit our much more general setting. Recall the beginning of this section and Section~\ref{subsec:further setup} for necessary terminology and notation.\\ 

We first prove the independence statement in Proposition~\ref{prop-future-map-law}. Similar to the last subsection, we use the reflection symmetry in Lemma~\ref{lem:symmetry of infinite map}. Recall from \eqref{eq:dual weight} the dual set of weights $\Omega^{*}$ of $\Omega$. Also recall from Lemma~\ref{lem:symmetry of infinite map} and below the reflection $\phi$ on $\BB{C}$ as well as the infinite $\Omega^{*}$-weighted bipolar-oriented planar map $(\overline{M}_{-\infty,\infty},\overline{\lambda}_{0})=\big(\phi(M_{-\infty,\infty}),\phi(\lambda_{0})\big)$.

\begin{figure}
\centering
\includegraphics[width=0.6\linewidth]{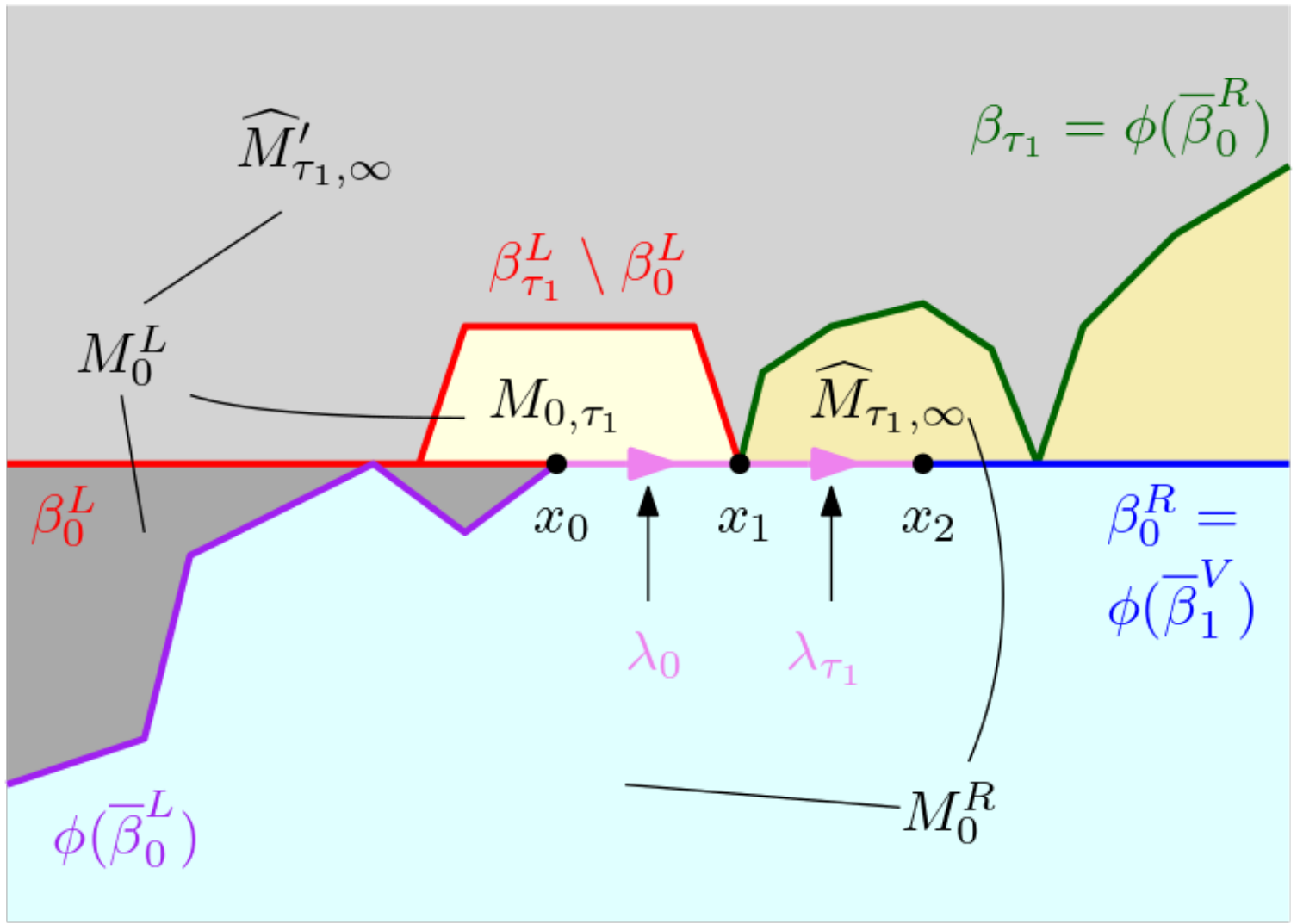}
\caption{Illustration for the proof of the first statement in Proposition~\ref{prop-future-map-law}. The four infinite paths $\beta_{0}^{L},\beta_{\tau_{1}},\beta_{0}^{R},\phi(\overline{\beta}_{0}^{L})$ are infinite analogs of the four paths in Figure~\ref{fig-bipolar} left. In addition, the map $M_{0}^{L}$ consists of three parts: the light gray part $\wh{M}_{\tau_{1},\infty}'$; the light yellow part $M_{0,\tau_{1}}$; and the dark gray part between $\beta_{0}^{L}$ and $\phi(\overline{\beta}_{0}^{L})$. The map $M_{0}^{R}$ consists of two parts: the dark yellow part $\wh{M}_{\tau_{1},\infty}$ and the light blue part between $\phi(\overline{\beta}_{0}^{L})$ and $\lambda_{0}\cup\beta_{0}^{R}$.}
\label{fig-four-lines}
\end{figure}
\begin{proof}[Proof of the first statement in Proposition~\ref{prop-future-map-law}]
We only need to prove the case $n=0$ by the stationarity of $\mcl{Z}$. Now, $(M_{0,\infty},\lambda_{0})$ and $(M_{-\infty,0},\lambda_{0})$ are respectively associated with $\big(\mcl{Z}(\cdot)-\mcl{Z}(0)\big)|_{[0,\infty)}$ and $\big(\mcl{Z}(\cdot)-\mcl{Z}(0)\big)|_{(-\infty,0]}$ by the infinite KMSW procedure in Definition~\ref{def:infinite KMSW}, so they are independent by the Markov property of $\mcl{Z}$. Because $\Omega^{*}$ satisfies the same assumptions \eqref{eq:ass-weights-1}-\eqref{eq:ass-weights-3} as $\Omega$, this result also holds for $(\overline{M}_{-\infty,\infty},\overline{\lambda}_{0})$. 

By Lemma~\ref{lemma:local-limit-res-2}, this result has the following interpretation under $(\overline{M}_{-\infty,\infty},\overline{\lambda}_{0})$. Let $\overline{\beta}_{0}^{L}$ be the leftmost directed path in $\overline{M}_{-\infty,\infty}$ from $-\infty$ to $\overline{\lambda}_{0}^{-}$, and let $\overline{\beta}_{0}^{R}$ be the rightmost directed path in $\overline{M}_{-\infty,\infty}$ from $\overline{\lambda}_{0}^{+}$ to $\infty$. Take $\overline{M}_{0,\infty}$ (resp.\ $\overline{M}_{-\infty,0}$) as the submap of $(\overline{M}_{-\infty,\infty},\lambda_0)$ consisting of the vertices, edges, and faces of $\overline{M}_{-\infty,\infty}$ that lie weakly to the left (resp.\ right) of $\overline{\beta}_{0}^{L}\cup\{\lambda_{0}\}\cup\overline{\beta}_{0}^{R}$, where vertices on $\overline{\beta}_{0}^{L}\cup\{\lambda_{0}\}\cup\overline{\beta}_{0}^{R}$ are still vertices in $\overline{M}_{0,\infty}$ (resp.\ $\overline{M}_{-\infty,0}$), edges on $\{\lambda_{0}\}\cup\overline{\beta}_{0}^{R}$ (resp.\ $\{\lambda_{0}\}\cup\overline{\beta}_{0}^{L}$) are edges in $\overline{M}_{0,\infty}$ (resp.\ $\overline{M}_{-\infty,0}$), and edges on $\overline{\beta}_{0}^{L}$ (resp.\ $\overline{\beta}_{0}^{R}$) are missing edges in $\overline{M}_{0,\infty}$ (resp.\ $\overline{M}_{-\infty,0}$). Then $(\overline{M}_{-\infty,0},\overline{\lambda}_{0})$ and $(\overline{M}_{0,\infty},\overline{\lambda}_{0})$ are independent.

We then apply the reflection and translate the above result back into $(M_{-\infty,\infty},\lambda_{0})$. Recall the definition of $\tau_{1}$ in \eqref{eq:def of tauk}. Under the reflection, $\phi(\overline{\lambda}_{0})$ is $\lambda_{0}$, $\phi(\overline{\beta}_{0}^{L})$ is the rightmost directed path in $M_{-\infty,\infty}$ from $-\infty$ to $x_{0}$, and $\phi(\overline{\beta}_{0}^{R})$ is the leftmost directed path $\beta_{\tau_{1}}$ in $M_{-\infty,\infty}$ from $x_{1}$ to $\infty$. See Figure~\ref{fig-four-lines} for an illustration. The above result then implies that the two maps $(M_{0}^{L},\lambda_{0})$ and $(M_{0}^{R},\lambda_{0})$ that lie respectively weakly to the left and right of $\phi(\overline{\beta}_{0}^{L})\cup\{\lambda_{0}\}\cup\phi(\overline{\beta}_{0}^{R})$, with edges and missing edges distributed appropriately, are independent. 

We claim that $\wh{M}'_{\tau_{1},\infty}$ is measurable with respect to $(M_{0}^{L},\lambda_{0})$, and $\big(\wh{M}_{\tau_{1},\infty},\lambda_{\tau_{1}}\big)$ is measurable with respect to $(M_{0}^{R},\lambda_{0})$, so that the above paragraph implies that $\wh{M}'_{\tau_{1},\infty}$ and $\big(\wh{M}_{\tau_{1},\infty},\lambda_{\tau_{1}}\big)$ are independent. For the argument below, see Figure~\ref{fig-four-lines} for an illustration. 

First, the left boundary of $\wh{M}'_{\tau_{1},\infty}$ is $\beta_{\tau_{1}}^{L}$, the leftmost directed path in $M_{-\infty,\infty}$ from $-\infty$ to $\lambda_{\tau_{1}}^{-}=\lambda_{0}^{+}=x_{1}$. By a similar argument as the one below \eqref{eq:left and right boundary of quadrant map n}, $\beta_{\tau_{1}}^{L}$ does not cross $\phi(\overline{\beta}_{0}^{L})\cup\{\lambda_{0}\}$ or touch $\phi(\overline{\beta}_{0}^{R})=\beta_{\tau_{1}}$ in the interior, and lies weakly to the left of the infinite directed simple path $\phi(\overline{\beta}_{0}^{L})\cup\{\lambda_{0}\}\cup\phi(\overline{\beta}_{0}^{R})$. So $\beta_{\tau_{1}}^{L}$ is measurable with respect to $M_{0}^{L}$. In addition, the right boundary of $\wh{M}'_{\tau_{1},\infty}$ is $\phi(\overline{\beta}_{0}^{R})=\beta_{\tau_{1}}$, which consists of all the missing edges in $M_{0}^{L}$. As a result, with edges and missing edges distributed appropriately, $\wh{M}'_{\tau_{1},\infty}$ is the submap of $M_{0}^{L}\cup\beta_{\tau_{1}}$ that lies weakly to the left of $\beta_{\tau_{1}}^{L}\cup\beta_{\tau_{1}}$, and is measurable with respect to $M_{0}^{L}$.

Meanwhile, note that $\lambda_{\tau_{1}}=\beta_{0}^{R}(1)$ by Lemma~\ref{lem:characterization of tauk}. The left boundary of $\wh{M}_{\tau_{1},\infty}$ is $\phi(\overline{\beta}_{0}^{R})=\beta_{\tau_{1}}$, which consists of all the non-missing edges but $\lambda_{0}$ on the boundary of $M_{0}^{R}$. In addition, the right boundary of $\wh{M}_{\tau_{1},\infty}$ is the same as the right boundary of $M_{\tau_{1},\infty}$, which is the union of $\{\lambda_{\tau_{1}}\}=\{\beta_{0}^{R}(1)\}$ and the rightmost directed path in $M_{-\infty,\infty}$ from $\beta_{0}^{R}(1)^{+}$ to $\infty$. This means that the right boundary of $\wh{M}_{\tau_{1},\infty}$ is exactly $\beta_{0}^{R}$. By a similar argument as the one below \eqref{eq:left and right boundary of quadrant map n}, $\beta_{0}^{R}$ does not cross $\beta_{\tau_{1}}$ or touch $\{\lambda_{0}\}\cup\phi(\overline{\beta}_{0}^{L})$ in the interior, and lies weakly to the right of $\phi(\overline{\beta}_{0}^{L})\cup\{\lambda_{0}\}\cup\phi(\overline{\beta}_{0}^{R})$. So $\beta_{0}^{R}$ is measurable with respect to $M_{0}^{R}$. As a result, with no missing edges, $\wh{M}_{\tau_{1},\infty}$ is the submap of $M_{0}^{R}\setminus\{\lambda_{0}\}$ that lies weakly to the left of the infinite directed simple path $\phi(\overline{\beta}_{0}^{L})\cup\{\lambda_{0}\}\cup\beta_{0}^{R}$, and is measurable with respect to $M_{0}^{R}$. 

Finally, the above three paragraphs prove that $\wh{M}'_{\tau_{1},\infty}$ and $\big(\wh{M}_{\tau_{1},\infty},\lambda_{\tau_{1}}\big)$ are independent. The conclusion then follows from Lemma~\ref{lem:characterization of tauk} and the strong Markov property of $\mcl{Z}$.
\end{proof}

We then prove the second law statement of Proposition~\ref{prop-future-map-law}. By stationarity of $\mcl{Z}$, we only need to prove the case $n=0$. The main idea of the proof is to decompose the infinite KMSW procedure associated with $\big(\mcl{Z}(\cdot)-\mcl{Z}(0)\big)|_{[0,\infty)}$ into a partition of excursions that the KMSW explorations $\lambda_n,n\geq 0$ make strictly to the left and weakly to the right of $\beta_0$. From the random walk perspective, this gives a partition of random walk excursions of $\mcl{Z}$, whose starting and ending times are characterized by two infinite sequences of stopping times $\{N_{k}^{L}\}_{k\geq 1}$ and $\{N_{k}^{R}\}_{k\geq 1}$ of $\mcl{Z}$; see Lemma~\ref{lem-flow-line-times}. This idea has already appeared in \cite[Lemma 2.1]{ghs-bipolar} and \cite[Section 5.5]{bg-bipolar-directed}. 

After these decompositions, we show that the edges in $(\wh{M}_{0,\infty},\lambda_{0})$ are exactly those in the KMSW excursions that lie weakly to the right of $\beta_{0}$. Then, we concatenate the random walk excursions corresponding to these right KMSW excursions into a new random walk $\wh{\mcl{Z}}|_{[0,\infty)}$, and show that $(\wh{M}_{0,\infty},\lambda_{0})$ is built from $\wh{\mcl{Z}}|_{[0,\infty)}$ via the infinite KMSW procedure in Definition~\ref{def:infinite KMSW}; see again Lemma~\ref{lem-flow-line-times}. By the definition of $(\wh{M},\wh{\lambda}_{0})$, it remains to show that the law of $\wh{\mcl{Z}}$ under $\BB{P}$ is exactly the law $\wh{\BB{P}}_{(0,0)}$ of a random walk that starts from $(0,0)$ and whose first coordinate is conditioned to stay non-negative. For this, we apply \cite[Theorems 2.3 and 2.4(i)]{Ber93}.\\

We now introduce the stopping times $\{N_{k}^{L}\}_{k\geq 1}$ and $\{N_{k}^{R}\}_{k\geq 1}$, complete the decompositions, and give a KMSW encoding of $(\wh{M}_{0,\infty},\lambda_{0})$ using the concatenated random walk $\wh{\mcl{Z}}|_{[0,\infty)}$. 

\begin{figure}
\begin{center}
\includegraphics[width=0.6\textwidth]{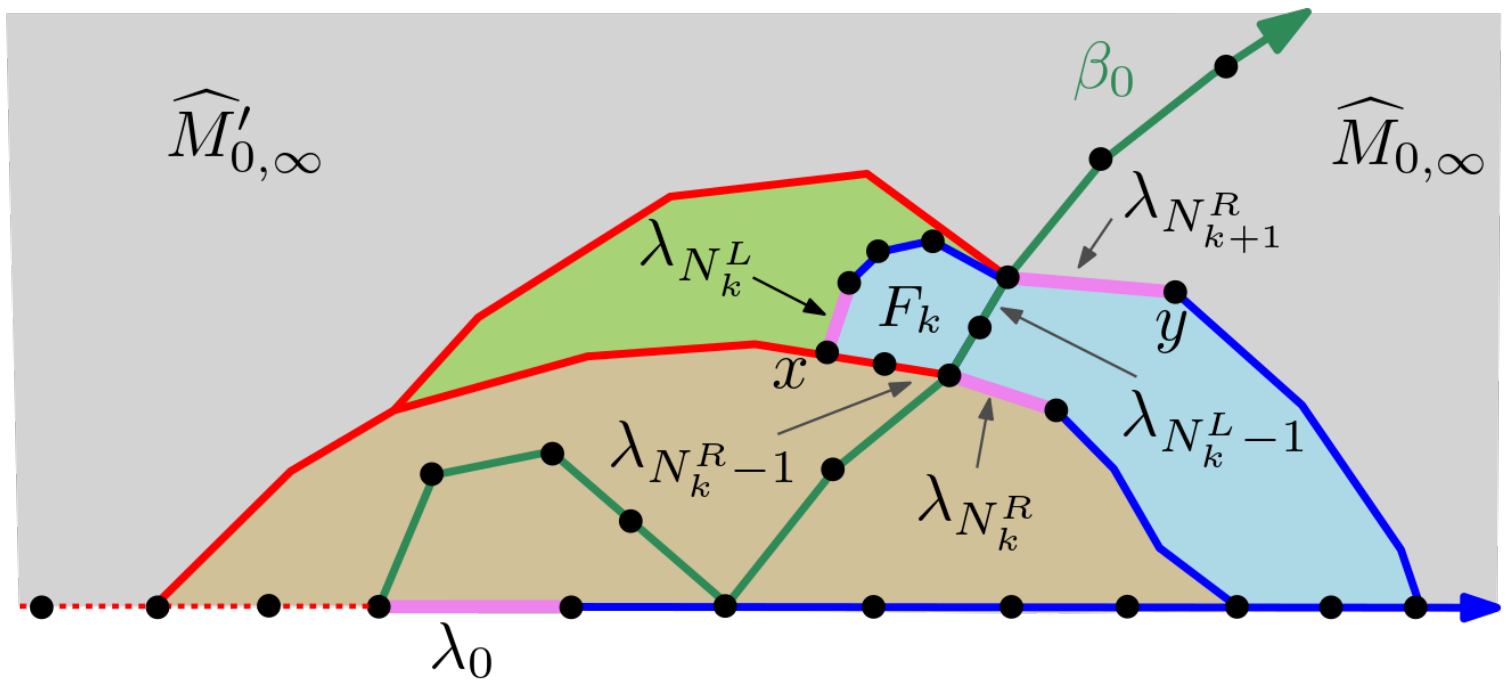}  
\caption{\label{fig-flow-line-times}  
The times $N_k^R , N_k^L,$ and $N_{k+1}^R$ appearing in Lemma~\ref{lem-flow-line-times} and the active edges (in pink) at these times. The KMSW procedure explores the light brown region, then the light blue region, then the light green region, and then the gray region.  The blue face $F_{k}$ is added at time $N_{k}^L$.
}
\end{center}
\vspace{-0.5cm}
\end{figure}

\begin{lemma}\label{lem-flow-line-times}
Let $N_1^R = 0$. Inductively, define the following stopping times of $\mcl{Z}$: 
\begin{equation}\label{eqn-flow-line-times} 
\begin{aligned}
N_k^L &= \min\left\{ n \geq N_k^R + 1 : \mcl L(n) \leq \mcl L(N_k^R)-1 \right\}, \\
N_{k+1}^R &= \min\left\{ n \geq N_k^L + 1 :  \mcl R(n) = \mcl R(N_k^L-1) - 1 \right\},
\end{aligned}
\quad \text{for all }k\geq 1.
\end{equation}
Then for all $k\in\BB{Z}_{\geq 1}$, $N_k^L$ is the smallest $n\geq N_k^R + 1$ for which  $\lambda_n \in \mcl{E}(\wh{M}'_{0,\infty})\setminus\beta_{0}$, and $N_{k+1}^R$ is the smallest $n \geq N_k^L + 1$ for which $\lambda_n \in\mcl{E}(\wh M_{0,\infty})$. In addition, for all $k\geq 1$, we have 
\begin{equation}\label{eq:is (1,-1)}
\mcl{Z}(N_{k+1}^{R})-\mcl{Z}(N_{k+1}^{R}-1)=(1,-1).
\end{equation}
Furthermore, let $\wh{\mcl{Z}}:\BB{Z}_{\geq 0}\to\BB{Z}^{2}$ be a random walk starting from $(0,0)$ that is obtained by concatenating the random walk excursions
\begin{equation}\label{eq:random walk excursions}
\Big(\mcl{Z}(\cdot)-\mcl{Z}(0)\Big)|_{[0,N_{1}^{L}-1]}\quad\text{and}\quad\Big(\mcl{Z}(\cdot+N_{k}^{R}-1)-\mcl{Z}(N_{k}^{R}-1)\Big)_{[0,N_{k}^{L}-N_{k}^{R}]},\text{ for all }k\geq 2.    
\end{equation}
Then $(\wh{M}_{0,\infty},\lambda_{0})$ is built from $\wh{\mcl{Z}}$ via the infinite KMSW procedure in Definition~\ref{def:infinite KMSW}.
\end{lemma}

See Figure~\ref{fig-flow-line-times} for an illustration. Lemma~\ref{lem-flow-line-times} is the generalized counterpart of \cite[Lemmas 5.12 and 5.13]{bg-bipolar-directed}. That said, some of the characterizations in the statements and proofs of \cite[Lemmas 5.12 and 5.13]{bg-bipolar-directed} do not hold in our much more general setting.

Note that \eqref{eqn-flow-line-times} is not symmetric in $\mcl{L}$ and $\mcl{R}$: we have $\leq$ in the definition of $N_{k}^{L}$ and $=$ in the definition of $N_{k+1}^{R}$. This is because $\mcl{L}$ is not downward-skip free and can have steps in $\BB{Z}_{\leq -2}$, while $\mcl{R}$ is downward-skip free, i.e.~only has steps in $\BB{Z}_{\geq -1}$. We also remark that the downward-skip free property of $\mcl{R}$ is essential for the last statement of Lemma~\ref{lem-flow-line-times} to hold.

\begin{proof}
The stopping times $N_{k}^{L},N_{k}^{R}$, $k\geq 1$ are almost surely all finite because $\mcl{L}$ and $\mcl{R}$ both have zero mean and finite variance by \eqref{eq:moment assumption}. Now, set $N_{0}^{R}=N_{0}^{L}=0$. We prove by induction in $k\geq 0$ the following results.
\begin{enumerate}[leftmargin=*,label=\arabic*]
\item\label{flow line:right} All the edges $\lambda_{j}$, $N_{k}^{R}\leq j\leq N_{k}^{L}-1$ lie weakly to the right of $\beta_{0}^{L}\cup\beta_{0}$.
\item\label{flow line:part of beta0} The upper-left boundary $\pul M_{N_{k}^{R},N_{k}^{L}-1}$ is part of $\beta_{0}$. (We assume $\pll M_{0,-1}$ is the vertex $\lambda_{0}^{-}$.)
\item\label{flow line:left} All the edges $\lambda_{j}$, $N_{k}^{L}\leq j\leq N_{k+1}^{R}-1$ lie weakly to the left of $\beta_{0}^{L}\cup\beta_{0}$, and are not edges on $\beta_{0}$.
\item\label{flow line:(1,-1)} When $k=0$, $\lambda_{N_{k+1}^{R}}^{-}=\lambda_{0}^{-}$. When $k\geq 1$, we have 
\begin{equation}\label{eq:is (1,-1) again}
\mcl{Z}(N_{k+1}^{R})-\mcl{Z}(N_{k+1}^{R}-1)=(1,-1).
\end{equation}
In addition, when $k\geq 1$, the vertex $\lambda_{N_{k+1}^{R}}^{-}$ is the same as the vertex $\lambda_{N_{k}^{L}-1}^{+}$, and lies on $\beta_{0}$.
\end{enumerate}

Before proceeding with the induction, we first show how these properties prove the lemma. Property~\ref{flow line:right} and the definition of $\wh{M}_{0,\infty}$ imply that
\begin{equation}\label{eq:S1}
S_{1}:=\big\{\lambda_{j},\ N_{k}^{R}\leq j\leq N_{k}^{L}-1,\ k\geq 1\big\}\subseteq \mcl{E}(\wh{M}_{0,\infty}),   
\end{equation}
and Property~\ref{flow line:left} and the definition of $\wh{M}'_{0,\infty}$ imply that
\begin{equation}\label{eq:S2}
S_{2}:=\big\{\lambda_{j},\ N_{k}^{L}\leq j\leq N_{k+1}^{R}-1,\ k\geq 1\big\}\subseteq\mcl{E}(\wh{M}'_{0,\infty}\setminus\beta_{0}).   
\end{equation}
However, $S_{1}\cup S_{2}=\mcl{E}(M_{0,\infty})$ by the infinite KMSW procedure in Definition~\ref{def:infinite KMSW}, while $\mcl{E}(\wh{M}_{0,\infty})\cup \mcl{E}(\wh{M}'_{0,\infty}\setminus\beta_{0})=\mcl{E}(M_{0,\infty})$ by the definitions of $\wh{M}_{0,\infty}$ and $\wh{M}'_{0,\infty}$. So we get two equalities in \eqref{eq:S1} and \eqref{eq:S2}. This proves the first statement of this lemma. The second statement of this lemma follows from Property~\ref{flow line:(1,-1)}. Given these, the last statement of this lemma then follows from Property~\ref{flow line:(1,-1)} and Definitions~\ref{def-kmsw} and~\ref{def:infinite KMSW}.

We then prove the above four properties. The case $k=0$ is trivial since there is nothing to prove. Now, suppose that the claims hold for all $n\leq k-1$ where $k\geq 1$.

Fix an arbitrary $N_{k}^{R}\leq j\leq N_{k}^{L}-1$. Because $\mcl{L}(j)\geq \mcl{L}(N_{k}^{R})$, $\#\pll M_{N_{k}^{R},j}=0$ by Lemma~\ref{lem:four boundary}\ref{boundary:numbers}. So $\pul M_{N_{k}^{R},j}$ is a directed path that starts from $\lambda_{N_{k}^{R}}^{-}$, which lies on $\beta_{0}$ by Property~\ref{flow line:(1,-1)} in the $k-1$ case. This directed path lies in $M_{0,\infty}$, which has $\beta_{0}^{L}$ as its left boundary. In addition, with starting point $\lambda_{N_{k}^{R}}^{-}\in\beta_{0}$, this directed path starts with an edge that lies weakly to the right of $\beta_{0}^{L}\cup\beta_{0}$ by definition of $\beta_{0}$, and cannot cross $\beta_{0}$ from right to left again by definition of $\beta_{0}$. Combining these facts implies that $\pul M_{N_{k}^{R},j}$ lies weakly to the right of $\beta_{0}^{L}\cup\beta_{0}$. Since $\lambda_{j}$ is the last edge on $\pul M_{N_{k}^{R},j}$, it also lies weakly to the right of $\beta_{0}^{L}\cup\beta_{0}$. So Property~\ref{flow line:right} holds in the $k$ case.

As we have shown in the last paragraph, $\pul M_{N_{k}^{R},N_{k}^{L}-1}$ is a directed path that starts from $\lambda_{N_{k}^{R}}^{-}\in\beta_{0}$. This directed path has length $\mcl{L}(N_{k}^{L}-1)-\mcl{L}(N_{k}^{R})+1$ by Lemma~\ref{lem:four boundary}\ref{boundary:numbers}. That said, $\mcl{L}(N_{k}^{L})\leq \mcl{L}(N_{k}^{R})-1$. By checking the cases in Definition~\ref{def-kmsw}, we must be in Case~\ref{step:(-x,y)}\ref{step (-x,y):not enough} when constructing $M_{N_{k}^{R},N_{k}^{L}}$ from $M_{N_{k}^{R},N_{k}^{L}-1}$. In this step, we add a face $F_{k}$ immediately to the left of $\pul M_{N_{k}^{R},N_{k}^{L}-1}$, and $\pul M_{N_{k}^{R},N_{k}^{L}-1}$ is a strict subset of the right boundary of $F_{k}$. Therefore, each edge on $\pul M_{N_{k}^{R},N_{k}^{L}-1}$, which starts from $\lambda_{N_{k}^{R}}^{-}\in\beta_{0}$, is the leftmost edge at its tail, and thus $\pul M_{N_{k}^{R},N_{k}^{L}-1}$ is part of $\beta_{0}$ by definition of $\beta_{0}$. So Property~\ref{flow line:part of beta0} holds in the $k$ case.

We then move on to Properties~\ref{flow line:left} and~\ref{flow line:(1,-1)} in the $k$ case. By the last two paragraphs, $\lambda_{N_{k}^{L}-1}^{+}\in\beta_{0}$, and is the east ending point of $\plr M_{N_{k}^{L}-1,N_{k}^{L}}$. For all $N_{k}^{L}\leq j\leq N_{k+1}^{R}-1$, because $\mcl{R}(j)\geq \mcl{R}(N_{k}^{L}-1)$, $\#\plr M_{N_{k}^{L}-1,N_{k}^{L}}=\#\plr M_{N_{k}^{L},j}$ by Lemma~\ref{lem:four boundary}\ref{boundary:numbers}. Since Lemma~\ref{lem:four boundary}\ref{boundary:increasing-lower} implies that $\plr M_{N_{k}^{L}-1,j}$ is increasing for $j\geq N_{k}^{L}-1$, for all $N_{k}^{L}\leq j\leq N_{k+1}^{R}-1$, $\plr M_{N_{k}^{L}-1,N_{k}^{L}}=\plr M_{N_{k}^{L}-1,j}$, and $\lambda_{N_{k}^{L}-1}^{+}$ is still the east ending point of $\plr M_{N_{k}^{L}-1,j}$. That said, $\mcl{R}(N_{k+1}^{R})=\mcl{R}(N_{k}^{L}-1)-1$. By checking the cases in Definition~\ref{def-kmsw}, we must be in Case~\ref{step:(1,-1)}\ref{step (1,-1):empty} when constructing $M_{N_{k}^{L}-1,N_{k+1}^{R}}$ from $M_{N_{k}^{L}-1,N_{k+1}^{R}-1}$. So Property~\ref{flow line:(1,-1)} holds in the $k$ case.

Finally, we prove Property~\ref{flow line:left} in the $k$ case. To lighten the notation, write $M_{N_{k}^{L}-1,N_{k+1}^{R}-1}$ as $M_{k}$. The last paragraph says that $\lambda_{N_{k}^{L}-1}^{+}$ is the east ending point of $\plr M_{k}$. Therefore, all the missing or non-missing edges in $M_{k}$ do not start from $\lambda_{N_{k}^{L}-1}^{+}$ by Definitions~\ref{defn:planar-map-with-missing-edges} and~\ref{defn:bound-edges}. In addition, Property~\ref{flow line:(1,-1)} in the $k$ case says that $\lambda_{N_{k+1}^{R}}^{-}=\lambda_{N_{k}^{L}-1}^{+}$, so the part of $\beta_{0}$ after $\lambda_{N_{k}^{L}-1}^{+}$ lies in $M_{N_{k+1}^{R},\infty}$.

We claim that any segment of the boundary of $M_{k}$ does not cross $\beta_{0}$. We split $\beta_{0}$ into two parts, the part $\beta_{\rm{before}}$ before $\lambda_{N_{k}^{L}-1}^{+}$, and the part $\beta_{\rm{after}}$ after $\lambda_{N_{k}^{L}-1}^{+}$. Then any segment of the boundary of $M_{k}$ can only cross $\beta_{0}$ at (i) a point on $\beta_{\rm{before}}\setminus\{\lambda_{N_{k}^{L}-1}^{+}\}$; (ii) a point on $\beta_{\rm{after}}\setminus\{\lambda_{N_{k}^{L}-1}^{+}\}$; or (iii) at $\lambda_{N_{k}^{L}-1}^{+}$. For $\beta_{\rm{before}}$, it lies in $M_{-\infty,N_{k}^{L}-1}$ by Property~\ref{flow line:part of beta0} in all cases $n\leq k$, while $M_{k}$ lies in $M_{N_{k}^{L}-1,\infty}$. So (i) cannot happen by Lemma~\ref{lemma:local-limit-res-2}. For $\beta_{\rm{after}}$, it lies in $M_{N_{k+1}^{R},\infty}$ by the last paragraph, while $M_{k}$ lies in $M_{-\infty,N_{k+1}^{R}-1}$. So (ii) cannot happen by Lemma~\ref{lemma:local-limit-res-2}. Finally, because all the missing or non-missing edges in $M_{k}$ do not start from $\lambda_{N_{k}^{L}-1}^{+}$ by the last paragraph, (iii) cannot happen by basic properties of bipolar-oriented planar maps. The claim thus follows.

Since $\beta_{0}^{L}$ is the left boundary of $M_{0,\infty}$, the above paragraph implies that $M_{k}$ is only contained weakly in one side of $\beta_{0}^{L}\cup\beta_{0}$, which can only be the left side due to the existence of $F_{k}$ and $\lambda_{N_{k}^{L}}\in\mcl{E}(F_{k})$. As a result, all the edges $\lambda_{j}$, $N_{k}^{L}\leq j\leq N_{k+1}^{R}-1$ lie weakly to the left of $\beta_{0}^{L}\cup\beta_{0}$. In addition, these edges do not lie on $\beta_{0}$ since we have shown in the last paragraph that any edge in $\beta_{0}$ either lies in $M_{-\infty,N_{k}^{L}-1}$ or lies in $M_{N_{k+1}^{R},\infty}$. So Property~\ref{flow line:left} holds in the $k$ case. 
\end{proof}

\begin{proof}[Proof of the law statement of Proposition~\ref{prop-future-map-law}]
We only need to prove the case when $n=0$ thanks to the stationarity of $\mcl{Z}$. Let $\wh{\mcl{Z}}=(\wh{\mcl{L}},\wh{\mcl{R}}):\BB{Z}_{\geq 0}\to\BB{Z}^{2}$ be the random walk in Lemma~\ref{lem-flow-line-times} obtained by concatenating the excursions in \eqref{eq:random walk excursions}, which starts from $(0,0)$ by definition. Then Lemma~\ref{lem-flow-line-times} says that $(\wh{M}_{0,\infty},\lambda_{0})$ is built from $\wh{\mcl{Z}}$ via the infinite KMSW procedure in Definition~\ref{def:infinite KMSW}. Comparing this to Definition~\ref{def-uiqbot}, it suffices to prove that the law of $\wh{\mcl{Z}}$ under $\BB{P}$ is equal to the law $\wh{\BB{P}}_{(0,0)}$ of the encoding walk of $(\wh{M},\wh{\lambda}_{0})$ introduced in \eqref{eq:transition function} and \eqref{eqn-cond-walk-rn} by $h$-transform. Since both laws start walks from $(0,0)$ at time $0$, we only need to prove that these two laws have the same transition function.

By Lemma~\ref{lem-flow-line-times}, starting from $0$ at time $0$, we obtain $\wh{\mcl{L}}$ by adding i.i.d.~steps according to the marginal law $\nu_{L}$ of $\nu$ in \eqref{eq:nu-distrib} on its first coordinate, replacing its first jump below $0$ by a jump of amplitude $+1$, and then iterating this procedure. As a result, we can also obtain $\wh{\mcl{L}}$ by running a one-dimensional random walk with i.i.d.~steps of distribution $\nu_{L}$, and then replacing every jump of this random walk below its previous minimum by a jump of amplitude $+1$. This is exactly the setting in \cite[Theorem 2.4(i)]{Ber93} after reversing all the signs. 

Let $\sigma(0):=\inf\big\{k\geq 1:\mcl{L}(k)\geq 0\big\}$, and recall that $\BB{P}_{(0,0)}$ is the law of $\mcl{Z}$ started from $(0,0)$ at time $0$. Applying \cite[Theorem 2.4(i)]{Ber93} after reversing the signs, we obtain that the law of $\wh{\mcl{L}}$ under $\BB{P}$ is equal to the law $\BB{P}^{\uparrow}$ (the arrow is also reversed compared to \cite[Theorem 2.4(i)]{Ber93}), which, according to \cite[Theorem 2.3]{Ber93} after reversing the signs, is equal to the $h$-transform of $\BB{P}_{(0,0)}$ by the function
\begin{equation}\label{eq:def of h}
h(x)=1+\BB{E}_{(0,0)}\Big[\sum_{j=1}^{\sigma(0)-1}\mathbbm{1}\big\{\mcl{L}(j)\geq -x\big\}\Big],\quad\text{for all }x\in\BB{Z}_{\geq 0}.    
\end{equation}

Recall the strict descending ladder process $(H,T)=\big((H_{k},T_{k})\big)_{k\geq 0}$ of $\mcl{L}|_{[0,\infty)}$ from the beginning of Section~\ref{subsec:setting and main statement}, and recall the renewal function $U(x)$ in \eqref{eq:renewal function}. By the duality lemma, that is, reversing the steps of the walk $\mcl{L}$ (e.g.~\cite[p.~395 Section XII.2]{feller-book}), for every $x\in\BB{Z}_{\geq 0}$, we have
\begin{align}\label{eq:equal to each other}
U(x)&=\sum_{k\geq 0}\BB{P}_{(0,0)}[H_{k}\leq x]=1+\sum_{k\geq 1}\BB{P}_{(0,0)}[H_{k}\leq x]\nonumber\\
&=1+\sum_{j\geq 1}\BB{P}_{(0,0)}\Big[\mcl{L}(j)<\mcl{L}(n),\forall\,0\leq n\leq j-1,\ \mcl{L}(j)\geq -x\Big]\nonumber\\
&= 1+\sum_{j\geq 1}\BB{P}_{(0,0)}\Big[\mcl{L}(j)-\mcl{L}(n)<0,\forall\,0\leq n\leq j-1,\ \mcl{L}(j)\geq -x\Big]\\
&= 1+\sum_{j\geq 1}\BB{P}_{(0,0)}\Big[\mcl{L}(n)<0,\forall\,1\leq n\leq j,\ \mcl{L}(j)\geq -x\Big]\nonumber\\
&=1+\BB{E}_{(0,0)}\Big[\sum_{j=1}^{\sigma(0)-1}\mathbbm{1}\big\{\mcl{L}(j)\geq -x\big\}\Big] = h(x).\nonumber
\end{align}
So $\BB{P}^{\uparrow}$, the law of $\wh{\mcl{L}}$ under $\BB{P}$, is equal to the marginal law of the first coordinate under $\wh{\BB{P}}_{(0,0)}$. In addition, conditioned on the first coordinates, the conditional law of steps of $\wh{\mcl{R}}$ under $\BB{P}$ and the conditional law of steps of the second coordinate under $\wh{\BB{P}}_{(0,0)}$ are both the marginal law $\nu_{R/L}$ of $\nu$ in \eqref{eq:nu-distrib} on its second coordinate conditioned on its first coordinate. The conclusion thus follows.
\end{proof}

\appendix

\section{Proof of Proposition~\ref{prop:local-limit-res}}\label{sec:appendix proof}
In this appendix, we explain the proof of Proposition~\ref{prop:local-limit-res} in more detail.\\

We first introduce the following notation, following the convention in Section 1 of \cite{dw-cones,dw-limit,DW19} for random walks in cones. In light of Corollary~\ref{cor:walk-encoding}, we take our open cone $K$ as $\BB{R}_{>0}^{2}$. (Note that this open cone does not contain the boundary, so in \eqref{eq:belong to Dn} and \eqref{eq:sub-exponential decay} we add extra $1$'s in the coordinates.) Let 
\begin{equation}\label{eq:def of S}
S(n):=X(1)+X(2)+\cdots +X(n),\quad n\geq 1    
\end{equation}
be the one-sided infinite random walk on $\BB{Z}^{2}$ starting from $(0,0)$ and having i.i.d.~steps $X(n),n\geq 1$ of distribution $\nu$ in \eqref{eq:nu-distrib}. We use $\mathbf{P}$ to denote the probability measure for the walk $S$. For every $x\in\BB{Z}_{\geq 1}^{2}$, let $\tau_{x}$ be the exit time from $K$ of the random walk with starting point $x$, that is,
\begin{equation}\label{eq:def of taux}
\tau_{x}:=\inf\big\{n\geq 1:x+S(n)\notin K\big\}.    
\end{equation}
In addition, for all $x\in\BB{Z}_{\geq 1}^{2}$ and $n\geq 1$, write
\begin{equation}\label{eq:def of Dnx}
D_{n}(x):=\big\{y\in\BB{Z}_{\geq 1}^{2}:\mathbf{P}\big[x+S(n)=y,\tau_{x}>n\big]>0\big\}.   \end{equation}

\begin{lemma}\label{lem:condition on n and ell and r}
Let $\Omega$ be the set of weights in Definition~\ref{defn:doub-or-map-1} satisfying \eqref{eq:ass-weights-1}-\eqref{eq:ass-weights-3}, and let $\nu$ be the distribution in \eqref{eq:nu-distrib} satisfying \eqref{eq:moment assumption}. Then there exist $\ell,r,m,d\in\BB{Z}_{\geq 1}$, all depending on $\Omega$, such that 
\begin{equation}\label{eq:belong to Dn}
(\ell,1)\in D_{n}\big((1,r)\big),\quad\text{for all }n=m+kd,\ k\geq 0.   
\end{equation}
In addition, recall the definition of $\eta>0$ in \eqref{eq:ass-weights-3}, and take $\alpha\in\big(1/2+1/(2+\eta),1\big)$. Then there exist $c_{1},c_{2}>0$, both depending on $\Omega$, such that for the aforementioned $\ell,r,m,d$, we have
\begin{equation}\label{eq:sub-exponential decay}
\mathbf{P}\Big[(1,r)+S(n)=(\ell,1),\tau_{(1,r)}>n\Big] \geq c_{1}\exp(-c_{2}n^{\alpha}),\quad\text{for all }n=m+kd,\ k\geq 0.    
\end{equation}
\end{lemma}
\begin{proof}
By the non-triviality assumption~\eqref{eq:ass-weights-1} and the mean-zero assumption~\eqref{eq:ass-weights-2}, there exist $a_{1}>b_{1}\geq 1$ and $b_{2}>a_{2}\geq 1$ such that $\omega_{a_{1},b_{1}}$ and $\omega_{a_{2},b_{2}}$ are both strictly positive. By \eqref{eq:nu-distrib}, this means that the random walk $S$ in \eqref{eq:def of S} with i.i.d.~steps of distribution $\nu$ has positive probability to make a $(-b_{1}+1,a_{1}-1)$-step and a $(-b_{2}+1,a_{2}-1)$-step. We group $(b_{1}-1)$ consecutive $(1,-1)$-steps followed by a $(-b_{1}+1,a_{1}-1)$ step into a bundle called bundle $A$, which has the effect of moving the walk by $(0,a_{1}-b_{1})$. We also group a $(-b_{2}+1,a_{2}-1)$-step followed by $(a_{2}-1)$ consecutive $(1,-1)$ steps into a bundle called bundle $B$, which has the effect of moving the walk by $(a_{2}-b_{2},0)$. 

Take $N=2\max\{a_{1},b_{1},a_{2},b_{2}\}$, and set
\begin{equation}\label{eq:choice of lrmd}
\begin{split}
\ell &= r = m+1 = 4N(a_{1}-b_{1})(b_{2}-a_{2})+1,\quad \text{and}\\
\quad d &= 2Nb_{1}(b_{2}-a_{2})+2N(a_{1}-b_{1})(b_{2}-a_{2})+2Na_{2}(a_{1}-b_{1}).     
\end{split}
\end{equation}
We claim that these $\ell,r,m,d$ satisfy \eqref{eq:belong to Dn}. Fix any $k\geq 0$. Then, the walk has positive probability to go from $(1,r)=(1,m+1)$ to $(\ell,1)=(m+1,1)$ using $n=m+kd$ steps as follows.
\begin{enumerate}[leftmargin=*,label=(\arabic*)]
\item Take $m/2=2N(a_{1}-b_{1})(b_{2}-a_{2})$ consecutive $(1,-1)$ steps. After this, the walk lands at $(m/2+1,m/2+1)$.
\item\label{strategy} Repeat the following strategy $k$ times. This strategy consists of $d$ steps whose combination does not move the walk.
\begin{itemize}[leftmargin=*]
\item Repeat $2N(b_{2}-a_{2})$ times of bundle $A$, each of which consists of $b_{1}$ steps and moves the walk by $(0,a_{1}-b_{1})$.
\item Take $2N(a_{1}-b_{1})(b_{2}-a_{2})$ consecutive $(1,-1)$ steps.
\item Repeat $2N(a_{1}-b_{1})$ times of bundle $B$, each of which consists of $a_{2}$ steps and moves the walk by $(a_{2}-b_{2},0)$.
\end{itemize}
\item Take $m/2=2N(a_{1}-b_{1})(b_{2}-a_{2})$ consecutive $(1,-1)$ steps. 
\end{enumerate}
The total number of steps is $m/2+kd+m/2=m+kd$. In addition, note that if the walk starts from $(x,y)$ and follows steps in bundle $A$, then the first (resp.\ second) coordinate of the walk never becomes smaller than $x$ (resp.\ $y-b_{1}+1$); while if the walk starts from $(x,y)$ and follows steps in bundle $B$, then the first (resp.\ second) coordinate of the walk never becomes smaller than $x-b_{2}+1$ (resp.\ $y$). As a result, using the assumptions $a_{1}>b_{1},b_{2}>a_{2}$ and $N=2\max\{a_{1},b_{1},a_{2},b_{2}\}$, one can check that the walk never exits $\BB{Z}_{\geq 1}^{2}$ when starting from $(1,r)$ and following the above $m+kd$ steps. So we have proved that the $\ell,r,m,d$ in \eqref{eq:choice of lrmd} satisfy \eqref{eq:belong to Dn}.

We then prove that these $\ell,r,m,d$ satisfy \eqref{eq:sub-exponential decay}. Fix $n=m+kd,k\geq 0$. Then as long as $n$ is sufficiently large (depending on $m$ and $d$) so that $k\geq [n^{\alpha}]$, the walk has positive probability to go from $(1,r)$ to $(\ell,1)$ using $n=m+kd$ steps as follows.
\begin{enumerate}[leftmargin=*,label=\arabic*]
\item\label{item:start} Take $m/2=2N(a_{1}-b_{1})(b_{2}-a_{2})$ consecutive $(1,-1)$ steps. After this, the walk lands at $(m/2+1,m/2+1)$. 
\item\label{item:go} Repeat $2N(b_{2}-a_{2})[n^{\alpha}]$ steps of bundle $A$, each of which consists of $b_{1}$ steps and moves the walk by $(0,a_{1}-b_{1})$. Then take $N(a_{1}-b_{1})(b_{2}-a_{2})[n^{\alpha}]$ consecutive $(1,-1)$ steps. In all, this takes 
\begin{equation}\label{eq:total step 1}
[n^{\alpha}]\Big(2Nb_{1}(b_{2}-a_{2})+N(a_{1}-b_{1})(b_{2}-a_{2})\Big)    
\end{equation} 
steps, after which the walk lands at 
\begin{equation}\label{eq:landing point z}
z = \Big(m/2+1+[n^{\alpha}]m/4,\ m/2+1+[n^{\alpha}]m/4\Big).    
\end{equation}
\item\label{item:stay} Start at the above $z$, spend $(k-[n^{\alpha}])d=n-m-[n^{\alpha}]d$ steps, and land at $z$ again. This happens with positive probability since the walk has positive probability to repeat $k-[n^{\alpha}]$ times the strategy in \ref{strategy}. 
\item\label{item:back} Take $N(a_{1}-b_{1})(b_{2}-a_{2})[n^{\alpha}]$ consecutive $(1,-1)$ steps. Then repeat $2N(a_{1}-b_{1})[n^{\alpha}]$ steps of bundle $B$, each of which consists of $a_{2}$ steps and moves the walk by $(a_{2}-b_{2},0)$. In all, this takes
\begin{equation}\label{eq:total step 2}
[n^{\alpha}]\Big(N(a_{1}-b_{1})(b_{2}-a_{2})+2Na_{2}(a_{1}-b_{1})\Big)    
\end{equation} 
steps, after which the walk lands at $(m/2+1,m/2+1)$.
\item\label{item:end} Take $m/2=2N(a_{1}-b_{1})(b_{2}-a_{2})$ consecutive $(1,-1)$ steps. 
\end{enumerate}
The probability for the walk to complete steps~\ref{item:start},\ref{item:go},\ref{item:back},\ref{item:end} is $C_{1}\exp(-C_{2}[n^{\alpha}])$ for some $C_{1},C_{2}>0$. In addition, we can apply \cite[Corollary 1]{Sto67} by taking $\mu=\nu$ (which is non-degenerate thanks to the non-triviality assumption~\eqref{eq:ass-weights-1}), the dimension as $2$, and $x=(0,0)$, which implies that the probability for the walk to complete \ref{item:stay} is at least $Cn^{-2/2}=Cn^{-1}$ for some $C>0$. Now, if the walk completes steps~\ref{item:start}-\ref{item:end}, then again using the assumptions $a_{1}>b_{1},b_{2}>a_{2}$ and $N=2\max\{a_{1},b_{1},a_{2},b_{2}\}$, one can check that the walk can only exit $\BB{Z}_{\geq 1}^{2}$ in \ref{item:stay}. So we only need to prove that this happens with $o(n^{-1})$ probability as $n\to\infty$.

Write $S(i)=\big(S_{1}(i),S_{2}(i)\big),i\geq 0$, and let $(L,R)\sim\nu$ for the step distribution $\nu$ of $S$. Then by Rosenthal's maximal inequality in \cite[Theorem 3]{Ros70}, there is a constant $K_{\eta}>0$ such that 
\begin{equation}\label{eq:Rosenthal}
\mathbf{E}\Big(\max_{1\leq j\leq i}|S_{1}(j)|^{2+\eta}\Big) \leq K_{\eta}\Big(i\mathbf{E}\big[|L|^{2+\eta}]+i^{(2+\eta)/2}\big(\mathbf{E}[L^{2}]\big)^{(2+\eta)/2}\Big).
\end{equation}
By Markov's inequality and the fact that $2[i^{\alpha}]\geq i^{\alpha}$ since $i\geq 1$, this further implies that 
\begin{equation}\label{eq:exit probability small-1}
\mathbf{P}\Big[\max_{1\leq j\leq i}|S_{1}(j)|\geq 2[i^{\alpha}]\Big]\leq K_{\eta}\Big(i^{1-\alpha(2+\eta)}\mathbf{E}\big[|L|^{2+\eta}]+i^{(2+\eta)(1/2-\alpha)}\big(\mathbf{E}[L^{2}]\big)^{(2+\eta)/2}\Big). 
\end{equation}
Now, since $\alpha\in\big(1/2+1/(2+\eta),1\big)$, we have 
\begin{equation}\label{eq:constant comparison}
1-\alpha(2+\eta)<-1\quad\text{and}\quad (2+\eta)\Big(\frac{1}{2}-\alpha\Big)<-1.    
\end{equation}
Combining \eqref{eq:exit probability small-1} and \eqref{eq:constant comparison} with our moment assumption in \eqref{eq:moment assumption}, we further obtain
\begin{equation}\label{eq:exit probability small-2}
\mathbf{P}\Big[\max_{1\leq j\leq i}|S_{1}(j)|\geq 2[i^{\alpha}]\Big]=o(i^{-1})\quad\text{as }i\to\infty.     
\end{equation}
Then by replacing $S_{1}$ into $S_{2}$ and replacing $L$ into $R$ in the above argument, we similarly obtain that 
\begin{equation}\label{eq:exit probability small-3}
\mathbf{P}\Big[\max_{1\leq j\leq i}|S_{2}(j)|\geq 2[i^{\alpha}]\Big]=o(i^{-1})\quad\text{as }i\to\infty.     
\end{equation} 
Finally, since $N=2\max\{a_{1},b_{1},a_{2},b_{2}\}\geq 2$, we have $m\geq 8$ by \eqref{eq:choice of lrmd}. As a result, the landing point $z$ in \eqref{eq:landing point z} is at distance at least $[n^{\alpha}]m/4\geq 2[n^{\alpha}]$ to the boundary of $\BB{Z}_{\geq 1}^{2}$. Applying \eqref{eq:exit probability small-2} and \eqref{eq:exit probability small-3} for the part of walk in \ref{item:stay} then yields the conclusion. 
\end{proof} 
\begin{remark}\label{rem:random walk in cone}
Another approach to proving \eqref{eq:sub-exponential decay}, which is the one applied in the proof of \cite[Proposition 3.16]{ghs-map-dist}, is to apply \cite[Theorem 6]{dw-cones}. The main obstacle for this approach is that \cite[Theorem 6]{dw-cones} requires the step distribution $\nu$ in \eqref{eq:nu-distrib} to have a finite $p$-th moment for some $p>\pi/\arccos(-\rho)$, where $\rho$ is the correlation in \eqref{eq:rho-corr}. Since $\rho\in(-1,0)$, this requirement is slightly stronger than our finite $(2+\eta)$-th moment assumption in \eqref{eq:ass-weights-3}. In addition, all the other conditions in \cite[Theorem 6]{dw-cones} are not hard to verify, except for the strong aperiodicity (see above \cite[Theorem 5]{dw-cones}), which may indeed fail for some step distribution $\nu$. Although \cite[above Theorem 4]{dw-limit} and \cite[below Corollary 3]{DW19} have both mentioned that this condition is unnecessary, we never found an explicit reference for the generalized result that fits our general setting. Given these, we decided to give an alternative proof for \eqref{eq:sub-exponential decay}. 
\end{remark}

\begin{proof}[Proof of Proposition~\ref{prop:local-limit-res}]
We first prove the first statement. Let $\ell,r,m,d\in\BB{Z}_{\geq 1}$ be the constants in Lemma~\ref{lem:condition on n and ell and r} that satisfy \eqref{eq:belong to Dn} and \eqref{eq:sub-exponential decay}. We claim that using these $\ell,r$ and taking $n_{k}=m+kd+1$, $k\geq 1$ satisfies the requirement in the first statement. Indeed, by \eqref{eq:def of S}-\eqref{eq:def of Dnx}, the event $(1,r)+S(n)=(\ell,1),\tau_{(1,r)}>n$ in \eqref{eq:sub-exponential decay} means that the walk $S|_{[0,n]}$ starts from $(0,0)$, has $n$ i.i.d.~steps of distribution $\nu$ in \eqref{eq:nu-distrib}, ends at $(\ell-1,-r+1)$, and always stays in $[0,\infty)\times [-r+1,\infty)$, which is exactly the event $E(n+1,\ell,r)$ described in \eqref{eq:def of E}. The first statement then follows from Lemma~\ref{lem:condition on n and ell and r}.

The second and the third statements then follow from a similar argument as that of \cite[Proposition 3.16]{ghs-map-dist}. Fix $\ell,r\in\BB{Z}_{\geq 1}$ and the sequence $\{n_{k}\}_{k\geq 1}$. For any $k\geq 1$, make the following definitions. Let $U_{n_{k}}$ be a uniform sample from $[0,n_{k}-1]\cap\BB{Z}$. Independent from $U_{n_{k}}$, let $\frk{Z}^{n_{k}}$ be a random walk on $\mathbb{Z}^{2}$ that starts from $(0,0)$ at time $0$, has $n_{k}-1$ i.i.d.~steps of distribution $\nu$ in \eqref{eq:nu-distrib}, and is conditioned to satisfy $E(n_{k},\ell,r)$. Furthermore, define the finite random walk
\begin{equation}\label{eq:def of Znk}
\begin{split}
\mcl{Z}^{n_{k}}:\ &[-U_{n_{k}},n_{k}-1-U_{n_{k}}]\cap\BB{Z}\to\BB{Z}^{2}\\
& j\mapsto \frk{Z}^{n_{k}}(j+U_{n_{k}})-\frk{Z}^{n_{k}}(U_{n_{k}}).
\end{split}
\end{equation}
Then it follows from Corollary~\ref{cor:walk-encoding} that for every $k\geq 1$, applying the KMSW procedure in Definition~\ref{def-kmsw} to $\mcl{Z}^{n_{k}}$ gives a random $\Omega$-weighted bipolar-oriented planar map $M_{n_{k}}$ of size $n_{k}$ with left boundary length $\ell$ and right boundary length $r$, decorated by a uniformly chosen edge $\lambda_{U_{n_{k}}}$. Given this, deducing the local limit of the random planar maps $(M_{n_{k}},\lambda_{U_{n_{k}}})$ boils down to deducing the local limit of the random walks $\mcl{Z}^{n_{k}}$.

Now, we can combine the sub-exponential decay in the first statement with the large deviation theorem to obtain that as $k\to\infty$, the local limit of $\mcl{Z}^{n_{k}}$ is exactly the bi-infinite random walk $\mcl{Z}$ that starts from $(0,0)$ at time $0$ and has i.i.d.~steps of distribution $\nu$ in \eqref{eq:nu-distrib}. That is, for all $N>0$, the walks $\mcl{Z}^{n_{k}},k\geq 1$ and $\mcl{Z}$ can be coupled together so that as $k\to\infty$, the probability that the restrictions of $\mcl{Z}^{n_{k}}$ and $\mcl{Z}$ to $[-N,N]$ agree tends to $1$. See \cite[Section 4.2]{shef-burger} and \cite[Section 3.2]{chen-fk} for the similar standard argument. Here, the specific large deviation theorem that we apply is \cite[Corollary 6.5.10 and Theorem 6.5.12]{DZ10}, which gives a large deviation principle (LDP) for empirical measures of Markov chains. The Markov chain here is simply the sequence of i.i.d.~steps of distribution $\nu$ in \eqref{eq:nu-distrib}, whose transition kernel is still $\nu$. In particular, it is not hard to prove that the good rate function in \cite[Corollary 6.5.10 and Theorem 6.5.12]{DZ10} is non-negative and only takes value zero when the measure is a product measure whose marginals are all $\nu$.

Finally, the statement and proof of \cite[Lemma 3.13]{ghs-map-dist} both hold verbatim in our much more general setting, with the only difference being that the convention of KMSW procedure in \cite[Section 3.3.1]{ghs-map-dist} exchanges the two coordinates of encoding walks as compared to our setting. This lemma ensures the following. For every $r\in\BB{Z}_{\geq 1}$, let $B(r)$ be the graph distance ball of radius $r$ around the root edge in the infinite planar map built from $\mcl{Z}$ via the infinite KMSW procedure in Definition~\ref{def:infinite KMSW}. Then for every $r\in\BB{Z}_{\geq 1}$, as $N\to\infty$, the probability that $\mcl{Z}|_{[-N,N]}$ determines $B(r)$ tends to $1$. In other words, local convergence of the encoding walks implies local convergence of the encoded maps. Combining this with the last paragraph then yields the conclusion. 
\end{proof}

\section{Proof of Lemma~\ref{lem:convergence to Brownian motion}}\label{sec:assumption check}

In this appendix, we check the assumptions in \cite[below (2)]{dw-limit} to deduce Lemma~\ref{lem:convergence to Brownian motion} from \cite[Theorem 2]{dw-limit}. Recall that our cone $K$ is the open right half plane $\big\{(a,b)\in\BB{R}^{2}:a>0\big\}$.

\begin{proof}[Proof of Lemma~\ref{lem:convergence to Brownian motion}]
Clearly $K$ satisfies the two assumptions there in \cite[below (2)]{dw-limit}. 

To let the random walk satisfy the normalisation assumption, we apply a linear transformation
\begin{equation}\label{eq:linear transformation}
\begin{split}
T:\ &\BB{R}^{2}\to\BB{R}^{2}\\
&(a,b)\mapsto \Big(\frac{a}{\sigma_{L}},\frac{1}{\sqrt{1-\rho^{2}}}\frac{b}{\sigma_{R}}-\frac{\rho}{\sqrt{1-\rho^{2}}}\frac{a}{\sigma_{L}}\Big) 
\end{split}
\end{equation}   
to the random walk $\mcl{Z}=(\mcl{L},\mcl{R})$. By \eqref{eq:moment assumption}, $T(\mcl{Z})$ has i.i.d.~steps of zero mean and identity covariance matrix. 

To check the moment assumption, we note that the constant $p$ in \cite[above (2)]{dw-limit} has an equivalent characterization in \cite[(1)]{dw-cones}: For every point $z=(x,y)$ in the cone $K$, if we denote by $\tau_{z}^{\rm{bm}}$ the first time when a standard 2d Brownian motion starting from $z$ exits the cone $K$, then $p$ is characterized by that $\mathbf{P}[\tau_{z}^{\rm{bm}}>t]$ decays asymptotically like a constant times $t^{-p/2}$ as $t\to\infty$. As $K$ is the open right half plane, this setting can be reduced to the 1d regime and $\tau_{z}^{\rm{bm}}$ only depends on $x$. In this case, it follows from the standard reflection principle that $p=1$. (See e.g.~\cite[Theorem 2.35]{MP10} for the probability density function of $\tau_{z}^{\rm{bm}}$.) Since $p<2$, the moment assumption in \cite{dw-limit} requires the steps of $T(\mcl{Z})$ to have finite $\alpha$-moments for some $\alpha>2$, which is satisfied thanks to our moment assumption \eqref{eq:moment assumption}.

We then try to apply \cite[Theorem 2]{dw-limit} with the cone $K$ and $x=(1/\sigma_{L},0)$. For this, we need to check that $(1/\sigma_{L},0)\in K_{+}$ with $K_{+}$ defined above \cite[Theorem 1]{dw-limit}. (\cite{dw-limit} did not explain what is $D_{R,\gamma}$. See \cite[above Theorem 1]{dw-cones} for the same definition of $K_{+}$ where the definition of $D_{R,\gamma}$ is explained.) Under the unconditional law, each step of our random walk $T(\mcl{Z})$ has positive probability to be $T\big((1,-1)\big)$, so clearly $(1/\sigma_{L},0)\in K_{+}$.

\cite[Theorem 2]{dw-limit} considers the law $\mathbf{P}^{(V)}$, which is obtained by the $h$-transform of the unconditional law $\mathbf{P}$ with a certain function $V$, and then refers to \cite{dw-cones} for the definition. See \cite[above Theorem 3]{dw-cones} for the definition of $\mathbf{P}^{(V)}$, which is denoted by $\wh{\mathbf{P}}_{x}^{(V)}=\wh{\mathbf{P}}_{(1/\sigma_{L},0)}^{(V)}$ there. (Recall that we are taking $x=(1/\sigma_{L},0)$.) See also \cite[(5)]{dw-cones} for the definition of the function $V$. (In particular, $V(z)=0$ for all $z\notin K$.)

We claim that the law of $(1/\sigma_{L},0)+T(\wh{\mcl{Z}})$ under the conditional law $\wh{\BB{P}}_{(0,0)}$ for $\wh{\mcl{Z}}$ is exactly the law $\mathbf{P}^{(V)}=\wh{\mathbf{P}}_{(1/\sigma_{L},0)}^{(V)}$ in \cite[above Theorem 3]{dw-cones}. Since the linear transformation $T$ scales the first coordinate by a constant, the law of $T(\wh{\mcl{Z}})$ is obtained by taking the $h$-transform of the law of $T(\mcl{Z})$ via the renewal function $U$ in \eqref{eq:renewal function} in the parallel way as how the law of $\wh{\mcl{Z}}$ is obtained from the law of $\mcl{Z}$ in \eqref{eq:transition function} and \eqref{eqn-cond-walk-rn}. Then, because $\wh{\mathbf{P}}_{(1/\sigma_{L},0)}^{(V)}$ is obtained by the $h$-transform of the unconditional law $\mathbf{P}$ with the function $V$, we need to prove that there is a constant $C=C(\Omega)>0$ such that 
\begin{equation}\label{eq:renewal function match}
U(x)=CV\Big(\big(\frac{x+1}{\sigma_{L}},y\big)\Big),\quad\text{for every }(x,y)\in\BB{Z}_{\geq 0}\times \BB{R}.    
\end{equation}

Recall that we use $\BB{P}_{0}$ to denote the law of $\mcl{L}|_{[0,\infty)}$ normalized to start from $0$ at time $0$. Let $\BB{E}_{0}$ be the corresponding expectation of $\BB{P}_{0}$. For every $x\in\BB{Z}_{\geq 1}$, let $\tau_{x}$ be the exit time from $(0,\infty)$ of the random walk $x+\mcl{L}|_{[0,\infty)}$, that is, 
\begin{equation}\label{eq:def of another taux}
\tau_{x}:=\inf\big\{n\geq 1:x+\mcl{L}(n)\leq 0\big\},\quad\text{for every }x\in\BB{Z}_{\geq 1}.
\end{equation}
Since our cone $K$ is the open right half plane, it follows from \cite[Section 2.4]{dw-cones} that 
\begin{equation}\label{eq:reduction of V}
V\Big(\big(\frac{x+1}{\sigma_{L}},y\big)\Big)=\frac{1}{\sigma_{L}}\Big(x+1-\BB{E}_{0}[x+1+\mcl{L}(\tau_{x+1})]\Big)=-\frac{1}{\sigma_{L}}\BB{E}_{0}[\mcl{L}(\tau_{x+1})],\quad\text{for every }(x,y)\in\BB{Z}_{\geq 0}\times \BB{R}.   \end{equation}
As we consider the \emph{strict} descending ladder process for $\mcl{L}|_{[0,\infty)}$ when defining $U$, we rewrite \eqref{eq:reduction of V} in the following way. For every $x\in\BB{Z}_{\geq 0}$, let $\overline{\tau}_{x}$ be the exit time from $[0,\infty)$ of the random walk $x+\mcl{L}|_{[0,\infty)}$, that is,
\begin{equation}\label{eq:def of overlinetaux}
\overline{\tau}_{x}:=\inf\big\{n\geq 1:x+\mcl{L}(n)<0\big\},\quad\text{for every }x\in\BB{Z}_{\geq 0}.
\end{equation}
Then clearly
\begin{equation}\label{eq:reduction of V overline}
\sigma_{L}V\Big(\big(\frac{x+1}{\sigma_{L}},y\big)\Big)=-\BB{E}_{0}[\mcl{L}(\tau_{x+1})]=-\BB{E}_{0}[\mcl{L}({\overline{\tau}}_{x})],\quad \text{for every }(x,y)\in\BB{Z}_{\geq 0}\times \BB{R}.      \end{equation}
So it suffices to prove that there is a constant $C=C(\Omega)>0$ such that $U(x)=-C\BB{E}_{0}[\mcl{L}(\overline{\tau}_{x})]$ for every $x\in\BB{Z}_{\geq 0}$.

Recall the definition of the strict descending ladder height process $(H,T)=\big((H_{k},T_{k})\big)_{k\geq 0}$ associated with $\mcl{L}|_{[0,\infty)}$. Define
\begin{equation}\label{eq:def of etax}
\eta_{x}:=\inf\big\{k\geq 0:H_{k}>x\big\},\quad\text{for every }x\in\BB{Z}_{\geq 0}.    
\end{equation}
Then it follows from \eqref{eq:renewal function} that
\begin{equation}\label{eq:renewal function to expectation}
U(x)=\sum_{k\geq 0}\BB{P}_{0}[H_{k}\leq x]=\sum_{k\geq 0}\BB{P}_{0}[\eta_{x}>k]=\BB{E}_{0}[\eta_{x}],\quad\text{for every }x\in\BB{Z}_{\geq 0}    
\end{equation}
Meanwhile, it also follows from the definitions that $\overline{\tau}_{x}=T_{\eta_{x}}$ and $-\mcl{L}(\overline{\tau}_{x})=H_{\eta_{x}}$. In addition, because $\mcl{L}$ has i.i.d.~steps of zero mean and finite variance by \eqref{eq:moment assumption}, the Wiener-Hopf factorization implies that $\BB{E}_{0}[H_{1}]<\infty$. (See e.g.~\cite[p.~612 Section XVIII.5 Theorem 1]{feller-book} for a reference.) So Wald's identity further implies
\begin{equation}\label{eq:wald identity}
-\BB{E}_{0}[\mcl{L}({\overline{\tau}}_{x})]=\BB{E}_{0}[H_{\eta_{x}}]= \BB{E}_{0}[\eta_{x}]\cdot \BB{E}_{0}[H_{1}],\quad\text{for every }x\in\BB{Z}_{\geq 0}.   
\end{equation}
Combining this with \eqref{eq:renewal function to expectation} then yields the claim below \eqref{eq:reduction of V overline}.

Finally, after this identification, \cite[Theorem 2]{dw-limit} implies that under $\wh{\BB{P}}_{(0,0)}$, $T\big(\wh{\mcl{Z}}([tn])\big)/\sqrt{n}$ converges weakly with respect to the topology of uniform convergence on compact subsets of $[0,\infty)$ as $n\to\infty$, and that the limiting process is a Brownian motion conditioned to stay in the closed right half plane $\big\{(a,b)\in\BB{R}^{2}:a\geq 0\big\}$, whose law is given in \cite[(3)]{dw-limit}. As we are essentially in the 1d setting, the limiting process is equivalently given by $(\mcl{A},\mcl{B})$ where $\mcl{A}$ is a 3d Bessel process and $\mcl{B}$ is an independent standard 1d Brownian motion. (See e.g.~\cite[p.~252]{RY99} for a reference.) Applying a linear transformation 
\begin{equation}\label{eq:def of T'}
\begin{split}
T':\ &\BB{R}^{2}\to\BB{R}^{2}\\
&(a,b)\mapsto \big(a,\rho a+\sqrt{1-\rho^{2}} b\big) 
\end{split}   
\end{equation}
on the previous processes then yields the conclusion.
\end{proof}

\bibliographystyle{hmralphaabbrv}
\bibliography{reference}

\end{document}